\documentclass[3p,times]{elsarticle}

\usepackage{amsmath}
\usepackage{color}
\usepackage{bm}
\usepackage[linesnumbered]{algorithm2e}
\usepackage{hyperref}

\usepackage{amssymb}
\usepackage{amsthm}

\usepackage{float}
\usepackage{booktabs}

\DeclareMathOperator\diag{diag}

\newcommand{\jbar}{\bar{\boldsymbol{\jmath}}}
\newcommand{\ct}{\tilde{\boldsymbol{c}}}
\newcommand{\qset}{\llbracket 0,Q-1 \rrbracket}

\biboptions{sort&compress}

\newtheorem{prop}{Proposition}

\theoremstyle{remark}
\newtheorem{remark}{Remark}

\begin{document}

\begin{frontmatter}




\title{Stable lattice Boltzmann for 3D anisotropic heterogeneous linear elastostatics with aligned boundaries}


\author[1]{Oliver Boolakee}
\author[1]{Julie Weverbergh}
\author[2]{Martin Geier}
\author[1]{Laura De Lorenzis\corref{cor1}}
\ead{ldelorenzis@ethz.ch}

\address[1]{Department of Mechanical and Process Engineering, ETH Zürich, 8092 Zürich, Switzerland}
\address[2]{Institute for Computational Modeling in Civil Engineering, TU Braunschweig, 38106 Braunschweig, Germany}
\cortext[cor1]{Corresponding author}

\begin{abstract}
We propose a new lattice Boltzmann formulation for 3D linear elastostatics with arbitrary anisotropic and heterogeneous material properties on cube-like domains with axis-aligned boundaries and periodic, Dirichlet or Neumann boundary conditions. Following a pseudo-time approach, we approximate the static solution as the steady state of an artificially damped problem. Retaining the algorithmic structure of the lattice Boltzmann method, our novel scheme employs the D3Q18 velocity set and a generalized multiple relaxation time collision operator with relaxation matrices determined by the local anisotropic material stiffness. Dirichlet and Neumann boundary conditions rely on simple bounce-back and anti bounce-back schemes, respectively. Using a compact form of the asymptotic expansion technique, we formally establish second-order consistency in the domain interior and at the boundaries for two variants of the formulation relying either on the diffusive or on the acoustic scaling. Moreover, we prove stability in a weighted $L_2$ norm for arbitrary admissible materials, heterogeneities, and time step sizes, including Dirichlet and Neumann boundaries. Convergence studies with manufactured solutions confirm second-order convergence of the displacement solution and, in the $L_2$ norm, of the stress solution for isotropic to fully anisotropic and heterogeneous materials with periodic, Dirichlet and mixed boundary conditions.
\end{abstract}


\end{frontmatter}


\section{Introduction} \label{sec:introduction}

The lattice Boltzmann method (LBM) \cite{McNamara1988,He1997,Succi2001,Kruger2017,Lallemand2021} is based on a simplified model of a gas that retains the particle distribution function only at a finite set of microscopic velocities. These so-called populations evolve on a regular lattice in two alternating steps: a collision step, during which the populations at each lattice node relax towards a local equilibrium state, and a streaming step, where they are shifted to neighboring lattice nodes. As the collision is purely local and the streaming only involves nearest neighbors, the LBM is well suited for massively parallel hardware \cite{Bailey2009,Schoenherr2011,Pasquali2016,Kutscher2019,Ataei2024}. Originally developed as a second-order accurate solver for the incompressible Navier--Stokes equations \cite{Lallemand2021}, the LBM has since been extended to a wide variety of other problems, such as the diffusion equation \cite{Wolf-Gladrow1995}, the Poisson equation \cite{Chai2008}, the shallow water equations \cite{Zhou2000}, the wave equation \cite{Guangwu2000} or the phase-field equation \cite{Geier2015}. In this broader sense, we consider the LBM from a numerical analysis point of view as a general-purpose  discretization technique for various partial differential equations.

These favorable properties have motivated several extensions of the LBM to solid mechanics. Following early qualitative studies of linear elastodynamics \cite{Marconi2003,OBrien2012}, a number of formulations were derived based on the concept of moment chains \cite{Murthy2018,Escande2020,Schluter2021,Faust2024} and later extended to large deformations \cite{Mueller2025}. Recently, we proposed an alternative formulation for 2D linear elastodynamics based on vectorial LBM \cite{Graille2014,Dubois2014,Zhao2020}, which overcomes the stability issues of these previous formulations while being second-order consistent \cite{Boolakee2025}. An extension of this approach to nonlinear elastodynamics can be found in \cite{Feng2027}.

In the context of linear elastostatics, the formulation proposed in \cite{Yin2016} augments the elliptic equilibrium equations with an artificial damping term, so that the steady state of the resulting diffusion-type problem in pseudo-time coincides with the static solution. Building on this idea, we proposed a second-order consistent LBM formulation for 2D linear elastostatics on periodic domains \cite{Boolakee2023} and subsequently complemented it with Dirichlet and Neumann boundary conditions on arbitrary 2D geometries \cite{Boolakee2023a}. Recently, this formulation has been coupled with an LBM for Darcy flow to solve Biot's consolidation model of linear poroelasticity \cite{Lunowa2026}. Although the pseudo-time approach may require many time steps to reach the steady state, each time step consists only of local operations and is therefore highly parallelizable.

Despite these advances, important gaps remain before the LBM can be applied to practically relevant problems in solid mechanics. First, most previous LBM formulations for solids are restricted to 2D, although the computational advantages of LBM are expected to pay off for large-scale 3D problems. Second, to the best of our knowledge, all existing LBM formulations for linear elasticity are limited to isotropic materials. However, many materials of practical interest are anisotropic, which in the most general case implies up to 21 independent material parameters \cite{Timoshenko1970,Ting1996}. Third, many of these materials are additionally heterogeneous, which in the LBM translates into spatially varying collision parameters that must preserve both consistency and stability. Fourth, all previous works for elastostatics \cite{Yin2016,Boolakee2023,Boolakee2023a,Lunowa2026} adopt the diffusive scaling assumption in which the number of time steps scales quadratically with the lattice resolution, whereas no  formulation is available in acoustic scaling, whereby the number of time steps scales only linearly with the lattice resolution.

The reliability of a numerical method rests on its consistency and stability. In order to establish consistency with our target problem of linear elastostatics, we employ the asymptotic expansion technique \cite{Junk2004,Junk2005,Geier2015}, which relies on a regular expansion in a single smallness parameter and naturally extends to initial and boundary conditions \cite{Junk2005BC,Yang2007}. In contrast to our previous works \cite{Boolakee2023,Boolakee2023a}, we propose a novel, more compact formulation of the asymptotic analysis, which more clearly points out the algorithmic structure necessary to capture arbitrary anisotropic and heterogeneous material properties. Regarding stability, LBM formulations are mainly assessed using a linear von Neumann analysis \cite{Sterling1996,Lallemand2000,Siebert2008,Hosseini2019,Coreixas2020,Boolakee2023}. However, such analysis delivers only a necessary but not generally sufficient condition for stability and is restricted to periodic domains with constant coefficients, thus excluding boundary conditions and heterogeneous materials. Additionally, the numerical results of von Neumann analysis can be evaluated only for specific parameter combinations, which is clearly impractical for up to 21 material parameters of anisotropic elasticity. Rigorous stability estimates for arbitrary parameters can instead be obtained with the notion of (pre-)stability structures and weighted $L_2$ norms \cite{Banda2006,Junk2009,Rheinlander2010}. Together with suitable relaxation rates and compatible boundary treatments, these structures provide sufficient conditions for stability. To the best of our knowledge, to date, no LBM formulation for 3D linear elastostatics has been reported that is both second-order consistent and provably stable.

In this paper, we present a second-order accurate and provably stable LBM formulation for 3D linear elastostatics with arbitrary anisotropic and heterogeneous material properties, which deviates as little as possible from the algorithmic structure of the LBM to retain its suitability for parallel computation. Following \cite{Yin2016,Boolakee2023,Boolakee2023a}, we approximate the static solution as the steady state of a pseudo-time-dependent problem. Our formulation employs the D3Q18 velocity set and a generalized multiple relaxation time (MRT) collision operator \cite{DHumieres2002} with relaxation matrices determined by the local material stiffness. Here, the design of the collision operator is driven by both the consistency and the stability requirements. We achieve the latter by parametrizing the relaxation matrices in terms of symmetric positive definite matrices such that material stability of the stiffness matrix \cite{Timoshenko1970,Ting1996} directly translates into a stable LBM formulation. Additionally, we introduce a slightly modified formulation that retains the same algorithmic structure but scales the relaxation matrices with the lattice resolution. For both variants, we prove unconditional stability in a weighted $L_2$ grid norm for arbitrary admissible materials, arbitrary heterogeneities and arbitrary time step sizes, both on periodic domains and in the presence of Dirichlet and Neumann boundaries. By means of the asymptotic expansion technique, we establish separately for the two variants formal second-order consistency for  sufficiently smooth solutions and material data using either the diffusive or the acoustic scaling. The results hold for the domain interior, as well as for simple bounce-back and anti bounce-back formulations of Dirichlet and Neumann boundary conditions. In particular, the consistency of the modified formulation in acoustic scaling enables us to reach the same accuracy of the numerical solution as with the formulation in diffusive scaling with a significantly reduced computational effort. Convergence studies with manufactured solutions confirm second-order convergence of the displacement solution and, in the $L_2$ norm, of the stress solution for material classes ranging from isotropic to fully anisotropic and heterogeneous, with periodic, Dirichlet and mixed boundary conditions. In this contribution, we restrict ourselves to cube-like domains with axis-aligned boundaries and postpone the treatment of complex geometries to a forthcoming publication.

The remainder of this paper is organized as follows. Section \ref{sec:elastostatics} introduces the target problem of 3D linear elastostatics, extended by an artificial damping term, together with the considered periodic, Dirichlet and Neumann boundary conditions. In Section \ref{sec:lbm}, we start from a model-agnostic description of the lattice Boltzmann algorithm, which we subsequently specialize to 3D anisotropic and heterogeneous linear elastostatics. In the same section, we then introduce boundary formulations for periodic, Dirichlet and Neumann boundary conditions and propose practical choices for the parametrization and initialization. The formal second-order consistency of the proposed formulation in the domain interior and at the boundaries is established in Section \ref{sec:consistency}. The modified lattice Boltzmann formulation and the conceptually similar consistency analysis in the acoustic scaling are summarized in \ref{app:acoustic}. Section \ref{sec:stability_main} is devoted to the stability analysis in the weighted $L_2$ grid norm and to the investigation of a particular oscillatory mode and of its remedies. In Section \ref{sec:verification}, we numerically verify the theoretical results by convergence studies for various material classes and boundary configurations. Finally, Section \ref{sec:conclusions} concludes the paper with a summary and an outlook on future work.

\section{3D linear elastostatics} \label{sec:elastostatics}

The governing equation of quasi-static linear elasticity with artificial damping is given as
\begin{equation}
    \partial_t \boldsymbol{u} = \text{div}(\boldsymbol{\sigma}(\boldsymbol{u})) + \boldsymbol{b} \qquad \text{on } (0,1)^3 \times (0,t_f),
    \label{eq:pde}
\end{equation}
where $\boldsymbol{u}:(0,1)^3\times (0,t_f) \rightarrow \mathbb{R}^3$ is the displacement, $\boldsymbol{\sigma}(\boldsymbol{u}):(0,1)^3\times (0,t_f)\rightarrow\mathbb{R}^{6}$ is the Cauchy stress in Voigt notation \cite{Timoshenko1970}, $\text{div}(\bullet)$ is the divergence operator for a symmetric tensor in Voigt notation and $\boldsymbol{b}:(0,1)^3 \times (0,t_f)\rightarrow \mathbb{R}^3$ the volumetric body load. We assume that all quantities involved have been made dimensionless by introducing suitable reference scales. The index convention in the Voigt notation is $(11,22,33,12,13,23)$. As in our contributions \cite{Boolakee2023,Boolakee2023a} and as originally proposed by \cite{Yin2016}, the elliptic equation of elastostatics is extended by an artificial damping term $\partial_t \boldsymbol{u}$, where $\partial_t$ denotes the partial derivative with respect to pseudo-time $t\in(0,t_f)$. The final time $t_f>0$ is chosen large enough so that some norm of $\partial_t \boldsymbol{u}$ is below a prescribed tolerance and therefore $\boldsymbol{u}(\cdot,t_f)$ satisfies steady-state mechanical equilibrium up to some desired accuracy. In contrast to our previous contributions \cite{Boolakee2023,Boolakee2023a}, we consider the following more general scenario of linear elasticity:
\begin{itemize}
    \item We investigate linear elasticity in 3D, but limit ourselves to cube-like domains. Specifically, our domain is $(0,1)^3$, on which we consider periodic problems as well as boundary value problems with Dirichlet and Neumann boundary conditions.
    \item We cover the linear elastic constitutive relation in its most general form
        \begin{equation}
            \boldsymbol{\sigma}(\boldsymbol{u}) = C \boldsymbol{\epsilon}(\boldsymbol{u}),
        \end{equation}
    where $C\in\mathbb{R}^{6\times6}$ is the material stiffness matrix in Voigt notation and $\boldsymbol{\epsilon}(\boldsymbol{u}):(0,1)^3\times (0,t_f)\rightarrow\mathbb{R}^6$ the engineering strain with double shear strain components \cite{Timoshenko1970}.
    For general anisotropic linear elasticity, $C$ is any symmetric positive definite matrix, which implies up to 21 independent material parameters.
    \item Lastly, we also allow for spatially heterogeneous material such that $C=C(\boldsymbol{x})$ for all $\boldsymbol{x}\in(0,1)^3$. For the continuum problem, we assume that \(C(\boldsymbol{x})\) is bounded and uniformly positive definite on \((0,1)^3\).
\end{itemize}

Due to the pseudo-time extension introduced in Eq. \eqref{eq:pde}, our problem requires an initial condition. For convenience, we set
\begin{equation}
    \label{eq:u_init}
    \boldsymbol{u} = \boldsymbol{0} \qquad \text{on } (0,1)^3 \times \{0\}.
\end{equation}

In the case of periodic problems, we introduce the following constraint on the solution
\begin{equation}
    \boldsymbol{u}(\boldsymbol{x}+k\boldsymbol{e}_1 + l \boldsymbol{e}_2 + m\boldsymbol{e}_3,t) = \boldsymbol{u}(\boldsymbol{x},t) \quad \forall (\boldsymbol{x},t)\in(0,1)^3\times (0,t_f) \text{ and } \forall k,l,m\in\mathbb{Z},
    \label{eq:periodic}
\end{equation}
where $\boldsymbol{e}_\alpha$ for $\alpha=1,2,3$ are the unit basis vectors of the Cartesian reference frame. Here, \(\boldsymbol{u}\) is understood through its periodic extension to \(\mathbb{R}^3\), and the stiffness and body load have the same periodicity. Additionally, the periodic problem needs to satisfy the following conditions
\begin{equation}
\label{eq:solvability}
    \int_{(0,1)^3} \boldsymbol{b}\,\mathrm{d}\boldsymbol{x}=\boldsymbol{0}, \qquad \int_{(0,1)^3} \boldsymbol{u}\,\mathrm{d}\boldsymbol{x}=\boldsymbol{0},
\end{equation}
which address the solvability of the equilibrium problem and prescribe an admissible solution that can be reached from the initial condition in Eq. \eqref{eq:u_init}.

For boundary value problems with Dirichlet or Neumann boundary conditions, we split the domain boundary $\Gamma$ into a Dirichlet $\Gamma_D$ and a Neumann $\Gamma_N$ portion, which satisfy
\begin{equation}
    \label{eq:partial_boundary}
    \Gamma_D \cup \Gamma_N = \Gamma \quad \text{and} \quad \Gamma_D \cap \Gamma_N = \emptyset.
\end{equation}
Note that the Dirichlet boundary must constrain all rigid body modes in order to obtain a unique steady-state solution. The corresponding boundary conditions read
\begin{alignat}{3}
    \label{eq:dbc}
    \boldsymbol{u} &= \boldsymbol{u}_D \qquad &&\text{on } \Gamma_D \times (0,t_f), \\
    \label{eq:nbc}
    N(\boldsymbol{n})\boldsymbol{\sigma} &= \boldsymbol{T}  \qquad &&\text{on } \Gamma_N \times (0,t_f),
\end{alignat}
where $\boldsymbol{u}_D$ is the prescribed displacement on the Dirichlet boundary and  $\boldsymbol{T}$ is the prescribed traction on the Neumann boundary. In Eq. \eqref{eq:nbc}, we further introduced the normal matrix $N(\boldsymbol{n})\in\mathbb{R}^{3\times6}$, which maps the stress vector in Voigt notation to the traction vector associated with the outward unit normal \(\boldsymbol{n}\), according to
\begin{equation}
    \label{eq:normal_matrix}
    [N(\boldsymbol{n})\boldsymbol{\sigma}]_\alpha = \sum_{\beta=1}^3 \sigma_{\alpha\beta} n_\beta \qquad \alpha=1,2,3.
\end{equation}
On each open face of the domain \((0,1)^3\), the outward unit normal satisfies \(\boldsymbol{n}\in \mathbb{E}\), with
\begin{equation}
    \label{eq:normal_set}
    \mathbb{E} := \left\{[ \begin{matrix}\pm1&0&0\end{matrix}]^T,[ \begin{matrix}0&\pm1&0\end{matrix}]^T, [ \begin{matrix}0&0&\pm1\end{matrix}]^T\right\}.
\end{equation}
Finally, let us remark that the time dependence in Eq. \eqref{eq:pde} is artificially introduced to be able to numerically approximate steady-state linear elasticity with the LBM. Therefore, all boundary values (see Eqs. \eqref{eq:dbc} and \eqref{eq:nbc}) and the body load are constant in time, and we evolve Eq. \eqref{eq:pde} with fixed data until the steady-state solution is sufficiently well approximated.

\section{Lattice Boltzmann formulation} \label{sec:lbm}

The primary goal of this contribution is to propose a second-order consistent and stable lattice Boltzmann formulation for 3D linear elastostatics. As motivated in the introduction, we allow only for minimal deviations from the algorithmic structure inherent to the LBM so that we retain its suitability for massively parallel hardware \cite{Bailey2009,Schoenherr2011,Pasquali2016,Kutscher2019,Ataei2024}. To this end, in Section \ref{sec:algorithm} we start with a general model-agnostic introduction of the LBM that will serve as the framework for our formulation. In the subsequent Section \ref{sec:lbm_interior}, we specialize the general formulation to our particular novel scheme for 3D linear elastostatics with general anisotropic and heterogeneous material properties. Section \ref{sec:lbm_bcs} introduces simple boundary formulations in order to realize periodic, Dirichlet, or Neumann boundary conditions on axis-aligned domain boundaries. Finally, in Section \ref{sec:parametetrization} we provide a few additional remarks on the default parameter choices and a modified initialization procedure.

\subsection{Algorithmic overview of LBM} \label{sec:algorithm}

Let us first introduce the spatial and temporal discretization used by the LBM. In its native form, the LBM employs a uniform cubic lattice with a constant dimensionless grid spacing $\Delta x>0$ and  discretizes time with the constant dimensionless time step size $\Delta t>0$ \cite{He1997,Kruger2017,Lallemand2021}. This leads us to the definition of the lattice and discrete time sets
\begin{align}
    \label{eq:lattice}
    \mathbb{L} &:= \left\{ \boldsymbol{x}\in(0,1)^3 : \boldsymbol{x} = \Delta x\left((k+1/2)\boldsymbol{e}_1 + (l+1/2)  \boldsymbol{e}_2+ (m+1/2)\boldsymbol{e}_3 \right), \quad k,l,m\in\llbracket0,N_x-1\rrbracket \right\}, \\
    \label{eq:timeset}
    \mathbb{T} &:= \left\{ t\in[0,t_f] : t = n\Delta t, \quad n \in \llbracket0,N_t\rrbracket \right\}, \\
    \text{with } \llbracket a,b \rrbracket &:= \left\{ z\in\mathbb{Z} : a\leq z\leq b \right\} \quad \forall a,b\in\mathbb{Z}.
\end{align}
In the definition of the discrete lattice in Eq. \eqref{eq:lattice}, we adopt a half lattice spacing offset from the domain boundary in order to achieve formally second-order accuracy of the simple boundary rules (see Sections \ref{sec:lbm_bcs} and \ref{sec:consistency_bcs}). $N_x$ is the number of nodes along one space dimension and, due to the half lattice spacing offset, we have $\Delta x = 1/N_x$. Finally, $N_t$ denotes the number of time steps with $\Delta t=t_f/N_t$.

The LBM \cite{He1997,Succi2001,Lallemand2021} represents the distribution function at a finite set of microscopic velocities $\mathbb{V}\subset \mathbb{R}^3$ with $|\mathbb{V}|=Q\in\mathbb{N}$. For each microscopic velocity $\boldsymbol{c}_q\in\mathbb{V}$ where $q\in\llbracket0,Q-1 \rrbracket$, the corresponding sampled values of the distribution function are known as populations $f_q:\mathbb{L}\times \mathbb{T} \rightarrow \mathbb{R}$. These populations are the primary solution quantities of the LBM and evolve on the discrete lattice and time set introduced in Eqs. \eqref{eq:lattice} and \eqref{eq:timeset}, respectively. For so-called standard lattices, the velocity set is defined as follows:
\begin{equation}
    \label{eq:velocity_set}
    \mathbb{V} = \left\{ \boldsymbol{c}_q \in \mathbb{R}^3 : \boldsymbol{c}_q = c(z_1(q)\boldsymbol{e}_1 + z_2(q)\boldsymbol{e}_2 + z_3(q) \boldsymbol{e}_3), \quad z_1,z_2,z_3:\llbracket 0,Q-1\rrbracket \rightarrow \{-1,0,1\} \text{ and } c = \Delta x/\Delta t \right\}.
\end{equation}
Here we introduced the integer-valued functions $z_1,z_2,z_3$, which specify to which neighboring lattice node the corresponding population $f_q$ streams and are such that the velocities $\boldsymbol{c}_q$ are pairwise distinct. With $c=\Delta x/\Delta t$, each population travels to one of its direct neighbor nodes within one time step $\Delta t$, i.\,e. $\boldsymbol{c}_q \Delta t = \Delta x(z_1(q)\boldsymbol{e}_1 + z_2(q)\boldsymbol{e}_2 + z_3(q) \boldsymbol{e}_3)$ for each $q\in\llbracket 0,Q-1 \rrbracket$. This establishes the exact streaming property of the LBM, which implies that, for each $\boldsymbol{x}\in\mathbb{L}$ and each $\boldsymbol{c}_q\in \mathbb{V}$, we have $\boldsymbol{x}+\boldsymbol{c}_q \Delta t\in\mathbb{L}$ (in absence of boundaries). In particular, the well-known velocity sets D3Q15, D3Q19, or D3Q27 are contained in the definition of Eq. \eqref{eq:velocity_set} \cite{Qian1993,Kruger2017}.

Moving on to the basic algorithmic structure, we directly introduce the expressions without deriving them from gas kinetic theory, as done, for example, in \cite{He1997,Succi2001,Kruger2017,Lallemand2021}. Instead, we interpret the lattice Boltzmann formulation from a numerical analysis point of view and propose a formulation within the given algorithmic framework that is consistent with our particular application. Similarly to \cite{Boolakee2023,Boolakee2023a}, we base our new formulation on a custom variant of the so-called multiple relaxation time (MRT) operator \cite{DHumieres2002}, which we use to accommodate the up to 21 independent material parameters of linear elasticity. Instead of fixing a priori the moment space in which the individual moments relax independently of each other, we let this space adapt to the local material stiffness by means of a dense relaxation matrix, in a way that enables both second-order consistency and provable stability. Therefore, we continue by outlining the LBM with the most general form of an MRT-type collision operator.

Conceptually, one time step of the lattice Boltzmann formulation is split into two steps: the collision step and the streaming step. In compact form, one time step reads as follows:
\begin{alignat}{3}
    \label{eq:collision}
    \text{Collision:} \quad &f_q^*(\boldsymbol{x},t) = \sum_{r\in\qset}\left[ I - R^{-1}\Omega R \right]_{qr} f_r(\boldsymbol{x},t) + \sum_{p\in\qset}\left[ R^{-1}\Omega \right]_{qp} m_p^{eq}(\jbar(\boldsymbol{x},t)) + s_q(\boldsymbol{b}(\boldsymbol{x},t)) \quad &&\forall (\boldsymbol{x},t)\in\mathbb{L}\times \mathbb{T}, \\
    \label{eq:streaming}
    \text{Streaming:} \quad &f_q(\boldsymbol{x}+\boldsymbol{c}_q \Delta t,t+\Delta t) = f_q^*(\boldsymbol{x},t) \quad &&\forall (\boldsymbol{x},t)\in\mathbb{L}\times\mathbb{T},
\end{alignat}
where both steps are evaluated for all $q\in\qset$ and special handling at the boundaries is postponed to Section \ref{sec:lbm_bcs}. Here and in the following, relations that involve $t+\Delta t$ are understood to hold for $t\in\mathbb{T}\setminus\{t_f\}$ only, and $I$ and $0$ denote the identity matrix and the zero matrix of the size determined by the context. Next, we define the quantities that are involved in the collision step and clarify their role in the MRT collision operator.

\paragraph{Moment space}In contrast to the simpler BGK-type relaxation operator \cite{BGK}, the MRT-type collision takes place in some so-called moment space. As the name suggests, this space is spanned by the statistical moments of the distribution function, which are defined as sums over all populations weighted by polynomials of the microscopic velocities. For each individual moment $m_p$ with index $p\in\mathbb{N}$, we denote this polynomial by $\phi_p:\mathbb{V}\rightarrow \mathbb{R}$, which leads to
\begin{equation}
    \label{eq:moment}
    m_p := \sum_{q\in\qset} \phi_p(\boldsymbol{c}_q) f_q \qquad \forall p\in\mathbb{N}.
\end{equation}
As an example, the monomial $\phi_{p^*}(\boldsymbol{c}_q) = c_{q,1}^2\,c_{q,2}$, where $c_{q,\alpha}$ is the $\alpha$-component of $\boldsymbol{c}_q\in\mathbb{R}^3$, generates the moment $m_{p^*} = \sum_{q\in\qset} c_{q,1}^2\,c_{q,2}\, f_q$. If $\phi_p(\boldsymbol{c}_q)$ is a monomial (as in this example), we denote the sum of its exponents as the order of the moment. This example therefore computes a third-order moment.
    
Evaluating $\phi_p(\boldsymbol{c}_q)$ for each $\boldsymbol{c}_q\in\mathbb{V}$ and arranging all outputs in a vector constructs the moment-generating vector
\begin{equation}
    \boldsymbol{\phi}_p := \left[\begin{matrix} \phi_p(\boldsymbol{c}_0) & \phi_p(\boldsymbol{c}_1) & \dots & \phi_p(\boldsymbol{c}_{Q-1}) \end{matrix}\right]^T,
\end{equation}
and allows us to express Eq. \eqref{eq:moment} as a scalar product $m_p = \boldsymbol{\phi}_p^T \boldsymbol{f}$, where $\boldsymbol{f}$ is the vector of the populations
\begin{equation}
    \boldsymbol{f} := \left[\begin{matrix} f_0 & f_1 & \dots & f_{Q-1} \end{matrix}\right]^T.
\end{equation}
Because the velocity set $\mathbb{V}$ is finite with $|\mathbb{V}| = Q$, there are only $Q$ linearly independent moment-generating vectors. We select $Q$ such vectors, denote them by $\boldsymbol{\phi}_0,\dots,\boldsymbol{\phi}_{Q-1}$, and arrange them in the moment-generating matrix $R\in\mathbb{R}^{Q\times Q}$ as follows
\begin{equation}
    \label{eq:moment_matrix}
    R := \left[ \begin{matrix} \boldsymbol{\phi}_0^T \\[1ex] \boldsymbol{\phi}_1^T \\ \vdots \\[1ex] \boldsymbol{\phi}_{Q-1}^T \end{matrix} \right].
\end{equation}
Therefore, the product $R\boldsymbol{f}$ appearing in Eq. \eqref{eq:collision} collects all moments that participate in the collision, i.\,e.
\begin{equation}
\label{eq:m=Rf}
    \boldsymbol{m} := \left[ \begin{matrix}
    m_0 \\[1ex] m_1 \\ \vdots \\[1ex] m_{Q-1}
    \end{matrix}  \right] = \left[ \begin{matrix}
    \boldsymbol{\phi}_0^T \boldsymbol{f} \\[1ex] \boldsymbol{\phi}_1^T \boldsymbol{f} \\ \vdots \\[1ex] \boldsymbol{\phi}_{Q-1}^T \boldsymbol{f}
    \end{matrix} \right] = R \boldsymbol{f}.
\end{equation}
Because we construct $R$ using a linearly independent set of $Q$ moment-generating vectors, $R$ is regular and has a well-defined inverse $R^{-1}$.

\paragraph{Equilibrium moments} The next quantities to be specified in the collision step of Eq. \eqref{eq:collision} are the local equilibrium moments $m_p^{eq}$, which define the local fixed point towards which each moment $m_p = \sum_{q\in\qset} R_{pq}f_q$ relaxes during collision. The equilibrium moments themselves depend on the local state at $(\boldsymbol{x},t)$ through the so-called conserved moments. In general, the conserved moments $m_{p_i}$, $i\in\llbracket 1,d\rrbracket$, are the moments that remain unchanged during collision in the absence of a source term. In the presence of a source term $\boldsymbol{b}$, the collision changes these moments by $\Delta t\, \boldsymbol{b}$, and the equilibrium moments are evaluated at the average $\jbar$ of their pre- and post-collision values (so-called half forcing) \cite{Guo2002a,Dellar2013}:
\begin{equation}
    \label{eq:conserved_moments}
    \begin{split}
        &\boldsymbol{j} := \left[ \begin{matrix} m_{p_1} & m_{p_2} & \dots & m_{p_{d}}
\end{matrix} \right]^T, \qquad \jbar := \boldsymbol{j} + \frac{\Delta t}{2} \boldsymbol{b}, \\
        \text{with } &m_{p_i} = \boldsymbol{\phi}_{p_i}^T \boldsymbol{f} \qquad \forall i\in\llbracket 1,d\rrbracket,
    \end{split}
\end{equation}
where $\boldsymbol{j}$ collects the conserved moments, $d \in \mathbb{N}$ is their number, $p_i \in \llbracket 0, Q-1 \rrbracket$ is the index of the $i$-th conserved moment, $\boldsymbol{\phi}_{p_i}$, $i\in\llbracket1,d\rrbracket$, are the corresponding moment-generating vectors, and $\boldsymbol{b}\in\mathbb{R}^d$ is the source term of the target governing equation (if present). As we will see later, $\jbar$ approximates the solution of the target governing equation, hence $d$ coincides with the number of unknown scalar fields. For example, for the target problem in Eq.~\eqref{eq:pde}, we have $d = 3$, $\jbar$ approximates the  displacement field, and $\boldsymbol{b}$ is the body load.

\paragraph{Relaxation matrix} The relaxation matrix $\Omega\in\mathbb{R}^{Q \times Q}$, which may vary from node to node of the lattice, governs the rate at which the moments relax towards their local equilibrium state. In the most general setting, $\Omega$ can be a dense matrix, which couples the relaxation behavior of multiple moments generated by $R$. However, for the collision operators considered here, there exists a moment space in which each moment relaxes with an individual rate $\omega_p$, i.\,e. there exists some invertible $P$ such that $\Omega = P^{-1} \diag(\omega_p) P$. The conceptual introduction of the intermediate moment space generated by $R$ allows us to introduce crucial properties necessary for the stability of the method. Within the constraints of this intermediate moment space, the dense relaxation matrix is then able to adaptively select another transformed moment space spanned by $PR$ that can consistently capture the structure of the anisotropic and heterogeneous material stiffness.

In order to obtain a clearer understanding of the collision step, let us transform Eq. \eqref{eq:collision} into a different form. Neglecting the last term on the right-hand side (to be discussed in the following paragraph), 
using $\left[I\boldsymbol{f}\right]_q = f_q$ and identifying
$R\boldsymbol{f} = \boldsymbol{m}$ by Eq.~\eqref{eq:m=Rf} in the first term, we obtain
\begin{equation}
\label{eq:coll_mod}
    f_q^*(\boldsymbol{x},t) = f_q(\boldsymbol{x},t) - \sum_{p\in\qset}\left[ R^{-1}\Omega\right]_{qp} (m_p(\boldsymbol{x},t) - m_p^{eq}(\jbar(\boldsymbol{x},t)) ) \qquad \forall q\in\qset.
\end{equation}
Going from right to left, we first determine the deviation of the current moment state from the local equilibrium state. This local deviation from equilibrium is multiplied with the dense relaxation matrix $\Omega$, transformed back into populations by $R^{-1}$ and subtracted from the current state $f_q(\boldsymbol{x},t)$. Overall, the collision behaves as a weighted relaxation towards its local equilibrium state.

Applying $R$ to Eq.~\eqref{eq:coll_mod} gives the collision in moment space,
\begin{equation}
\boldsymbol{m}^* = \boldsymbol{m} - \Omega \left( \boldsymbol{m} - \boldsymbol{m}^{eq} \right),
\end{equation}
where
$\boldsymbol{m}^* := R\boldsymbol{f}^*$ collects the moments of the post-collision populations. Hence, the moments $m_{p_i}$, $i \in \llbracket 1, d \rrbracket$, are conserved if the rows $p_i$ of $\Omega$ vanish. If the columns $p_i$ of $\Omega$ vanish as well, as will be the case for our formulation, the equilibrium moments $m_{p_i}^{eq}$ do not enter the collision and need not be specified.

\paragraph{Source term} The last term in Eq. \eqref{eq:collision} incorporates the source term of the governing equation $\boldsymbol{b}(\boldsymbol{x},t)\in\mathbb{R}^d$. For consistency (as shown in Section \ref{sec:consistency}), we need to ensure that the conserved moments of $\boldsymbol{s}(\boldsymbol{b})$ recover $\Delta t\,\boldsymbol{b}$, i.\,e. $\boldsymbol{\phi}_{p_i}^T \boldsymbol{s}(\boldsymbol{b}) = \Delta t \, b_{i}$ for all $i\in\llbracket1,d \rrbracket$.

\subsection{LBM for 3D anisotropic heterogeneous elastostatics} \label{sec:lbm_interior}

In this section, we specialize the model-agnostic algorithmic structure of the previous Section \ref{sec:algorithm} to 3D linear elastostatics. The formal consistency and stability of the proposed formulation will be investigated in Sections \ref{sec:consistency} and \ref{sec:stability}, respectively.

First, we choose the D3Q18 velocity set, which derives from the well-known D3Q19 set by removing the rest population. Explicitly written out, the velocity set takes the following form
\begin{equation}
    \label{eq:d3q18}
    \mathbb{V} = \mathbb{V}_f \cup \mathbb{V}_e := \left\{[ \begin{matrix}\pm c&0&0\end{matrix}]^T, [ \begin{matrix}0&\pm c&0\end{matrix}]^T, [ \begin{matrix}0&0&\pm c\end{matrix}]^T\right\} \cup \left\{[ \begin{matrix}\pm c&\pm c&0\end{matrix}]^T, [ \begin{matrix}\pm c& 0& \pm c\end{matrix}]^T, [ \begin{matrix}0 &\pm c&\pm c\end{matrix}]^T\right\},
\end{equation}
where we have separated the set into the so-called face and edge velocities, $\mathbb{V}_f$ and $\mathbb{V}_e$, respectively. With this choice, $Q=18$. To each population $f_q$ we associate a weight $w_q$, which enters both the collision operator and the stability analysis in Section \ref{sec:stability}. Due to the cubic symmetry of $\mathbb{V}$, all populations with face velocities share the same weight $w_f$ and all others $w_e$. In order to obtain a computational lattice with a high degree of rotational invariance, we adopt the canonical choices for the weights and state the resulting value of the  dimensionless lattice temperature\footnote{The name lattice temperature is borrowed from the LBM for fluids \cite{Kruger2017}; here, $\theta$ is merely a constant of the lattice.} $\theta$ \cite{Lallemand2000,Kruger2017}, defined in Section \ref{sec:properties}, as follows
\begin{equation}
    \label{eq:weights_speed}
    w_q := \left\{ \begin{array}{ll} w_f =\frac{1}{18} \quad \forall q \text{ such that } \boldsymbol{c}_q\in\mathbb{V}_f \\[1ex] w_e =\frac{1}{36} \quad \forall q \text{ such that } \boldsymbol{c}_q\in\mathbb{V}_e\end{array} \right.,\qquad \theta = \frac{1}{3}.
\end{equation}
Next, we define the particular moments that participate in the collision step for linear elasticity. For the purpose of the consistency analysis in Section \ref{sec:consistency}, we define all moments based on the normalized lattice velocities
\begin{equation}
    \label{eq:c_lattice}
    \ct_q := \tfrac{1}{c}\boldsymbol{c}_q \qquad \forall \boldsymbol{c}_q\in\mathbb{V},
\end{equation}
which have integer components and are independent of $\Delta x$ and $\Delta t$.
As a fundamental design choice, we select the first-order moments as the conserved moments, so that the components of $\boldsymbol{j}$ and $\jbar$ in Eq. \eqref{eq:conserved_moments} read
\begin{equation}
    \label{eq:jbar}
    j_\alpha = \sum_{q\in\qset} \tilde{c}_{q,\alpha} f_q, \qquad \bar{\jmath}_\alpha = j_\alpha
+ \tfrac{\Delta t}{2} b_\alpha \qquad \forall \alpha=1,2,3.
\end{equation}
The vector $\jbar$ will approximate the displacement solution $\boldsymbol{u}$ of Eq. \eqref{eq:pde}, in which  $\boldsymbol{b}$ is the body load. We also define the second-, third-, and fourth-order moments as follows
\begin{alignat}{3}
    \label{eq:moment2}
    \Pi_{\alpha\beta} &:= \sum_{q\in\qset}  \tilde{c}_{q,\alpha}\tilde{c}_{q,\beta} f_q, \qquad &&\alpha,\beta=1,2,3, \\
    \label{eq:moment3}
    \Upsilon_{\alpha\beta\gamma} &:= \sum_{q\in\qset}  \tilde{c}_{q,\alpha}\tilde{c}_{q,\beta}\tilde{c}_{q,\gamma} f_q, \qquad &&\alpha,\beta,\gamma=1,2,3, \\
    \label{eq:moment4}
    \Lambda_{\alpha\beta\gamma\nu} &:= \sum_{q\in\qset}  \tilde{c}_{q,\alpha}\tilde{c}_{q,\beta}\tilde{c}_{q,\gamma}\tilde{c}_{q,\nu} f_q, \qquad &&\alpha,\beta,\gamma,\nu=1,2,3.
\end{alignat}
Note that for each $\boldsymbol{c}_q\in\mathbb{V}$ and $\alpha,\beta,\gamma=1,2,3$, we have the following identities
\begin{equation}
    \label{eq:aliasing}
    \begin{split}
        \tilde{c}_{q,\alpha}^3 &= \tilde{c}_{q,\alpha}, \\
        \tilde{c}_{q,\alpha}^4 &= \tilde{c}_{q,\alpha}^2, \\
        \tilde{c}_{q,\alpha}\tilde{c}_{q,\beta}\tilde{c}_{q,\gamma} &= 0, \qquad \text{if } \alpha,\beta,\gamma \text{ all distinct},
    \end{split}
\end{equation}
which, for example, implies $\Lambda_{1111} = \Pi_{11}$. Additionally, due to the symmetries in Eqs. \eqref{eq:moment2}--\eqref{eq:moment4}, all components with index permutations are the same, e.\,g. $\Pi_{12}=\Pi_{21}$ and $\Upsilon_{112}=\Upsilon_{121}=\Upsilon_{211}$. Therefore, not all components of the higher-order moments contain independent information, in the sense that the corresponding moment-generating vectors $\boldsymbol{\phi}_p$ are not all linearly independent (see Section \ref{sec:algorithm}).

As discussed in Section \ref{sec:algorithm}, we need to choose a suitable set of $Q=18$ moments such that the corresponding moment-generating matrix $R$ is invertible. To this end, we define the following moments based on Eqs. \eqref{eq:jbar}--\eqref{eq:moment4} that will participate in the collision step
\begin{align}
    \label{eq:j_def}
    \boldsymbol{j} &= \left[ \begin{matrix}
    j_1 & j_2 & j_3 
    \end{matrix}  \right]^T, \\
    \label{eq:xi_def}
    \boldsymbol{\Xi} &:= \left[ \begin{matrix}
    \Pi_{11} & \Pi_{22} & \Pi_{33} & \Pi_{12} & \Pi_{13} & \Pi_{23} & \Lambda_{2233} & \Lambda_{1133} & \Lambda_{1122}
    \end{matrix}  \right]^T, \\
    \label{eq:psi_def}
    \boldsymbol{\Psi} &:= \left[ \begin{matrix}
    \Psi_{122} & \Psi_{133} & \Psi_{211} & \Psi_{233} & \Psi_{311} & \Psi_{322}
    \end{matrix}  \right]^T \qquad \text{with }\Psi_{\alpha\beta\beta} := \Upsilon_{\alpha\beta\beta} - \theta j_\alpha, \quad \forall \alpha,\beta=1,2,3 \text{ and } \alpha\neq\beta.
\end{align}
The subtraction of $\theta j_\alpha$ makes the moments $\boldsymbol{\Psi}$ orthogonal to the first-order moments $\boldsymbol{j}$ with respect to the weights $w_q$. Since the moments $\boldsymbol{\Xi}$ are orthogonal to both $\boldsymbol{j}$ and $\boldsymbol{\Psi}$ by the symmetry of the velocity set and of the weights, all three moment groups are then mutually orthogonal (see Proposition \ref{prop:orth}), which allows us to treat them separately.
If we group all independent moments in a single vector, we obtain
\begin{equation}
    \label{eq:r}
    \left[ \begin{matrix} \boldsymbol{j} \\ \boldsymbol{\Xi} \\ \boldsymbol{\Psi} \end{matrix} \right] = \left[ \begin{matrix} R_j\boldsymbol{f} \\ R_\Xi\boldsymbol{f} \\ R_\Psi\boldsymbol{f} \end{matrix} \right] = \left[ \begin{matrix} R_j \\ R_\Xi \\ R_\Psi \end{matrix} \right] \boldsymbol{f} = R \boldsymbol{f},
\end{equation}
where we decompose the moment-generating matrix introduced in Eq. \eqref{eq:moment_matrix} into the blocks $R_j\in\mathbb{R}^{3\times Q}$, $R_\Xi\in\mathbb{R}^{9\times Q}$ and $R_\Psi\in\mathbb{R}^{6\times Q}$ of the three moment groups. With this choice, the $Q=18$ moment-generating vectors are linearly independent, as can be verified by direct computation, so that $R$ is invertible.
Reflecting the definitions in Eqs. \eqref{eq:j_def}, \eqref{eq:xi_def} and \eqref{eq:psi_def}, we can fully specify the moment-generating matrix of each group.
With the row index $p$ counting the moments within the respective group and the column index $q\in\qset$, we have
\begin{alignat}{3}
    \label{eq:r_j}
    \boldsymbol{j}: &\quad \left[ R_j \right]_{pq} = \tilde{c}_{q,\alpha_p}, &&\qquad (\alpha_p)_{p\in\llbracket 0,2\rrbracket} = (1,2,3), \\
    \label{eq:r_xi}
    \boldsymbol{\Xi}: &\quad \left[ R_\Xi \right]_{pq} = \left\{\begin{array}{ll}
        \tilde{c}_{q,\alpha_p}\tilde{c}_{q,\beta_p}, & p\in\llbracket 0,5\rrbracket, \\[1ex]
        \tilde{c}_{q,\alpha_p}^2 \tilde{c}_{q,\beta_p}^2, & p\in\llbracket 6,8\rrbracket,
    \end{array} \right. &&\qquad \begin{matrix}
        (\alpha_p\beta_p)_{p\in\llbracket 0,5\rrbracket} = (11,22,33,12,13,23), \\[1ex] (\alpha_p\beta_p)_{p\in\llbracket 6,8\rrbracket} = (23,13,12),\qquad\qquad
    \end{matrix} \\
    \label{eq:r_psi}
    \boldsymbol{\Psi}: &\quad \left[ R_\Psi \right]_{pq} = \tilde{c}_{q,\alpha_p}\tilde{c}_{q,\beta_p}^2 - \theta \tilde{c}_{q,\alpha_p}, &&\qquad (\alpha_p\beta_p)_{p\in\llbracket 0,5\rrbracket} = (12,13,21,23,31,32).
\end{alignat}
As an example, the $p$-th component of $\boldsymbol{\Psi}$ is computed as
\begin{equation}
    \Psi_{\alpha_p\beta_p\beta_p} = \sum_{q\in\qset} \left[ R_\Psi \right]_{pq} f_q = \sum_{q\in\qset} (\tilde{c}_{q,\alpha_p}\tilde{c}_{q,\beta_p}^2 - \theta \tilde{c}_{q,\alpha_p})f_q \qquad \forall p\in\llbracket 0,5\rrbracket.
\end{equation}

With $R$ and the corresponding moment space fully specified, we continue with the definition of $\Omega$ for linear elastostatics. To this end, we first introduce the weight matrix as
\begin{equation}
    \label{eq:w}
    W := \diag(w_q) \qquad q\in\qset,
\end{equation}
with each $w_q$ given by Eq. \eqref{eq:weights_speed}. Next, we define the so-called Gram matrices for each moment group
\begin{equation}
    \label{eq:gram}
    g_\chi := R_\chi W R_\chi^T \qquad \forall\chi\in\{j,\Xi,\Psi\},
\end{equation}
which quantify the $W$-weighted orthogonality (or lack thereof) of the moments within each group. If $g_\chi$ is diagonal, all moments within group $\chi$ are mutually $W$-orthogonal.

The collision step in Eq. \eqref{eq:collision} further involves a back-transformation from moment space into populations by applying $R^{-1}$. Since each $R_\chi$ is a rectangular matrix, it cannot be inverted individually. Instead, we introduce the following reconstruction matrices
\begin{equation}
    \label{eq:b}
    B_\chi := W R_\chi^T g_\chi^{-1} \qquad \forall \chi\in \{j,\Xi,\Psi\}.
\end{equation}
In Proposition \ref{prop:g_spd} we establish the positive definiteness of each Gram matrix so that the inverse is well-defined, and in Proposition
\ref{prop:b} we show that $R_\chi B_\chi = I$ and $R_\chi B_\zeta = 0$ for $\chi\neq\zeta$, which implies that 
\begin{equation}
\label{eq:R-1}
R^{-1} = \left[ \begin{matrix} B_j & B_\Xi & B_\Psi \end{matrix} \right].
\end{equation}
Conceptually, $B_\chi$ computes the contribution to the population vector $\boldsymbol{f}$ that represents the portion of information contained in the corresponding moment group.

We can now fully specify the collision step for linear elastostatics. We choose a relaxation
matrix that acts separately on each moment group,
\begin{equation}
\label{eq:omega_blocks}
\Omega(\boldsymbol{x}) := \left[ \begin{matrix} 0 & 0 & 0 \\ 0 & \Omega_\Xi(\boldsymbol{x})
& 0 \\ 0 & 0 & \Omega_\Psi(\boldsymbol{x}) \end{matrix} \right],
\end{equation}
so that, with $R$ from Eq. \eqref{eq:r} and $R^{-1}$ from Eq. \eqref{eq:R-1}, we obtain
\begin{equation}
\label{eq:collision_sector}
R^{-1}\Omega R = B_\Xi \Omega_\Xi R_\Xi + B_\Psi \Omega_\Psi
R_\Psi.
\end{equation}
The rows and columns of $\Omega$ that belong to the first-order moments vanish, because this moment group is selected as the conserved moments (see Section \ref{sec:algorithm}). 
The relaxation matrices of the other two moment groups are defined as
\begin{equation}
    \label{eq:omega}
    \begin{split}
        &\Omega_\chi(\boldsymbol{x}) := \left(S_\chi(\boldsymbol{x}) g_\chi^{-1} + \tfrac{1}{2} I \right)^{-1}  \qquad \forall \chi\in\{\Xi,\Psi\}, \qquad \forall \boldsymbol{x}\in\mathbb{L}, \\
        \text{with } &S_\chi(\boldsymbol{x}) \text{ symmetric positive definite } \forall\chi\in\{\Xi,\Psi\} \text{ and } \forall \boldsymbol{x}\in\mathbb{L},
    \end{split}
\end{equation}
where $g_\chi$ are the Gram matrices introduced in Eq. \eqref{eq:gram}. We will show later (see Proposition \ref{prop:omega}) that the inverse in Eq. \eqref{eq:omega} exists. In order to establish consistency with the target Eq. \eqref{eq:pde}, as shown in Section \ref{sec:consistency}, we need to satisfy
\begin{equation}
    \label{eq:s_xi}
    \begin{split}
        &S_\Xi(\boldsymbol{x}) = \left[ \begin{matrix} \tfrac{\Delta t}{\Delta x^2} \theta C(\boldsymbol{x}) & 0 \\ 0 & S_\Lambda(\boldsymbol{x}) \end{matrix} \right] \qquad \forall \boldsymbol{x}\in \mathbb{L}, \\
        \text{with } &S_\Lambda(\boldsymbol{x}) \text{ symmetric positive definite } \forall \boldsymbol{x}\in\mathbb{L}.
    \end{split}
\end{equation}
Note that by material stability $C(\boldsymbol{x})$ is positive definite for all $\boldsymbol{x}\in(0,1)^3$ \cite{Timoshenko1970,Ting1996}, therefore $S_\Xi(\boldsymbol{x})$ is symmetric positive definite for all $\boldsymbol{x}\in\mathbb{L}$. The fact that $S_\Lambda\in\mathbb{R}^{3\times 3}$ and $S_\Psi\in\mathbb{R}^{6\times 6}$ can be chosen as some arbitrary symmetric positive definite matrices leaves open a large parameter space. A particular choice will be discussed in Section \ref{sec:parametetrization}. In addition, in \ref{app:acoustic} we discuss a slightly modified definition of $S_\Psi$ and $S_\Lambda$ that allows us to approximate the same steady-state solution in the acoustic scaling.

It remains to specify the equilibrium moments. For the non-conserved moments  defined in Eqs. \eqref{eq:xi_def} and \eqref{eq:psi_def}, we set the equilibria to zero, i.\,e.
\begin{equation}
\boldsymbol{\Xi}^{eq} := \boldsymbol{0}, \qquad \boldsymbol{\Psi}^{eq} := \boldsymbol{0},
\end{equation}
whereas the equilibria of the conserved moments do not enter the collision, because the corresponding columns of $\Omega$ vanish. 
We can therefore remove the equilibrium term from the generic collision step introduced in Eq. \eqref{eq:collision}. 

Lastly, the forcing is defined as
\begin{equation}
    \label{eq:forcing}
    s_q := \Delta t \left[B_j \boldsymbol{b}\right]_{q} \quad \forall q\in\qset, \quad \Leftrightarrow \quad  \boldsymbol{s} := \Delta t B_j \boldsymbol{b},
\end{equation}
with $B_j$ introduced in Eq. \eqref{eq:b}.

In summary, the collision step for 3D linear elastostatics reads
\begin{equation}
    \label{eq:collision_elastostatics}
    \boldsymbol{f}^*(\boldsymbol{x},t) = (I - B_\Xi \Omega_\Xi(\boldsymbol{x}) R_\Xi - B_\Psi \Omega_\Psi(\boldsymbol{x}) R_\Psi) \boldsymbol{f}(\boldsymbol{x},t) + \Delta t B_j \boldsymbol{b}(\boldsymbol{x},t) \qquad \forall (\boldsymbol{x},t) \in \mathbb{L} \times \mathbb{T},
\end{equation}
which encompasses the case of heterogeneous material stiffness $C(\boldsymbol{x})$ through Eqs. \eqref{eq:omega} and \eqref{eq:s_xi}. The streaming step introduced in Eq. \eqref{eq:streaming} is applied to all populations with the velocities given by Eq. \eqref{eq:d3q18}, which fully specifies the lattice Boltzmann formulation in the domain interior.

\subsection{Boundary formulations} \label{sec:lbm_bcs}

Building on the bulk formulation of the previous Section \ref{sec:lbm_interior}, we propose simple boundary formulations for axis-aligned boundaries. During streaming, each lattice node requires that, for every $\boldsymbol{c}_q \in\mathbb{V}$, the corresponding post-collision population $f_q^*$ arrives from its respective neighbor node. However, close to the boundary not all neighbors are present, and the so-called missing incoming populations need to be supplied by the boundary formulation. The two requirements of the boundary formulation are consistency with the physical boundary condition of the target problem (see Eqs. \eqref{eq:periodic}, \eqref{eq:dbc} and \eqref{eq:nbc}) and stability in conjunction with the lattice Boltzmann formulation in the domain interior. These two properties will be assessed in Sections \ref{sec:consistency_bcs} and \ref{sec:stability}, respectively.

In order to define the boundary formulations, we first introduce the node and index sets on which they operate. Based on our velocity set in Eq. \eqref{eq:d3q18} and on the streaming step in Eq. \eqref{eq:streaming}, we define the set of all boundary nodes as follows
\begin{equation}
    \label{eq:boundary_set}
    \mathbb{B} := \left\{ \boldsymbol{x}\in \mathbb{L} : \exists \boldsymbol{c}_q \in \mathbb{V} \text{ such that } \boldsymbol{x} - \boldsymbol{c}_q \Delta t \notin \mathbb{L} \right\},
\end{equation}
which contains all lattice nodes (see Eq. \eqref{eq:lattice}) that have at least one missing neighbor. The corresponding boundary index set $\mathcal{B}$ specifies which streaming directions are missing:
\begin{equation}
    \label{eq:boundary_map}
    \mathcal{B}(\boldsymbol{x}) := \left\{ q\in\qset : \boldsymbol{x} - \boldsymbol{c}_q \Delta t \notin \mathbb{L} \right\} \qquad \forall \boldsymbol{x} \in \mathbb{B}.
\end{equation}

In summary, the boundary formulations provide the missing incoming population for each $\boldsymbol{x}\in\mathbb{B}$ and each $q\in\mathcal{B}(\boldsymbol{x})$. In the following paragraphs, we summarize the different boundary formulations for  periodic, Dirichlet, and Neumann boundary conditions on axis-aligned boundaries.

\paragraph{Periodic boundary} In case of the periodic problem with Eq. \eqref{eq:periodic} each pair of opposite faces is  connected by periodicity. As a result, the outgoing populations on each face of the cubic domain are the missing incoming populations on the opposite face. Accordingly, we modify the streaming step in Eq. \eqref{eq:streaming} as follows
\begin{equation}
\label{eq:periodic_lattice}
f_q\left(\mathcal{P}(\boldsymbol{x} + \boldsymbol{c}_q \Delta t),t+\Delta t\right) =
f^*_q(\boldsymbol{x},t) \qquad \forall (\boldsymbol{x},t)\in \mathbb{L}\times \mathbb{T}
\text{ and } \forall q\in\qset,
\end{equation}
where the map $\mathcal{P}:\mathbb{R}^3\rightarrow[0,1)^3$ wraps a position periodically into the problem domain. It is defined component-wise as
\begin{equation}
\label{eq:periodic_def}
\left[\mathcal{P}(\boldsymbol{y})\right]_\alpha := y_\alpha - \lfloor y_\alpha \rfloor
\qquad \forall \alpha=1,2,3,
\end{equation}
where $\lfloor\bullet\rfloor$ denotes the floor function, so that $\mathcal{P}(\boldsymbol{x} +
\boldsymbol{c}_q \Delta t)\in\mathbb{L}$ for all $\boldsymbol{x}\in\mathbb{L}$ and all
$q\in\qset$.

\paragraph{Dirichlet and Neumann boundaries} The Dirichlet and Neumann boundary conditions of Eqs. \eqref{eq:dbc} and \eqref{eq:nbc} are realized by a bounce-back and an anti bounce-back scheme, respectively \cite{Ziegler1993,Ginzbourg1994,Ladd1994,Ginzburg2003,Kruger2017}. In both cases, each missing incoming population is obtained from the outgoing post-collision population with the opposite velocity at the same node, which is reflected at the boundary without (bounce-back) or with (anti bounce-back) a change of sign, plus a boundary source term that controls the boundary value. 
By the definitions of the boundary node and index sets (see Eqs. \eqref{eq:boundary_set} and \eqref{eq:boundary_map}), each missing incoming population crosses the domain boundary $\Gamma$ at its specific boundary intersection point $\boldsymbol{x}_b(\boldsymbol{x},q)\in\Gamma$, which, by the lattice definition in Eq. \eqref{eq:lattice}, lies half-way between the boundary node and its missing neighbor:
\begin{equation}
    \label{eq:halfway}
    \boldsymbol{x}_b(\boldsymbol{x},q) = \boldsymbol{x}- \tfrac{1}{2}\boldsymbol{c}_q \Delta t \qquad \forall \boldsymbol{x}\in \mathbb{B}\text{ and } \forall q\in \mathcal{B}(\boldsymbol{x}).
\end{equation}
With the opposite streaming index $\bar{q}$ defined as
\begin{equation}
    \label{eq:opposite}
    \bar{q}\in\qset \qquad \text{such that } \boldsymbol{c}_{\bar{q}} = -\boldsymbol{c}_q \quad \forall \boldsymbol{c}_q\in\mathbb{V},
\end{equation} 
the boundary formulations read, for all $(\boldsymbol{x},t)\in \mathbb{B}\times \mathbb{T}$ and
all $q \in \mathcal{B}(\boldsymbol{x})$,
\begin{alignat}{2}
\label{eq:bb}
f_q(\boldsymbol{x},t+\Delta t) &= f^*_{\bar{q}}(\boldsymbol{x},t) + 2 \frac{w_q}{\theta}\,
\ct_q \cdot \boldsymbol{u}_D(\boldsymbol{x}_b) &&\qquad \text{if }
\boldsymbol{x}_b\in\Gamma_D, \\
\label{eq:abb}
f_q(\boldsymbol{x},t+\Delta t) &= -f^*_{\bar{q}}(\boldsymbol{x},t) + 2 \frac{\Delta
t}{\Delta x} \frac{w_q}{\theta^2} \left( (2-|\ct_q|^2) \ct_q + (\ct_q + \boldsymbol{n})
\right) \cdot \boldsymbol{T}(\boldsymbol{x}_b) &&\qquad \text{if }
\boldsymbol{x}_b\in\Gamma_N,
\end{alignat}
where $f^*_{\bar{q}}$ is the outgoing post-collision population, $\boldsymbol{x}_b = \boldsymbol{x}_b(\boldsymbol{x},q)$ and $\boldsymbol{n}\in\mathbb{E}$
is the outward unit normal at $\boldsymbol{x}_b$ (see Eq. \eqref{eq:normal_set}). 
In Eq. \eqref{eq:abb}, the missing incoming populations with face velocities, $\boldsymbol{c}_q\in\mathbb{V}_f$, have $\ct_q=-\boldsymbol{n}$, so that $2-|\ct_q|^2=1$
and $\ct_q+\boldsymbol{n}=\boldsymbol{0}$, whereas those with edge velocities, $\boldsymbol{c}_q\in\mathbb{V}_e$, have $2-|\ct_q|^2=0$. The source term therefore switches
between its two contributions depending on the type of missing incoming population. For edge velocities, $\boldsymbol{x}_b$ can lie on an edge of the cube, where two faces with outward normals $\boldsymbol{n}_1$ and $\boldsymbol{n}_2$ meet. If both are Neumann faces,
Eq. \eqref{eq:abb} can be applied with the normal and the prescribed traction of either face: both choices yield the same source term, provided that the tractions
$\boldsymbol{T}_1$ and $\boldsymbol{T}_2$ prescribed on the two faces are compatible at the edge, i.\,e. $\boldsymbol{n}_2\cdot\boldsymbol{T}_1 =
\boldsymbol{n}_1\cdot\boldsymbol{T}_2$, as required by the symmetry of the stress tensor.
Finally,
Eqs. \eqref{eq:bb} and \eqref{eq:abb} share the general form 
\begin{equation}
    \label{eq:bb_structure}
    f_q(\boldsymbol{x},t+\Delta t) = \pm f^*_{\bar{q}}(\boldsymbol{x},t) + h_q(\boldsymbol{x}_b(\boldsymbol{x},q)) \qquad \forall (\boldsymbol{x},t)\in \mathbb{B}\times \mathbb{T} \text{ and } \forall q\in \mathcal{B}(\boldsymbol{x}),
\end{equation}
where the positive and the negative sign hold for the bounce-back and the anti bounce-back formulation, respectively, and $h_q$ is the corresponding boundary source term. The consistency analyses of Section \ref{sec:consistency_bcs} and \ref{app:acoustic} are based on this general form. 

\subsection{Model parametrization and initialization} \label{sec:parametetrization}

As will be shown in Sections \ref{sec:consistency_interior}, \ref{sec:consistency_bcs} and \ref{sec:stability}, the new lattice Boltzmann formulation summarized in Section \ref{sec:lbm_interior} is stable for any $\Delta t > 0$ and formally second-order consistent for any fixed ratio $\Delta t/\Delta x^2$, in both cases for any symmetric positive definite $S_\Lambda\in\mathbb{R}^{3\times 3}$ and $S_\Psi\in\mathbb{R}^{6\times 6}$ (see Eqs. \eqref{eq:omega} and \eqref{eq:s_xi}). This leaves open a large parameter space. Although these parameters do not influence the order of consistency, the particular choice of $S_\Lambda$, $S_\Psi$ and $\Delta t$ has an influence on the accuracy of the method, i.\,e. the constant in the discretization error. In this section, we propose simple and robust default values that enable reasonable accuracy across a wide range of linear elastic material properties. In Section \ref{sec:oscillatory} we show that, despite the stability of the formulation, there may exist an undamped oscillatory mode for certain boundary configurations. We therefore present a modified initialization procedure that is consistent and does not excite this mode.

\paragraph{Simple choice for $S_\Lambda$ and $S_\Psi$}

Based on the definition of the relaxation matrices $\Omega_\chi$ for $\chi\in \{\Xi,\Psi\}$ in Eq. \eqref{eq:omega}, we propose the following simple choice for the two symmetric positive definite matrices $S_\Psi$ and $S_\Lambda$  
\begin{alignat}{3}
    \label{eq:s_psi}
    S_\Psi &= \tau_\Psi g_\Psi \qquad &&\tau_\Psi>0, \\
    \label{eq:s_lambda}
    S_\Lambda &= \tau_\Lambda g_\Lambda \qquad &&\tau_\Lambda>0,
\end{alignat}
where $g_\Psi$ is the Gram matrix defined in Eq. \eqref{eq:gram}, and $g_\Lambda\in\mathbb{R}^{3\times 3}$ is the main diagonal block of $g_\Xi$ that corresponds to the fourth-order moments in $\boldsymbol{\Xi}$ (see Eq. \eqref{eq:xi_def}), i.\,e.
\begin{equation}
    \label{eq:g_lambda}
    g_\Xi = \left[ \begin{matrix} g_\Pi & g_{\Pi\Lambda} \\ g_{\Pi\Lambda}^T & g_\Lambda \end{matrix} \right].
\end{equation}
We will show in Proposition \ref{prop:g_spd} that $g_\Psi$ and $g_\Xi$ are symmetric positive definite, which further implies that $g_\Lambda$ is symmetric positive definite. Therefore, together with $\tau_\Psi>0$ and $\tau_\Lambda>0$ both Eqs. \eqref{eq:s_lambda} and \eqref{eq:s_psi} are valid choices. In order to illustrate the implication of Eq. \eqref{eq:s_psi}, we insert it into Eq. \eqref{eq:omega}, which yields
\begin{equation}
    \label{eq:omega_psi}
    \Omega_\Psi = \left(S_\Psi g_\Psi^{-1} + \tfrac{1}{2} I \right)^{-1} = \left( \tau_\Psi + \tfrac{1}{2} \right)^{-1} I =: \omega_\Psi I,
\end{equation}
where $\omega_\Psi=\left( \tau_\Psi + \tfrac{1}{2} \right)^{-1}\in(0,2)$ for any $\tau_\Psi>0$. From Eq. \eqref{eq:omega_psi} we therefore observe that Eq. \eqref{eq:s_psi} implies a classical BGK-like collision of the moment group $\boldsymbol{\Psi}$ with one common relaxation rate $\omega_\Psi$. The same does not hold for the choice of Eq. \eqref{eq:s_lambda}: since the
fourth-order moments in $\boldsymbol{\Xi}$ are not $W$-orthogonal to the second-order ones,
i.\,e. $g_{\Pi\Lambda}\neq 0$ in Eq. \eqref{eq:g_lambda}, the relaxation matrix $\Omega_\Xi$ does not decouple, and $\tau_\Lambda$ only plays the role of a nominal relaxation time. Motivated by \cite{Lallemand2000,dHumieres2001}, we select 
\begin{equation}
    \label{eq:omega_eq}
    \omega_\Psi = \omega_\Lambda = 1 \quad \Leftrightarrow \quad \tau_\Psi = \tau_\Lambda = \tfrac{1}{2},
\end{equation}
where $\omega_\Lambda:=\left( \tau_\Lambda + \tfrac{1}{2} \right)^{-1}\in(0,2)$ is the nominal relaxation rate that corresponds to $\tau_\Lambda>0$; unlike $\omega_\Psi$, it is not the
relaxation rate of any moment.

\paragraph{Time step size} In order to achieve a reasonable level of accuracy in a wide range of possible materials, we fix the product of the relaxation times of the second-order moments and of the higher-order moments  \cite{Ginzburg2005}. Together with Eq. \eqref{eq:omega_eq}, we empirically determine
\begin{equation}
    \label{eq:magic}
    \tau_{\Pi,ref} \tau_\Psi = \tfrac{1}{8} \quad \Rightarrow \quad \tau_{\Pi,ref} = \tfrac{1}{4},
\end{equation}
as a suitable choice. $\tau_{\Pi,ref}$ in Eq. \eqref{eq:magic} refers to a representative relaxation time of the second-order moments, which are included in $\boldsymbol{\Xi}$ (see Eq. \eqref{eq:xi_def}). Generally, the spectrum of the material stiffness $C(\boldsymbol{x})$ spans a range of values at every $\boldsymbol{x}\in\mathbb{L}$, which can also vary in space. Therefore, we relate $\tau_{\Pi,ref}$ to the stiffest material mode in all $\boldsymbol{x}\in\mathbb{L}$. Neglecting the coupling between the second- and fourth-order moments in $\Omega_\Xi$, the relaxation times of the second-order moments are the eigenvalues of $\tfrac{\Delta t}{\Delta x^2}\theta\, C(\boldsymbol{x})\, g_\Pi^{-1}$, and
we define $\tau_{\Pi,ref}$ as the largest of them:
\begin{equation}
    \label{eq:amax}
    \tau_{\Pi,ref} = \theta \frac{\Delta t}{\Delta x^2} \max_{\boldsymbol{x}\in\mathbb{L}} \rho\left( g_\Pi^{-1/2} C(\boldsymbol{x}) g_\Pi^{-1/2} \right) =: \theta \frac{\Delta t}{\Delta x^2} a_{max},
\end{equation}
where $\rho(\bullet)$ is the spectral radius and $g_\Pi$ the symmetric positive definite main diagonal block related to the second-order moments in $\boldsymbol{\Xi}$ (see Eq. \eqref{eq:g_lambda}). Together with Eq. \eqref{eq:magic}, we determine the time step size as 
\begin{equation}
    \label{eq:time_select}
    \Delta t = \frac{\tau_{\Pi,ref} \Delta x^2}{ \theta a_{max}} = \frac{3}{4}\frac{\Delta x^2}{a_{max}}.
\end{equation}
Note that Eq. \eqref{eq:time_select} makes the lattice Boltzmann formulation  scale-invariant, in the sense that any scaling of the material stiffness, i.\,e. $C(\boldsymbol{x})\rightarrow \xi C(\boldsymbol{x})$ for any $\xi>0$, is completely absorbed by the time step size and therefore leaves the collision operator unchanged.

\paragraph{Initialization} As motivated in Section \ref{sec:elastostatics}, we limit ourselves to a zero initial condition (see Eq. \eqref{eq:u_init}), because we are only interested in the steady-state solution of Eq. \eqref{eq:pde}. However, this initial condition is in general incompatible with nonzero boundary values (see Eqs. \eqref{eq:dbc} and \eqref{eq:nbc}), in the sense that the solution of Eq. \eqref{eq:pde} is then non-smooth at $\Gamma\times\{0\}$. Additionally, in Section \ref{sec:oscillatory} we show that, for certain boundary configurations, there exists an undamped oscillatory mode that is excited by an incompatible initial condition. In both cases, the second-order consistency established in Section \ref{sec:consistency} does not apply because it relies on smooth solutions.

Therefore, we propose the following initialization procedure that is consistent with the zero initial condition of Eq. \eqref{eq:u_init} and does not excite the oscillatory mode. First, we initialize with
\begin{equation}
    \label{eq:f_init}
    f_q (\boldsymbol{x},0) = 0 \qquad \forall \boldsymbol{x}\in\mathbb{L} \text{ and } \forall q\in\qset,
\end{equation}
which is formally second-order consistent with Eq. \eqref{eq:u_init} (see Section \ref{sec:consistency_interior}). Next, in order to avoid exciting the oscillatory mode, we propose a modified first time step
\begin{equation}
    \label{eq:f1_mod}
    f_q(\boldsymbol{x},\Delta t) \leftarrow \tfrac{1}{2} f_q(\boldsymbol{x},\Delta t) \qquad \forall \boldsymbol{x}\in\mathbb{L} \text{ and } \forall q\in\qset,
\end{equation}
where we halve the result of the original first time step. Together with the zero initialization in Eq. \eqref{eq:f_init}, we can interpret Eq. \eqref{eq:f1_mod} as a time step with halved boundary values and half body load. As will be shown in Section \ref{sec:oscillatory}, this prevents the excitation of the oscillatory mode.

\section{Consistency analysis} \label{sec:consistency} 

In this section, we investigate the consistency of the lattice Boltzmann formulation with the target problem in Eq. \eqref{eq:pde}. To this end, we apply the asymptotic expansion technique \cite{Junk2004,Junk2005,Yang2007,Geier2015cum,Boolakee2023,Boolakee2023a} with a regular expansion ansatz up to some required order. As discussed in \cite{Junk2004,Junk2005,Junk2005BC,Boolakee2023a}, an advantage of the asymptotic expansion ansatz is that it decouples potential higher-order inconsistencies at the boundaries from the leading-order results in the domain interior. Additionally, we assume that all coefficient functions in the expansion are sufficiently smooth and bounded, which makes the analysis formal in character. In this sense, we establish formal second-order consistency of the formulation in the domain interior in Section \ref{sec:consistency_interior} and subsequently continue with the boundary formulations in Section \ref{sec:consistency_bcs}. In \ref{app:acoustic} we further present an analogous analysis of a modified formulation under acoustic scaling, whose leading order satisfies a different governing equation. Since both problems have the same steady state, both formulations are suitable candidates to approximate 3D linear elastostatics. Before we start, we first establish in Section \ref{sec:properties} some fundamental results that will be required throughout the analysis.

\subsection{Properties of the LBM formulation} \label{sec:properties}

As mentioned in Section \ref{sec:lbm_interior}, we select the weights $w_q$ according to Eq. \eqref{eq:weights_speed} to improve the lattice isotropy for the given velocity set $\mathbb{V}$ (see Eq. \eqref{eq:d3q18}) \cite{Lallemand2000,Kruger2017}. The dimensionless lattice temperature $\theta$, whose value is given in Eq. \eqref{eq:weights_speed}, is defined as 
\begin{equation}
    \label{eq:theta}
    \theta := \sum_{q\in\qset} \tilde{c}_{q,\alpha}^2 w_q \qquad \forall \alpha=1,2,3,
\end{equation}
with the normalized lattice velocities $\ct_q$ introduced in Eq. \eqref{eq:c_lattice} for each $\boldsymbol{c}_q\in\mathbb{V}$. For the weights  in Eq. \eqref{eq:weights_speed}, we further observe that
\begin{equation}
    \label{eq:theta_sqr}
    \sum_{q\in\qset} \tilde{c}_{q,\alpha}^2 \tilde{c}_{q,\beta}^2 w_q = \theta^2 \qquad \forall \alpha,\beta=1,2,3 \text{ and } \alpha\neq \beta.
\end{equation}
Moreover, 
\begin{equation}
\label{eq:added}
\sum_{q\in\qset} \tilde{c}_{q,\alpha}
\tilde{c}_{q,\beta}\, w_q = 0 \qquad \forall \alpha,\beta=1,2,3 \text{ and } \alpha\neq\beta,
\end{equation}
because the velocity set and the
weights are invariant under the reflection of a single coordinate,
$\tilde{c}_{q,\alpha}\rightarrow-\tilde{c}_{q,\alpha}$.
Together with Eq. \eqref{eq:theta}, this determines the Gram matrix of the first-order moments (see Eqs. \eqref{eq:gram} and \eqref{eq:r_j}) as
\begin{equation}
    \label{eq:g_j}
    g_j = R_j W R_j^T = \theta I.
\end{equation}
Lastly, the weights are even and the lattice velocities are odd with respect to the opposite index, i.\,e. $w_{\bar{q}} = w_q$ and $\ct_{\bar{q}} = -\ct_q$ for all $q\in\qset$ (see Eqs. \eqref{eq:weights_speed} and \eqref{eq:opposite}). Therefore, any odd moment of the
weights vanishes, e.\,g.
\begin{equation}
\label{eq:odd}
\sum_{q\in\qset} \tilde{c}_{q,\alpha}\, w_q = 0 \qquad \forall \alpha=1,2,3.
\end{equation}
The following proposition states this property in general form. Subsequently, we establish further propositions that will be useful in the remainder of this paper. 

\begin{prop}
    \label{prop:parity}
    Let $Q=|\mathbb{V}|$ be the size of the velocity set in Eq. \eqref{eq:d3q18} and $\bar{q}$ the opposite index  defined in Eq. \eqref{eq:opposite}. A vector $\boldsymbol{v}^+\in\mathbb{R}^Q$ is even if its components satisfy $v^+_{\bar{q}} = v^+_q$ for all $q\in\qset$, and a vector $\boldsymbol{v}^-$ is odd if $v^-_{\bar{q}} = -v^-_q$ for all $q\in\qset$. For any even $\boldsymbol{v}^+$ and any odd $\boldsymbol{v}^-$, we have
    \begin{equation}
        \boldsymbol{v}^{+T} \boldsymbol{v}^- = 
        \sum_{q\in\qset} v^+_q v^-_q = 0.
    \end{equation}
\end{prop}

\begin{proof}
By Eq. \eqref{eq:opposite}, the map $q\mapsto\bar{q}$ is a bijection of $\qset$ onto itself. The sum can therefore equally be taken over the opposite indices, which gives
\begin{equation}
\sum_{q\in\qset} v^{+}_q v^{-}_q = \sum_{q\in\qset} v^{+}_{\bar{q}} v^{-}_{\bar{q}} =
-\sum_{q\in\qset} v^{+}_q v^{-}_q,
\end{equation}
    where the last step uses the even and odd properties of $\boldsymbol{v}^+$ and $\boldsymbol{v}^-$, respectively. Hence, the sum vanishes.
\end{proof}

\begin{remark}
\label{rem:parity}
The moment-generating matrices and the reconstruction matrices have the following parity. By
Eqs. \eqref{eq:r_j}--\eqref{eq:r_psi}, the rows of $R_j$ and $R_\Psi$ are odd vectors and
the rows of $R_\Xi$ are even vectors. Because the weights are even, Eq. \eqref{eq:b}
implies the same for the columns of $B_j$, $B_\Psi$ and $B_\Xi$, respectively. Moreover,
multiplying each component of an even vector by $\tilde{c}_{q,\alpha}$ yields an odd
vector, and vice versa, because $\tilde{c}_{\bar{q},\alpha} = -\tilde{c}_{q,\alpha}$.
\end{remark}

\begin{prop}
    \label{prop:orth}
    The moment groups are mutually $W$-orthogonal, i.\,e.
    \begin{equation}
        R_\chi W R_\zeta^T = 0 \qquad \forall \chi,\zeta\in \{j,\Xi,\Psi\} \text{ and } \chi\neq \zeta,
    \end{equation}
    with the moment-generating matrices $R_\chi$ and the weight matrix $W$ introduced in Eqs. \eqref{eq:r_j}--\eqref{eq:r_psi} and \eqref{eq:w}, respectively.
\end{prop}

\begin{proof}
    Because $W$ is symmetric, we have $R_\chi W R_\zeta^T = \left(R_\zeta W R_\chi^T\right)^T$ for any $\chi,\zeta\in\{j,\Xi,\Psi\}$, and therefore need to check only one variant of each pairing. By Remark \ref{rem:parity}, the rows of $R_\Xi$ are even vectors and, because the weights are even, so are the columns of $W R_\Xi^T$, whereas the rows of $R_j$ and $R_\Psi$ are odd vectors. Therefore, every component of $R_j W R_\Xi^T$ and of $R_\Psi W R_\Xi^T$ is an inner product between an odd and an even vector, and both products vanish by Proposition \ref{prop:parity}. 

    For the remaining product $R_j W R_\Psi^T$, we insert the definitions in Eqs. \eqref{eq:r_j}
and \eqref{eq:r_psi} and obtain, for all $\alpha,\beta,\gamma=1,2,3$ with $\beta\neq\gamma$,
\begin{equation}
\sum_{q\in\qset} \tilde{c}_{q,\alpha}(\tilde{c}_{q,\beta} \tilde{c}_{q,\gamma}^2 -
\theta \tilde{c}_{q,\beta}) w_q = \sum_{q\in\qset} \tilde{c}_{q,\alpha}\tilde{c}_{q,\beta}
\tilde{c}_{q,\gamma}^2\, w_q - \theta \sum_{q\in\qset}
\tilde{c}_{q,\alpha}\tilde{c}_{q,\beta}\, w_q.
\end{equation}
For $\alpha=\beta$, the two sums on the right-hand side equal $\theta^2$ and $\theta$ by
Eqs. \eqref{eq:theta_sqr} and \eqref{eq:theta}, respectively. For $\alpha\neq\beta$, the
second sum vanishes by Eq. \eqref{eq:added}. The first sum
reduces to the same identity if $\alpha=\gamma$, because $\tilde{c}_{q,\gamma}^3 =
\tilde{c}_{q,\gamma}$ (see Eq. \eqref{eq:aliasing}), and its summand vanishes for every
$q\in\qset$ if $\alpha$, $\beta$ and $\gamma$ are all distinct (see Eq.
\eqref{eq:aliasing}). In all three cases the right-hand side is zero, which establishes
$R_j W R_\Psi^T = 0$.

\end{proof}

\begin{prop}
    \label{prop:g_spd}
    The Gram matrix $g_\chi = R_\chi W R_\chi^T$ is symmetric positive definite for all $\chi\in\{j,\Xi,\Psi\}$, with the moment-generating matrices $R_\chi$ and the weight matrix $W$ introduced in Eqs. \eqref{eq:r_j}--\eqref{eq:r_psi} and \eqref{eq:w}, respectively.
\end{prop}

\begin{proof}
    Symmetry follows immediately from the symmetry of $W$ (see Eq. \eqref{eq:w}). Let $P_\chi$ denote the number of rows of $R_\chi$, i.\,e. $P_j=3$, $P_\Xi=9$ and $P_\Psi=6$ (see Eq. \eqref{eq:r}), and let $\boldsymbol{\phi}_p^T$ with $p\in\llbracket 0,P_\chi-1\rrbracket$ denote the $p$-th row of $R_\chi$ (see Eqs. \eqref{eq:r_j}--\eqref{eq:r_psi}). For any $\boldsymbol{a}\in\mathbb{R}^{P_\chi}$ with $\boldsymbol{a}\neq \boldsymbol{0}$, we obtain
    \begin{equation}
        \boldsymbol{v} := R_\chi^T \boldsymbol{a} = \sum_{p\in\llbracket 0,P_\chi-1\rrbracket} a_p \boldsymbol{\phi}_p \neq \boldsymbol{0},
    \end{equation}
    because all moment-generating vectors $\boldsymbol{\phi}_p$ are linearly independent (see Section \ref{sec:lbm_interior}). 
    Since all weights are positive, $W$ in Eq. \eqref{eq:w} is positive definite, and we obtain
    \begin{equation}
        \label{eq:g_spd}
        \boldsymbol{a}^T g_\chi \boldsymbol{a} = (R_\chi^T \boldsymbol{a})^T W R_\chi^T\boldsymbol{a} = \boldsymbol{v}^T W \boldsymbol{v} > 0 \qquad \forall \chi\in\{j,\Xi,\Psi\}.
    \end{equation}
\end{proof}

\begin{prop}
    \label{prop:b}
    Let $B_\chi$ for $\chi\in\{ j,\Xi,\Psi \}$ be the reconstruction matrices defined in Eq. \eqref{eq:b}. For the moment-generating matrices $R_\chi$ with $\chi\in\{ j,\Xi,\Psi \}$ introduced in Eqs. \eqref{eq:r_j}--\eqref{eq:r_psi}, we have
    \begin{equation}
        R_\chi B_\zeta = \left\{ \begin{array}{ll}
        I, & \quad \chi=\zeta, \\
        0, & \quad \chi\neq \zeta,
        \end{array} \right. \qquad \forall \chi,\zeta\in\{ j,\Xi,\Psi \}.
    \end{equation}
    In particular, we have
    \begin{equation}
        \label{eq:f_decomposition}
        \boldsymbol{f} = B_j \boldsymbol{j} + B_\Xi \boldsymbol{\Xi} + B_\Psi\boldsymbol{\Psi},
    \end{equation}
    where $\boldsymbol{f}\in\mathbb{R}^Q$ is the population vector and $\boldsymbol{j}$, $\boldsymbol{\Xi}$ and $\boldsymbol{\Psi}$ the moment groups introduced in Eq. \eqref{eq:r}.
\end{prop}

\begin{proof}
    From Eq. \eqref{eq:b}, we have $B_\chi = W R_\chi^T g_\chi^{-1}$, where $W$ is the weight matrix of Eq. \eqref{eq:w} and, for each $\chi\in\{ j,\Xi,\Psi\}$, $R_\chi$ are the moment-generating matrices introduced in Eqs. \eqref{eq:r_j}--\eqref{eq:r_psi} and $g_\chi$ the Gram matrices defined in Eq. \eqref{eq:gram}. By Proposition \ref{prop:g_spd}, each $g_\chi$ is positive definite, which makes $B_\chi$ well-defined. We have
    \begin{equation}
        R_\chi B_\chi = R_\chi W R_\chi^T g_\chi^{-1} = g_\chi g_\chi^{-1} = I,
    \end{equation}
    where we used the definition of $g_\chi$ in Eq. \eqref{eq:gram}. In contrast, with Proposition \ref{prop:orth}, we observe
    \begin{equation}
        R_\chi B_\zeta = R_\chi W R_\zeta^T g_\zeta^{-1} = 0, \qquad \forall \chi,\zeta\in\{ j,\Xi,\Psi \} \text{ and } \chi\neq \zeta.
    \end{equation}
    In order to establish the second result, we apply $R_\chi$ for each $\chi\in \{j,\Xi,\Psi\}$ to the difference between the left- and right-hand sides of Eq. \eqref{eq:f_decomposition}. By the first result and Eq. \eqref{eq:r}, the outcome is zero in each case. Hence, $R$ maps this difference to zero and, because $R$ is invertible, the difference itself vanishes.
\end{proof}

\begin{prop}
    \label{prop:omega}
    For each $\chi\in\{\Xi,\Psi\}$, the matrix $S_\chi g_\chi^{-1} + \tfrac{1}{2} I$ is
invertible, so that $\Omega_\Xi$ and $\Omega_\Psi$ in Eq. \eqref{eq:omega} are
well-defined. Moreover, $\Omega_\Xi$ and $\Omega_\Psi$ are invertible.
\end{prop}

\begin{proof}
    Let $S_\Xi$ and $S_\Psi$ be symmetric positive definite as required in Eq. \eqref{eq:omega}. By Proposition \ref{prop:g_spd}, the Gram matrices $g_\Xi$ and $g_\Psi$ defined in Eq. \eqref{eq:gram} are symmetric positive definite as well. We write
    \begin{equation}
        S_\chi g_\chi^{-1} + \tfrac{1}{2} I  =  \left( S_\chi + \tfrac{1}{2} g_\chi \right) g_\chi^{-1}   \qquad \forall \chi\in\{\Xi,\Psi\}.
    \end{equation}
    The first factor is the sum of two symmetric positive definite matrices and is therefore invertible, and so is the second factor. Hence, the product is invertible with the inverse $\Omega_\chi = g_\chi \left( S_\chi + \tfrac{1}{2} g_\chi \right)^{-1}$, and $\Omega_\chi$ is in turn invertible with
    \begin{equation}
        \label{eq:omega_inv}
        \Omega_\chi^{-1} = \left( S_\chi + \tfrac{1}{2} g_\chi \right)g_\chi^{-1}.
    \end{equation}
\end{proof}

\subsection{Consistency in the domain interior} \label{sec:consistency_interior}

In this section, we perform the formal asymptotic analysis of the lattice Boltzmann formulation for 3D linear elastostatics in the diffusive scaling. Combining the streaming of Eq. \eqref{eq:streaming} and the collision of Eq. \eqref{eq:collision_elastostatics}, we summarize one time step in the domain interior as
\begin{equation}
    \label{eq:lbm_interior}
        f_q(\boldsymbol{x}+ \boldsymbol{c}_q \Delta t,t + \Delta t) = \sum_{r\in\qset} \left[ I - B_\Xi \Omega_\Xi R_\Xi - B_\Psi \Omega_\Psi R_\Psi \right]_{qr} f_r(\boldsymbol{x},t) + \Delta t \left[B_j \boldsymbol{b} \right]_q \qquad \forall (\boldsymbol{x},t)\in \mathbb{L} \times \mathbb{T} \text{ and } \forall q\in\qset.
    \end{equation}
\paragraph{Goal and strategy} The goal is to formally establish the second-order consistency of Eq. \eqref{eq:lbm_interior} with the target governing Eq. \eqref{eq:pde}. The main steps of the analysis follow the same procedure as in \cite{Junk2005,Boolakee2023a} and are briefly summarized below:
\begin{enumerate}
    \item First, we introduce the smallness parameter $\varepsilon$ that relates the grid spacing and time step size in the diffusive scaling \cite{Sone1990,Junk2005,Geier2015cum}, i.\,e.
        \begin{equation}
            \label{eq:scaling}
            \Delta x = \varepsilon, \qquad \Delta t = \lambda \varepsilon^2,
        \end{equation}
        where $\lambda>0$ is introduced to enable a free scaling between grid spacing and time step size. Therefore, the analysis describes the behavior of the numerical solution for $\Delta x\rightarrow 0$, when the time step size follows the diffusive scaling $\Delta t = \lambda \Delta x^2$ with some fixed but arbitrary $\lambda>0$. With this scaling, $S_\Xi$ in Eq. \eqref{eq:s_xi} does not depend on $\varepsilon$ if $S_\Lambda$ is chosen independently of $\Delta x$. We assume the same for $S_\Psi$, so that the relaxation matrices $\Omega_\Xi$ and $\Omega_\Psi$ do not depend on $\varepsilon$ either. In \ref{app:acoustic} we discuss the analysis of a modified formulation in the acoustic scaling. 
    \item Next, we assume a regular asymptotic expansion ansatz of the populations $f_q$ as follows
        \begin{equation}
            \label{eq:ansatz}
            f_q(\boldsymbol{x},t) = f_q^{(0)}(\boldsymbol{x},t) + \varepsilon f_q^{(1)}(\boldsymbol{x},t) + \varepsilon^2 f_q^{(2)}(\boldsymbol{x},t) + \varepsilon^3 f_q^{(3)}(\boldsymbol{x},t)+ \mathcal{O}\left(\varepsilon^4\right) \quad \forall (\boldsymbol{x},t)\in \mathbb{L} \times \mathbb{T} \text{ and } \forall q\in\qset,
        \end{equation}
        where the coefficient functions $f_q^{(s)}:(0,1)^3\times (0,t_f)\rightarrow \mathbb{R}$ with $s=0,\dots,3$ are smooth and do not depend on the smallness parameter $\varepsilon$. Therefore, the truncated expansion is a smooth function on $(0,1)^3\times (0,t_f)$, which approximates the populations $f_q$ on $\mathbb{L}\times\mathbb{T}$. It turns out that a third-order expansion is sufficient to establish all results in this section. Because each coefficient function needs to be sufficiently differentiable and bounded, this entire analysis is formal in nature.
    \item Finally, we introduce the diffusive scaling assumption and the expansion ansatz into the lattice Boltzmann formulation in Eq. \eqref{eq:lbm_interior} and perform a truncated Taylor expansion around some $(\boldsymbol{x},t)\in (0,1)^3 \times (0,t_f)$, which relies on the differentiability of each coefficient function in Eq. \eqref{eq:ansatz}. Subsequently, we determine the conditions that each coefficient function needs to satisfy such that the ansatz is an accurate description of Eq. \eqref{eq:lbm_interior} up to some order in the smallness parameter $\varepsilon$. As a result, we establish formal second-order consistency of the moment $\jbar$ (see Eq. \eqref{eq:jbar}) with the exact solution of Eq. \eqref{eq:pde} in the domain interior.
\end{enumerate}

Executing the above steps and together with $\boldsymbol{c}_q \Delta t = c \ct_q \Delta t = \ct_q \Delta x = \ct_q \varepsilon$ (see Eqs. \eqref{eq:velocity_set}, \eqref{eq:c_lattice} and \eqref{eq:scaling}), we obtain
\begin{equation}
    \label{eq:expansion}
    \begin{split}
        &\varepsilon (\ct_q \cdot \nabla) f_q^{(0)} + \varepsilon^2 \left( (\ct_q \cdot \nabla) f_q^{(1)} + \lambda \partial_t f_q^{(0)} + \tfrac{1}{2} (\ct_q \cdot \nabla)^2 f_q^{(0)} \right) \\
        & \quad+ \varepsilon^3 \left( (\ct_q \cdot \nabla) f_q^{(2)} + \lambda \partial_t f_q^{(1)} + \tfrac{1}{2} (\ct_q \cdot \nabla)^2 f_q^{(1)} + \lambda \partial_t (\ct_q \cdot \nabla) f_q^{(0)} + \tfrac{1}{6} (\ct_q \cdot \nabla)^3 f_q^{(0)} \right) \\ &\quad+ \sum_{r\in\qset} \left[ B_\Xi \Omega_\Xi R_\Xi + B_\Psi \Omega_\Psi R_\Psi \right]_{qr} \left( f_r^{(0)} + \varepsilon f_r^{(1)} + \varepsilon^2 f_r^{(2)} + \varepsilon^3 f_r^{(3)}\right) - \lambda \varepsilon^2 \left[B_j \boldsymbol{b}\right]_q  =  \mathcal{O}\left(\varepsilon^4\right) \qquad \forall q\in\qset,
    \end{split}
\end{equation}
where we have partially grouped the terms by their order in $\varepsilon$ and $(\ct_q \cdot \nabla) := \sum_{\alpha=1}^3 \tilde{c}_{q,\alpha}\partial_\alpha$ denotes the derivative in
the direction of $\ct_q$, with $\partial_\alpha$ as the partial derivative with respect to the $\alpha$-th coordinate. Also note that each term in Eq. \eqref{eq:expansion} is evaluated at the common expansion point $(\boldsymbol{x},t)\in(0,1)^3 \times (0,t_f)$, which we will, however, omit for the remainder of this section. In vector notation, the operator $(\ct
\cdot \nabla)$ acts component-wise, i.\,e. $\left[(\ct \cdot \nabla)\boldsymbol{v}\right]_q :=
(\ct_q \cdot \nabla) v_q$ for all $q\in\qset$, and Eq. \eqref{eq:expansion} reads
\begin{equation}
    \label{eq:expansion_compact}
    \begin{split}
        &\varepsilon (\ct \cdot \nabla) \boldsymbol{f}^{(0)} + \varepsilon^2 \left( (\ct \cdot \nabla) \boldsymbol{f}^{(1)} + \lambda \partial_t \boldsymbol{f}^{(0)} + \tfrac{1}{2} (\ct \cdot \nabla)^2 \boldsymbol{f}^{(0)} \right) \\
        &\quad + \varepsilon^3 \left( (\ct \cdot \nabla) \boldsymbol{f}^{(2)} + \lambda \partial_t \boldsymbol{f}^{(1)} + \tfrac{1}{2} (\ct \cdot \nabla)^2 \boldsymbol{f}^{(1)} + \lambda \partial_t (\ct \cdot \nabla) \boldsymbol{f}^{(0)} + \tfrac{1}{6} (\ct \cdot \nabla)^3 \boldsymbol{f}^{(0)} \right) \\ &\quad+ \left( B_\Xi \Omega_\Xi R_\Xi + B_\Psi \Omega_\Psi R_\Psi \right) \left( \boldsymbol{f}^{(0)} + \varepsilon \boldsymbol{f}^{(1)} + \varepsilon^2 \boldsymbol{f}^{(2)} + \varepsilon^3 \boldsymbol{f}^{(3)}\right) - \lambda \varepsilon^2 B_j \boldsymbol{b}  =  \mathcal{O}\left(\varepsilon^4\right).
    \end{split}
\end{equation}
In order to compute moments of Eq. \eqref{eq:expansion_compact}, we multiply the expression with the corresponding moment-generating matrix. As an example, first-order moments are obtained by multiplying Eq. \eqref{eq:expansion_compact} with $R_j$ introduced in Eq. \eqref{eq:r_j}.

Because the coefficient functions do not depend on $\varepsilon$, Eq. \eqref{eq:expansion_compact} can only hold for all small $\varepsilon$ if the terms of each order in $\varepsilon$ vanish separately. At each order, these terms consist of the collision term applied to the coefficient function of that order and of derivatives of the lower-order coefficient functions. 
The asymptotic expansion ansatz naturally extends to the moments through Eq. \eqref{eq:r}, with the coefficient functions $\boldsymbol{j}^{(s)} := R_j\boldsymbol{f}^{(s)}$, $\boldsymbol{\Xi}^{(s)} := R_\Xi\boldsymbol{f}^{(s)}$ and $\boldsymbol{\Psi}^{(s)} := R_\Psi\boldsymbol{f}^{(s)}$ for $s=0,\dots,3$. Here and in the following, the order of a term refers to its order in $\varepsilon$, whereas the order of a moment refers to the degree of its moment-generating polynomial (see Section \ref{sec:algorithm}).
In the following, we identify the coefficient functions incrementally, starting with the lowest order in $\varepsilon$, by calculating moments of the terms of each order: applying $R_\Xi$ and $R_\Psi$ determines $\boldsymbol{\Xi}^{(s)}$ and $\boldsymbol{\Psi}^{(s)}$ from the lower-order coefficient functions, whereas applying $R_j$ eliminates the collision term by Proposition \ref{prop:b} and yields a condition on the lower-order coefficient functions.

\paragraph{Zeroth-order terms} Applying $R_\Xi$ and $R_\Psi$ to the zeroth-order terms gives
\begin{align}
    \Omega_\Xi \boldsymbol{\Xi}^{(0)} &= \boldsymbol{0}, \\
    \Omega_\Psi \boldsymbol{\Psi}^{(0)} &= \boldsymbol{0},
\end{align}
where we used the orthogonality property in Proposition \ref{prop:b}. Because $\Omega_\Xi$ and $\Omega_\Psi$ are invertible (see Proposition \ref{prop:omega}), we conclude that
\begin{align}
    \label{eq:xi0}
    \boldsymbol{\Xi}^{(0)} &= \boldsymbol{0}, \\
    \label{eq:psi0}
     \boldsymbol{\Psi}^{(0)} &= \boldsymbol{0}.
\end{align}
Note that the first-order moments of the zeroth-order terms in Eq. \eqref{eq:expansion_compact} yield no information, so that $\boldsymbol{j}^{(0)}$ remains unspecified. Based on Proposition \ref{prop:b}, we write
\begin{equation}
    \boldsymbol{f}^{(0)} = B_j \boldsymbol{j}^{(0)} + B_\Xi \boldsymbol{\Xi}^{(0)} + B_\Psi \boldsymbol{\Psi}^{(0)} = B_j \boldsymbol{j}^{(0)},
\end{equation}
where we have used Eqs. \eqref{eq:xi0} and \eqref{eq:psi0}. With Eq. \eqref{eq:g_j} and the definition for $B_j$ (see Eq. \eqref{eq:b}) we obtain
\begin{equation}
    \label{eq:f0}
    \boldsymbol{f}^{(0)} = B_j \boldsymbol{j}^{(0)} = W R_j^T g_j^{-1} \boldsymbol{j}^{(0)} = \tfrac{1}{\theta}W R_j^T \boldsymbol{j}^{(0)} \quad \Leftrightarrow \quad f_q^{(0)} = \tfrac{1}{\theta} w_q \sum_{\alpha=1}^3 \tilde{c}_{q,\alpha} j_\alpha^{(0)} \qquad \forall q\in\qset.
\end{equation}
The equivalence with the component-wise notation follows from Eq. \eqref{eq:r_j}.

\paragraph{First-order terms} Continuing to the first-order terms in Eq. \eqref{eq:expansion_compact}, we obtain for the $\boldsymbol{\Xi}$ and $\boldsymbol{\Psi}$-moments:
\begin{align}
    \label{eq:xi1_int}
    \Omega_\Xi \boldsymbol{\Xi}^{(1)} &+ R_\Xi (\ct \cdot \nabla) \boldsymbol{f}^{(0)} = \boldsymbol{0}, \\
    \label{eq:psi1_int}
    \Omega_\Psi \boldsymbol{\Psi}^{(1)} &+ R_\Psi (\ct \cdot \nabla) \boldsymbol{f}^{(0)} = \boldsymbol{0}.
\end{align}
In order to better understand the above expressions, we investigate $(\ct \cdot \nabla)\boldsymbol{f}^{(0)}$ by replacing $\boldsymbol{f}^{(0)}$ with Eq. \eqref{eq:f0} and obtain
\begin{equation}
    \label{eq:div_f0_derivation}
    \left[(\ct \cdot \nabla)\boldsymbol{f}^{(0)} \right]_q = \tfrac{1}{\theta} w_q \sum_{\alpha,\beta=1}^3 \tilde{c}_{q,\alpha} \tilde{c}_{q,\beta} \partial_\alpha j_\beta^{(0)} = \tfrac{1}{\theta} w_q \sum_{\alpha,\beta=1}^3 \tilde{c}_{q,\alpha} \tilde{c}_{q,\beta} \tfrac{1}{2} \left(\partial_\alpha j_\beta^{(0)} + \partial_\beta j_\alpha^{(0)} \right) =: \tfrac{1}{\theta} w_q \sum_{\substack{\alpha,\beta=1 \\ \alpha\leq\beta}}^3 \tilde{c}_{q,\alpha} \tilde{c}_{q,\beta} \epsilon(\boldsymbol{j}^{(0)})_{\alpha\beta},
\end{equation}
where we introduced the linear strain $\boldsymbol{\epsilon}(\boldsymbol{j}^{(0)})$ in Voigt notation with doubled shear strain components \cite{Timoshenko1970} (see also Section \ref{sec:elastostatics}). Comparing the result with the definition of $R_\Xi$ in Eq. \eqref{eq:r_xi}, we see that the above sum is equivalent to applying the first six columns of $R_\Xi^T$ to the strain vector $\boldsymbol{\epsilon}(\boldsymbol{j}^{(0)})$. To express this, we define
\begin{equation}
    \label{eq:j}
    J := \left[ \begin{matrix}
        I \\ 0
    \end{matrix}\right] \in\mathbb{R}^{9 \times 6}, 
\end{equation}
so that by Eq. \eqref{eq:f0} and the previous result we obtain
\begin{equation}
    \label{eq:div_f0}
    (\ct \cdot \nabla)\boldsymbol{f}^{(0)} = (\ct \cdot \nabla)B_j\boldsymbol{j}^{(0)} = \tfrac{1}{\theta}(\ct \cdot \nabla) W R_j^T \boldsymbol{j}^{(0)} = \tfrac{1}{\theta} W R_\Xi^T J \boldsymbol{\epsilon}(\boldsymbol{j}^{(0)}) = \tfrac{1}{\theta} W R_\Xi^T g_\Xi^{-1} g_\Xi J \boldsymbol{\epsilon}(\boldsymbol{j}^{(0)}) = \tfrac{1}{\theta} B_\Xi g_\Xi J \boldsymbol{\epsilon}(\boldsymbol{j}^{(0)}).
\end{equation}
In the last step, we used the definition of $B_\Xi$ from Eq. \eqref{eq:b}. Substituting this result into Eq. \eqref{eq:xi1_int}, applying Proposition \ref{prop:b} and because $\Omega_\Xi$ is invertible (see Proposition \ref{prop:omega}), we obtain
\begin{equation}
    \label{eq:xi1}
    \boldsymbol{\Xi}^{(1)} = -\tfrac{1}{\theta}\Omega_\Xi^{-1} R_\Xi B_\Xi g_\Xi J \boldsymbol{\epsilon}(\boldsymbol{j}^{(0)}) = -\tfrac{1}{\theta}\Omega_\Xi^{-1} g_\Xi J \boldsymbol{\epsilon}(\boldsymbol{j}^{(0)}).
\end{equation}
Instead, if we introduce Eq. \eqref{eq:div_f0} into the expression for $\boldsymbol{\Psi}^{(1)}$ (see Eq. \eqref{eq:psi1_int}), we obtain with Propositions \ref{prop:b} and \ref{prop:omega}
\begin{equation}
    \label{eq:psi1}
    \boldsymbol{\Psi}^{(1)} = -\tfrac{1}{\theta}\Omega_\Psi^{-1} R_\Psi B_\Xi g_\Xi J \boldsymbol{\epsilon}(\boldsymbol{j}^{(0)}) = \boldsymbol{0}.
\end{equation}

Next, we compute the first-order moments of the first-order terms in Eq. \eqref{eq:expansion_compact}, which leads to $R_j(\ct \cdot \nabla) \boldsymbol{f}^{(0)} =
\boldsymbol{0}$, or in components
\begin{equation}
    \label{eq:div_pi_derivation}
\left[ R_j(\ct \cdot \nabla) \boldsymbol{f}^{(0)} \right]_p = \sum_{q\in\qset}
\tilde{c}_{q,\alpha_p} \sum_{\beta=1}^3 \tilde{c}_{q,\beta} \partial_\beta f_q^{(0)} =
\sum_{\beta=1}^3 \partial_\beta \sum_{q\in\qset} \tilde{c}_{q,\alpha_p}\tilde{c}_{q,\beta}
f_q^{(0)} = 0 \qquad \forall p\in\llbracket 0,2\rrbracket.
\end{equation}
In the first step, we introduced the definition of $R_j$ with the index map $\alpha_p$ from Eq. \eqref{eq:r_j}.
If we compare the above expression with the definition of $R_\Xi$ (see Eq. \eqref{eq:r_xi}), we observe that the summation over $q$ is equivalent to applying the first 6 rows of $R_\Xi$ to $\boldsymbol{f}^{(0)}$. Based on the definition of $J$ in Eq. \eqref{eq:j}, we therefore obtain
\begin{equation}
    \label{eq:div_xi}
    R_j(\ct \cdot \nabla)\boldsymbol{f}^{(0)} = \text{div} (J^T R_\Xi \boldsymbol{f}^{(0)}) = \text{div}(J^T \boldsymbol{\Xi}^{(0)}) = \boldsymbol{0},
\end{equation}
where $\text{div}(\bullet)$ is the divergence of a symmetric tensor in Voigt notation (as introduced in Section \ref{sec:elastostatics}). Note that this is also consistent with the definition of $\boldsymbol{\Xi}$ in Eq. \eqref{eq:xi_def}, which does not contain the redundant components of the symmetric tensor (see also Eq. \eqref{eq:r_xi}). Together with $\boldsymbol{\Xi}^{(0)} = \boldsymbol{0}$ from Eq. \eqref{eq:xi0}, Eq. \eqref{eq:div_xi} is trivially satisfied. In fact, because the derivation in Eq. \eqref{eq:div_pi_derivation} did not rely on any particular property of $\boldsymbol{f}^{(0)}$, we can state this more general result:
\begin{equation}
    \label{eq:div_pi}
    R_j(\ct \cdot \nabla) \boldsymbol{v} = \text{div}\left( J^T R_\Xi \boldsymbol{v} \right) \qquad \forall \text{ differentiable }\boldsymbol{v}:(0,1)^3\times(0,t_f)\rightarrow\mathbb{R}^Q,
\end{equation}
where $J$ is defined in Eq. \eqref{eq:j} and $R_\Xi$ given by Eq. \eqref{eq:r_xi}. We will use this identity repeatedly in the remainder of this section and in Section \ref{sec:consistency_bcs}. 

Finally, we summarize the results at first order using Proposition \ref{prop:b} and establish
\begin{equation}
    \label{eq:f1}
    \boldsymbol{f}^{(1)} = B_j \boldsymbol{j}^{(1)} + B_\Xi \boldsymbol{\Xi}^{(1)} + B_\Psi \boldsymbol{\Psi}^{(1)} = B_j \boldsymbol{j}^{(1)} - \tfrac{1}{\theta} B_\Xi \Omega_\Xi^{-1} g_\Xi J \boldsymbol{\epsilon}(\boldsymbol{j}^{(0)}),
\end{equation}
where we have used Eqs. \eqref{eq:xi1} and \eqref{eq:psi1}. Note that $\boldsymbol{j}^{(1)}$ remains unspecified by the analysis up to this order.

\paragraph{Second-order terms} Next, we investigate the first-order moments of the second-order terms in Eq. \eqref{eq:expansion_compact}. In order to simplify the computations, we first evaluate the term $\boldsymbol{f}^{(1)}+\tfrac{1}{2}(\ct \cdot \nabla) \boldsymbol{f}^{(0)}$. We obtain
\begin{equation}
    \label{eq:f1_bar}
    \begin{split}
        \boldsymbol{f}^{(1)}+\tfrac{1}{2}(\ct \cdot \nabla) \boldsymbol{f}^{(0)} &= B_j \boldsymbol{j}^{(1)} - \tfrac{1}{\theta} B_\Xi \Omega_\Xi^{-1} g_\Xi J \boldsymbol{\epsilon}(\boldsymbol{j}^{(0)}) + \tfrac{1}{2\theta} B_\Xi g_\Xi J \boldsymbol{\epsilon}(\boldsymbol{j}^{(0)}) \\ &= B_j \boldsymbol{j}^{(1)} - \tfrac{1}{\theta} B_\Xi \left( \Omega_\Xi^{-1} g_\Xi  - \tfrac{1}{2} g_\Xi \right) J\boldsymbol{\epsilon}(\boldsymbol{j}^{(0)}) = B_j \boldsymbol{j}^{(1)} - \tfrac{1}{\theta} B_\Xi S_\Xi J\boldsymbol{\epsilon}(\boldsymbol{j}^{(0)}) \\ &= B_j \boldsymbol{j}^{(1)} - \lambda B_\Xi J C \boldsymbol{\epsilon}(\boldsymbol{j}^{(0)}) =: B_j \boldsymbol{j}^{(1)} - \lambda B_\Xi J \boldsymbol{\sigma}(\boldsymbol{j}^{(0)}),
    \end{split}
\end{equation}
where we first used Eqs. \eqref{eq:f1} and \eqref{eq:div_f0}, then replaced $\Omega_\Xi^{-1}$ using Eq. \eqref{eq:omega_inv} and noted that $S_\Xi J = \lambda \theta J C$ based on Eqs. \eqref{eq:s_xi} and \eqref{eq:j}. Furthermore, we defined $\boldsymbol{\sigma}(\boldsymbol{j}^{(0)}) := C \boldsymbol{\epsilon}(\boldsymbol{j}^{(0)})$ as the stress in Voigt notation (see Section \ref{sec:elastostatics}). If we now compute the first-order moments of the second-order terms in Eq. \eqref{eq:expansion_compact}, we obtain
\begin{equation}
    \label{eq:j0_int}
    \boldsymbol{0} = \lambda \partial_t \boldsymbol{j}^{(0)} + R_j(\ct \cdot \nabla) \boldsymbol{f}^{(1)} + \tfrac{1}{2} R_j(\ct \cdot \nabla)^2 \boldsymbol{f}^{(0)} - \lambda \boldsymbol{b} = \lambda \partial_t \boldsymbol{j}^{(0)} + R_j(\ct \cdot \nabla) \left( B_j \boldsymbol{j}^{(1)} - \lambda B_\Xi J \boldsymbol{\sigma}(\boldsymbol{j}^{(0)})\right) - \lambda \boldsymbol{b},
\end{equation}
where we used Eq. \eqref{eq:f1_bar}. Based on Eq. \eqref{eq:div_pi} and Proposition \ref{prop:b}, the middle term in Eq. \eqref{eq:j0_int} simplifies as
\begin{equation}
    R_j(\ct \cdot \nabla) \left( B_j \boldsymbol{j}^{(1)} - \lambda B_\Xi J \boldsymbol{\sigma}(\boldsymbol{j}^{(0)})\right) = \text{div}\left( J^T R_\Xi B_j \boldsymbol{j}^{(1)} - \lambda J^T R_\Xi B_\Xi J \boldsymbol{\sigma}(\boldsymbol{j}^{(0)})\right) = - \lambda\text{div}\left( \boldsymbol{\sigma}(\boldsymbol{j}^{(0)})\right).
\end{equation}
Feeding this result back into Eq. \eqref{eq:j0_int} recovers the governing equation of $\boldsymbol{j}^{(0)}$
\begin{equation}
    \label{eq:j0}
    \partial_t \boldsymbol{j}^{(0)} = \text{div}\left(\boldsymbol{\sigma}(\boldsymbol{j}^{(0)})\right) + \boldsymbol{b}.
\end{equation}
Because the leading-order expansion coefficient $\boldsymbol{j}^{(0)}$ solves the target governing Eq. \eqref{eq:pde}, we formally establish first-order consistency of the LBM in the domain interior.

In order to investigate second-order consistency, we need to continue the analysis to the next higher order. To this end, we apply $R_\Xi$ and $R_\Psi$ to the second-order terms of Eq. \eqref{eq:expansion_compact} and obtain
\begin{align}
    \label{eq:xi2_int}
    &\Omega_\Xi \boldsymbol{\Xi}^{(2)} + R_\Xi(\ct \cdot \nabla) \boldsymbol{f}^{(1)} + \lambda \partial_t \boldsymbol{\Xi}^{(0)} + \tfrac{1}{2} R_\Xi(\ct \cdot \nabla)^2 \boldsymbol{f}^{(0)} = \boldsymbol{0}, \\
    \label{eq:psi2_int}
    &\Omega_\Psi \boldsymbol{\Psi}^{(2)} + R_\Psi(\ct \cdot \nabla) \boldsymbol{f}^{(1)} + \lambda \partial_t \boldsymbol{\Psi}^{(0)} + \tfrac{1}{2} R_\Psi(\ct \cdot \nabla)^2 \boldsymbol{f}^{(0)} = \boldsymbol{0}.
\end{align}
Both expressions have the term $\boldsymbol{f}^{(1)}+\tfrac{1}{2}(\ct \cdot \nabla) \boldsymbol{f}^{(0)}$ in common, which we already expanded in Eq. \eqref{eq:f1_bar}. By Remark \ref{rem:parity}, the first term in Eq. \eqref{eq:f1_bar} is an odd vector and the second one an even vector. The operator $(\ct \cdot \nabla)$ multiplies each component by $\tilde{c}_{q,\alpha}$ and therefore turns even vectors into odd ones and vice versa. With Proposition \ref{prop:parity}, we obtain $R_\Xi (\ct \cdot \nabla)B_\Xi=0$, because each component is an inner product between an even and an odd vector. Evaluating the moments in Eq. \eqref{eq:xi2_int} with the help of Eq. \eqref{eq:f1_bar} therefore gives
\begin{equation}
    R_\Xi (\ct \cdot \nabla) \left( \boldsymbol{f}^{(1)}+\tfrac{1}{2}(\ct \cdot \nabla) \boldsymbol{f}^{(0)} \right) = R_\Xi(\ct \cdot \nabla) B_j \boldsymbol{j}^{(1)} = \tfrac{1}{\theta}R_\Xi B_\Xi g_\Xi J \boldsymbol{\epsilon}(\boldsymbol{j}^{(1)}) = \tfrac{1}{\theta} g_\Xi J \boldsymbol{\epsilon}(\boldsymbol{j}^{(1)}),
\end{equation}
where we further applied Eq. \eqref{eq:div_f0} with $\boldsymbol{j}^{(0)}$ replaced by $\boldsymbol{j}^{(1)}$. Introducing this result into Eq. \eqref{eq:xi2_int} and using Eq. \eqref{eq:xi0} yields
\begin{equation}
    \label{eq:xi2}
    \boldsymbol{\Xi}^{(2)} = -\tfrac{1}{\theta}\Omega_\Xi^{-1} g_\Xi J \boldsymbol{\epsilon}(\boldsymbol{j}^{(1)}).
\end{equation}

Next, we evaluate the terms in Eq. \eqref{eq:psi2_int} based on Eq. \eqref{eq:f1_bar}. In contrast to Eq. \eqref{eq:xi2_int}, it is now the contribution of $B_j \boldsymbol{j}^{(1)}$ that vanishes, i.\,e. $R_\Psi (\ct \cdot \nabla) B_j = 0$ by Remark \ref{rem:parity} and Proposition \ref{prop:parity}, whereas the contribution of $B_\Xi J \boldsymbol{\sigma}(\boldsymbol{j}^{(0)})$ remains. Together with Eq. \eqref{eq:psi0}, this yields
\begin{equation}
    \label{eq:psi2}
    \boldsymbol{\Psi}^{(2)} = \lambda \Omega_\Psi^{-1} R_\Psi (\ct \cdot \nabla) B_\Xi J \boldsymbol{\sigma}(\boldsymbol{j}^{(0)}),
\end{equation}
where we choose not to further simplify the expression. In summary, at second order, all moment coefficient functions are in general nonzero. 
Based on Proposition \ref{prop:b}, the second-order coefficient function of the population vector reads
\begin{equation}
    \label{eq:f2}
    \boldsymbol{f}^{(2)} = B_j \boldsymbol{j}^{(2)} + B_\Xi \boldsymbol{\Xi}^{(2)} + B_\Psi \boldsymbol{\Psi}^{(2)},
\end{equation}
with $\boldsymbol{\Xi}^{(2)}$ and $\boldsymbol{\Psi}^{(2)}$ given by Eqs. \eqref{eq:xi2} and \eqref{eq:psi2}, whereas $\boldsymbol{j}^{(2)}$ remains unspecified by the analysis up to this order.

\paragraph{Third-order terms} Finally, we can formally establish second-order consistency by computing the first-order moments of the third-order terms in Eq. \eqref{eq:expansion_compact}. Because $\boldsymbol{f}^{(0)}
= B_j \boldsymbol{j}^{(0)}$ (see Eq. \eqref{eq:f0}) is a linear combination of the columns of $B_j$, it is an odd vector by Remark \ref{rem:parity}, and both $R_j (\ct \cdot \nabla) \boldsymbol{f}^{(0)}$ and $R_j (\ct \cdot \nabla)^3 \boldsymbol{f}^{(0)}$ consist of inner products between odd and even vectors and vanish by Proposition \ref{prop:parity}. By the
same reasoning, only the odd term in $\boldsymbol{f}^{(1)}$ (see Eq. \eqref{eq:f1}) and the even term in $\boldsymbol{f}^{(2)}$ (see Eq. \eqref{eq:f2}) remain after evaluating $R_j (\ct \cdot \nabla)^2 \boldsymbol{f}^{(1)}$ and $R_j (\ct \cdot \nabla) \boldsymbol{f}^{(2)}$, respectively. Together with the orthogonality established in Proposition \ref{prop:b}, the first-order moment calculation reads
\begin{equation}
    \label{eq:j1_int}
    \begin{split}
        \boldsymbol{0} &= R_j(\ct \cdot \nabla) \boldsymbol{f}^{(2)} + \lambda \partial_t R_j\boldsymbol{f}^{(1)} + \tfrac{1}{2} R_j(\ct \cdot \nabla)^2 \boldsymbol{f}^{(1)} + \lambda \partial_t R_j(\ct \cdot \nabla) \boldsymbol{f}^{(0)} + \tfrac{1}{6} R_j(\ct \cdot \nabla)^3 \boldsymbol{f}^{(0)} \\ &= R_j(\ct \cdot \nabla) B_\Xi\boldsymbol{\Xi}^{(2)} + \lambda \partial_t \boldsymbol{j}^{(1)} + \tfrac{1}{2} R_j(\ct \cdot \nabla)^2 B_j\boldsymbol{j}^{(1)} = \lambda \partial_t \boldsymbol{j}^{(1)} + R_j(\ct \cdot \nabla) \left( B_\Xi\boldsymbol{\Xi}^{(2)}+ \tfrac{1}{2} (\ct \cdot \nabla) B_j\boldsymbol{j}^{(1)} \right).
    \end{split}
\end{equation}
We evaluate the term in parentheses with the same steps as in Eq. \eqref{eq:f1_bar}. With $\boldsymbol{\Xi}^{(2)}$ from Eq. \eqref{eq:xi2}, and with Eq. \eqref{eq:div_f0}, which also holds with $\boldsymbol{j}^{(0)}$ replaced by $\boldsymbol{j}^{(1)}$, we obtain
\begin{equation}
    B_\Xi\boldsymbol{\Xi}^{(2)} + \tfrac{1}{2} (\ct \cdot \nabla) B_j\boldsymbol{j}^{(1)} = -\tfrac{1}{\theta} B_\Xi \left( \Omega_\Xi^{-1} g_\Xi - \tfrac{1}{2} g_\Xi \right) J \boldsymbol{\epsilon}(\boldsymbol{j}^{(1)}) = -\tfrac{1}{\theta} B_\Xi S_\Xi J \boldsymbol{\epsilon}(\boldsymbol{j}^{(1)}) = -\lambda B_\Xi J \boldsymbol{\sigma}(\boldsymbol{j}^{(1)}),
\end{equation}
where we again used Eq. \eqref{eq:omega_inv} and $S_\Xi J = \lambda \theta J C$.
Combining this result with Eq. \eqref{eq:div_pi}, we establish
\begin{equation}
    R_j(\ct \cdot \nabla) \left(B_\Xi\boldsymbol{\Xi}^{(2)} + \tfrac{1}{2} (\ct \cdot \nabla) B_j \boldsymbol{j}^{(1)}\right) = -\lambda R_j(\ct \cdot \nabla) B_\Xi J \boldsymbol{\sigma}(\boldsymbol{j}^{(1)}) = -\lambda \text{div}\left( J^T R_\Xi B_\Xi J \boldsymbol{\sigma}(\boldsymbol{j}^{(1)}) \right) = -\lambda \text{div} \left(\boldsymbol{\sigma}(\boldsymbol{j}^{(1)}) \right).
\end{equation}
Introducing this result into Eq. \eqref{eq:j1_int} gives us the governing equation of $\boldsymbol{j}^{(1)}$
\begin{equation}
    \label{eq:j1}
    \partial_t \boldsymbol{j}^{(1)} = \text{div} \left(\boldsymbol{\sigma}(\boldsymbol{j}^{(1)}) \right),
\end{equation}
which is the target governing Eq. \eqref{eq:pde} without body load. Similarly to the reasoning in \cite{Junk2005,Yang2007,Boolakee2023a}, we achieve formal second-order consistency if $\boldsymbol{j}^{(1)} = \boldsymbol{0}$. With Eq. \eqref{eq:j1} this is possible if we supply zero initial and boundary conditions for Eq. \eqref{eq:j1}. The following proposition summarizes the result for periodic problems.

\begin{prop}
    \label{prop:consistency}
    Consider the lattice Boltzmann formulation with periodic boundaries (see Sections \ref{sec:lbm_interior} and \ref{sec:lbm_bcs}) in the diffusive scaling of Eq. \eqref{eq:scaling} with fixed $\lambda>0$ and with $S_\Lambda$ and $S_\Psi$ independent of $\Delta x$. Its first-order moment $\jbar$ (see Eq. \eqref{eq:jbar}) is formally second-order consistent for small $\Delta x>0$, i.\,e.
    \begin{equation}
        \label{eq:consistent}
        \jbar - \boldsymbol{u} = \boldsymbol{j}^{(0)} + \Delta x \boldsymbol{j}^{(1)} + \mathcal{O}\left( \Delta x^2 \right) - \boldsymbol{u} = \mathcal{O}\left( \Delta x^2 \right),
    \end{equation}
    where $\boldsymbol{u}$ solves Eq. \eqref{eq:pde} with the initial condition in Eq. \eqref{eq:u_init} and the periodicity constraint in Eq. \eqref{eq:periodic},
    if the following conditions are met:
    \begin{enumerate}
        \item $C$ and $\boldsymbol{b}$ are periodic and sufficiently smooth;
        \item $\boldsymbol{f}(\cdot,0) = \boldsymbol{0}$.
    \end{enumerate}
\end{prop}

\begin{proof}[(Formal proof)]
    The analysis of this Section \ref{sec:consistency_interior} relies on the regular expansion ansatz in Eq. \eqref{eq:ansatz} with sufficiently smooth and bounded coefficient functions, which requires $C$ and $\boldsymbol{b}$ to be sufficiently smooth. It yields two results: $\boldsymbol{j}^{(0)}$ solves the target governing equation (see Eq. \eqref{eq:j0}), whereas $\boldsymbol{j}^{(1)}$ solves its homogeneous counterpart (see Eq. \eqref{eq:j1}). With periodic boundaries, the streaming rule in Eq. \eqref{eq:periodic_lattice} coincides with the streaming in Eq. \eqref{eq:streaming} applied to the periodic extension of the populations, so that both results hold in the entire domain, with periodic coefficient functions. Furthermore, from the expansion ansatz, the definition of $\jbar$  in Eq. \eqref{eq:jbar} and the scaling in Eq. \eqref{eq:scaling}, i.\,e. $\varepsilon = \Delta x$ and $\Delta t = \lambda \Delta x^2$, we have $\jbar = \boldsymbol{j} + \tfrac{\Delta t}{2} \boldsymbol{b} = \boldsymbol{j}^{(0)} + \Delta x \boldsymbol{j}^{(1)} + \mathcal{O}\left( \Delta x^2 \right)$. Therefore, in order to show Eq. \eqref{eq:consistent}, it remains to verify that the zero initial condition $\boldsymbol{f}(\cdot,0) = \boldsymbol{0}$ implies $\boldsymbol{j}^{(0)}(\cdot,0) = \boldsymbol{0}$ and $\boldsymbol{j}^{(1)}(\cdot,0) = \boldsymbol{0}$.

Evaluating the expansion ansatz in Eq. \eqref{eq:ansatz} at $t=0$, the zero initial condition requires $\boldsymbol{f}^{(0)}(\cdot,0) + \Delta x \boldsymbol{f}^{(1)}(\cdot,0) + \mathcal{O}\left( \Delta x^2 \right) = \boldsymbol{0}$ for all small $\Delta x>0$. Because the coefficient functions do not depend on $\Delta x$, this implies
$\boldsymbol{f}^{(0)}(\cdot,0) = \boldsymbol{0}$ and $\boldsymbol{f}^{(1)}(\cdot,0) = \boldsymbol{0}$. With Eq. \eqref{eq:f0}, the first condition gives $\boldsymbol{j}^{(0)}(\cdot,0) = \boldsymbol{0}$. Consequently, $\boldsymbol{\epsilon}(\boldsymbol{j}^{(0)})$ vanishes at $t=0$, so that Eq. \eqref{eq:f1} reduces to $\boldsymbol{f}^{(1)}(\cdot,0) = B_j \boldsymbol{j}^{(1)}(\cdot,0)$, and the second condition gives $\boldsymbol{j}^{(1)}(\cdot,0) = \boldsymbol{0}$. Therefore,
$\boldsymbol{j}^{(0)}$ and $\boldsymbol{u}$ solve the same initial value problem, so that $\boldsymbol{j}^{(0)} = \boldsymbol{u}$ by uniqueness of its solution, whereas
$\boldsymbol{j}^{(1)}$ solves the homogeneous Eq. \eqref{eq:j1} with zero initial data and therefore vanishes. Inserting both results into the expansion of $\jbar$ gives Eq.
\eqref{eq:consistent}.    
\end{proof}

Finally, in order to extract the stress $\boldsymbol{\sigma}(\boldsymbol{j}^{(0)})$ from the numerical solution, we evaluate
\begin{equation}
\label{eq:xi1_stress}
        \tfrac{1}{2}(2I -\Omega_\Xi) \boldsymbol{\Xi}^{(1)} = -\tfrac{1}{2\theta}(2I- \Omega_\Xi) \Omega_\Xi^{-1} g_\Xi J \boldsymbol{\epsilon}(\boldsymbol{j}^{(0)}) = -\tfrac{1}{\theta}(\Omega_\Xi^{-1}g_\Xi - \tfrac{1}{2}g_\Xi) J \boldsymbol{\epsilon}(\boldsymbol{j}^{(0)}) =-\tfrac{1}{\theta}S_\Xi J \boldsymbol{\epsilon}(\boldsymbol{j}^{(0)}) = -\lambda J \boldsymbol{\sigma}(\boldsymbol{j}^{(0)}),
\end{equation}
where we introduced $\boldsymbol{\Xi}^{(1)}$ from Eq. \eqref{eq:xi1}, replaced $\Omega_\Xi^{-1}$ with Eq. \eqref{eq:omega_inv} and used $S_\Xi J = \lambda \theta J C$ as in Eq. \eqref{eq:f1_bar}. Additionally, based on $\boldsymbol{\Xi}^{(2)}$ in Eq. \eqref{eq:xi2}, we conclude that $\boldsymbol{\Xi}^{(2)} = \boldsymbol{0}$ if $\boldsymbol{j}^{(1)}=\boldsymbol{0}$. Together with $\boldsymbol{\Xi}^{(0)} = \boldsymbol{0}$ from Eq. \eqref{eq:xi0}, and $J^T J = I$, we therefore obtain
\begin{equation}
\label{eq:pi_bar}
    \bar{\boldsymbol{\Xi}} := (I -\tfrac{1}{2}\Omega_\Xi) \boldsymbol{\Xi} = -\varepsilon \lambda J \boldsymbol{\sigma}(\boldsymbol{j}^{(0)}) + \mathcal{O}\left( \varepsilon^3 \right), \qquad
    \bar{\boldsymbol{\Pi}} := J^T\bar{\boldsymbol{\Xi}} = -\varepsilon \lambda \boldsymbol{\sigma}(\boldsymbol{j}^{(0)}) + \mathcal{O}\left( \varepsilon^3 \right).
\end{equation}
Under the conditions of Proposition \ref{prop:consistency}, we have $\boldsymbol{j}^{(0)} = \boldsymbol{u}$ and $\boldsymbol{j}^{(1)} = \boldsymbol{0}$, which establishes for periodic problems formal second-order consistency in the stress
\begin{equation}
    \label{eq:stress_num}
    \boldsymbol{\sigma}(\boldsymbol{u}) =-\tfrac{1}{\lambda \Delta x}\bar{\boldsymbol{\Pi}} + \mathcal{O}\left( \Delta x^2 \right).
\end{equation}

\subsection{Consistency on the boundary} \label{sec:consistency_bcs}

In order to establish formal second-order consistency with Dirichlet and Neumann boundary conditions, we need to perform an asymptotic analysis of the corresponding boundary formulations. Here, we follow the same conceptual steps as in \cite{Junk2005BC,Yang2007,Boolakee2023a} and extend the results from the domain interior of Section \ref{sec:consistency_interior} to the boundary.

Because the Dirichlet and Neumann boundary formulations in Eqs. \eqref{eq:bb} and \eqref{eq:abb} share the same structure, we perform the asymptotic expansion on the generic boundary formulation introduced in Eq. \eqref{eq:bb_structure}. To this end, we introduce the same expansion ansatz as for the domain interior (see Eq. \eqref{eq:ansatz}) into the boundary formulations and Taylor expand the resulting expression around the boundary intersection point $\boldsymbol{x}_b(\boldsymbol{x},q)$ for each $\boldsymbol{x}\in\mathbb{B}$ and for all $q\in\mathcal{B}(\boldsymbol{x})$ (see Eqs. \eqref{eq:halfway}, \eqref{eq:boundary_set} and \eqref{eq:boundary_map}). Additionally, we assume that the boundary source term also admits a regular expansion with coefficient functions $h_q^{(s)}$ for $s=0,1,2$. Altogether, we obtain
\begin{equation}
    \label{eq:expansion_boundary}
    \begin{split}
        &f_q^{(0)} \mp f_{\bar{q}}^{(0),*} - h_q^{(0)} + \varepsilon \left( f_q^{(1)} \mp f_{\bar{q}}^{(1),*} + \tfrac{1}{2} (\ct_q \cdot \nabla) \left(f_q^{(0)} \mp f_{\bar{q}}^{(0),*} \right) -h_q^{(1)}\right) + \varepsilon^2 \left( f_q^{(2)} \mp f_{\bar{q}}^{(2),*} + \tfrac{1}{2}(\ct_q \cdot \nabla) \left(f_q^{(1)} \mp f_{\bar{q}}^{(1),*} \right)\right. \\ &\quad+ \left.\lambda \partial_t f_q^{(0)} + \tfrac{1}{8} (\ct_q \cdot \nabla)^2 \left( f_q^{(0)} \mp f_{\bar{q}}^{(0),*} \right) - h_q^{(2)} \right) = \mathcal{O}\left( \varepsilon^3 \right) \quad \forall q\in\mathcal{B}(\boldsymbol{x}),
    \end{split}
\end{equation}
where all terms are evaluated at $(\boldsymbol{x}_b(\boldsymbol{x},q),t)\in\Gamma \times (0,t_f)$. The opposite index $\bar{q}$ for each $q\in\qset$ is defined in Eq. \eqref{eq:opposite} and $f_q^{(s),*}$ denotes the coefficient function of order $s$ of the post-collision population, which results from applying the collision in Eq. \eqref{eq:collision_elastostatics} to $\boldsymbol{f}^{(s)}$; with $\Delta t = \lambda \varepsilon^2$ (see Eq. \eqref{eq:scaling}), the forcing term contributes to $s=2$ only. Eq. \eqref{eq:expansion_boundary} holds only on the index set of missing incoming populations $\mathcal{B}(\boldsymbol{x})$. However, the individual terms on its left-hand side are defined for all $q\in\qset$, and we evaluate them for all $q\in\qset$ in the preliminary derivations of this section. Later, when we investigate particular boundary formulations, we return to $q\in\mathcal{B}(\boldsymbol{x})$. In this spirit, we adopt the compact vector notation and define, for any
$\boldsymbol{f}\in\mathbb{R}^Q$, the opposite vector $\bar{\boldsymbol{f}}\in\mathbb{R}^Q$
with the components
\begin{equation}
    \label{eq:f_opposite}
    \bar{f}_q := f_{\bar{q}} \qquad \forall q\in\qset,
\end{equation}
so that Eq. \eqref{eq:expansion_boundary} represents the components
$q\in\mathcal{B}(\boldsymbol{x})$ of
\begin{equation}
    \label{eq:expansion_boundary_compact}
    \begin{split}
        &\boldsymbol{f}^{(0)} \mp \bar{\boldsymbol{f}}^{(0),*} - \boldsymbol{h}^{(0)} + \varepsilon \left( \boldsymbol{f}^{(1)} \mp \bar{\boldsymbol{f}}^{(1),*} + \tfrac{1}{2} (\ct \cdot \nabla) \left( \boldsymbol{f}^{(0)} \mp \bar{\boldsymbol{f}}^{(0),*} \right) - \boldsymbol{h}^{(1)}\right) + \varepsilon^2 \left( \boldsymbol{f}^{(2)} \mp \bar{\boldsymbol{f}}^{(2),*} + \tfrac{1}{2}(\ct \cdot \nabla) \left( \boldsymbol{f}^{(1)} \mp \bar{\boldsymbol{f}}^{(1),*} \right)\right. \\ &\quad+ \left.\lambda \partial_t \boldsymbol{f}^{(0)} + \tfrac{1}{8} (\ct \cdot \nabla)^2 \left( \boldsymbol{f}^{(0)} \mp \bar{\boldsymbol{f}}^{(0),*} \right) - \boldsymbol{h}^{(2)} \right) = \mathcal{O}\left( \varepsilon^3 \right).
    \end{split}
\end{equation}

Subsequently, we introduce the expansion results from the domain interior (see Eqs. \eqref{eq:f0}, \eqref{eq:f1} and \eqref{eq:f2} for $\boldsymbol{f}^{(0)}$, $\boldsymbol{f}^{(1)}$ and $\boldsymbol{f}^{(2)}$, respectively) into Eq. \eqref{eq:expansion_boundary_compact}. However, before we can proceed, we need to establish the form of the opposite post-collision variant of the population vector. Based on the generic decomposition from Proposition \ref{prop:b}, the collision expression from Eq. \eqref{eq:collision_elastostatics} and the opposite vector definition in Eq. \eqref{eq:f_opposite}, we obtain
\begin{equation}
    \label{eq:f_bar_post}
    \begin{split}
    \boldsymbol{f}^* &= B_j (\boldsymbol{j} + \Delta t \boldsymbol{b}) + B_\Xi(I - \Omega_\Xi) \boldsymbol{\Xi} + B_\Psi(I - \Omega_\Psi) \boldsymbol{\Psi}, \\
    \bar{\boldsymbol{f}}^* &= -B_j (\boldsymbol{j} + \Delta t \boldsymbol{b}) + B_\Xi(I - \Omega_\Xi) \boldsymbol{\Xi} - B_\Psi(I - \Omega_\Psi) \boldsymbol{\Psi}, \\
    \boldsymbol{f} \mp \bar{\boldsymbol{f}}^* &= B_j (\boldsymbol{j} \pm \boldsymbol{j} \pm \Delta t \boldsymbol{b}) + B_\Xi(I \mp I \pm \Omega_\Xi) \boldsymbol{\Xi} + B_\Psi(I \pm I \mp \Omega_\Psi) \boldsymbol{\Psi},
    \end{split}
\end{equation}
where we used that taking the opposite vector changes the sign of the contributions of $B_j$ and $B_\Psi$ and leaves the contribution of $B_\Xi$ unchanged, because the columns of $B_j$ and $B_\Psi$ are odd vectors and the columns of $B_\Xi$ are even vectors (see Remark \ref{rem:parity}).

With $\boldsymbol{f}\mp\bar{\boldsymbol{f}}^*$ specified in Eq. \eqref{eq:f_bar_post}, we first compute all individual terms appearing in the expansion in Eq. \eqref{eq:expansion_boundary_compact}. Starting with $\boldsymbol{f}^{(0)}$ from Eq. \eqref{eq:f0}, we obtain
\begin{align}
    \label{eq:f0_diff}
    \boldsymbol{f}^{(0)} - \bar{\boldsymbol{f}}^{(0),*} &= 2B_j\boldsymbol{j}^{(0)}  = 2\boldsymbol{f}^{(0)}, \\
    \label{eq:f0_sum}
    \boldsymbol{f}^{(0)} + \bar{\boldsymbol{f}}^{(0),*} &= \boldsymbol{0}.
\end{align}
Moving on to the next order and $\boldsymbol{f}^{(1)}$ from Eq. \eqref{eq:f1} leads to
\begin{align}
    \label{eq:f1_diff}
    \boldsymbol{f}^{(1)} - \bar{\boldsymbol{f}}^{(1),*} &= 2B_j \boldsymbol{j}^{(1)} + B_\Xi \Omega_\Xi \boldsymbol{\Xi}^{(1)} = 2B_j \boldsymbol{j}^{(1)} - \tfrac{1}{\theta} B_\Xi g_\Xi J \boldsymbol{\epsilon}(\boldsymbol{j}^{(0)}), \\
    \label{eq:f1_sum}
    \boldsymbol{f}^{(1)} + \bar{\boldsymbol{f}}^{(1),*} &= B_\Xi (2I - \Omega_\Xi)\boldsymbol{\Xi}^{(1)} = -2 \lambda B_\Xi J \boldsymbol{\sigma}(\boldsymbol{j}^{(0)}),
\end{align}
where we used $\boldsymbol{\Psi}^{(1)} = \boldsymbol{0}$ from Eq. \eqref{eq:psi1} and $\boldsymbol{\Xi}^{(1)}$ from Eq. \eqref{eq:xi1}; the last step in Eq. \eqref{eq:f1_sum} follows from Eq. \eqref{eq:xi1_stress}. Lastly, we evaluate the second order, for which we only need the sum. With $\Delta t=\lambda \varepsilon^2$ (see Eq. \eqref{eq:scaling}), we get
\begin{equation}
    \label{eq:f2_sum}
    \boldsymbol{f}^{(2)} + \bar{\boldsymbol{f}}^{(2),*} = -\lambda B_j \boldsymbol{b} + B_\Xi(2I - \Omega_\Xi) \boldsymbol{\Xi}^{(2)} + B_\Psi \Omega_\Psi \boldsymbol{\Psi}^{(2)} = -\lambda B_j \boldsymbol{b} -2 \lambda B_\Xi J \boldsymbol{\sigma}(\boldsymbol{j}^{(1)}) + \lambda B_\Psi R_\Psi (\ct \cdot \nabla) B_\Xi J \boldsymbol{\sigma}(\boldsymbol{j}^{(0)}),
\end{equation}
where we used Eq. \eqref{eq:xi1_stress} with $\boldsymbol{j}^{(0)}$ replaced by
$\boldsymbol{j}^{(1)}$, which applies because $\boldsymbol{\Xi}^{(2)}$ in Eq.
\eqref{eq:xi2} has the same form as $\boldsymbol{\Xi}^{(1)}$ in Eq. \eqref{eq:xi1}, and introduced $\boldsymbol{\Psi}^{(2)}$ from Eq. \eqref{eq:psi2}.

With the previous results in Eqs. \eqref{eq:f0_diff}--\eqref{eq:f1_sum}, we establish
\begin{align}
    \label{eq:expansion_boundary_1_diff}
    \boldsymbol{f}^{(1)} - \bar{\boldsymbol{f}}^{(1),*} + \tfrac{1}{2} (\ct \cdot \nabla) \left( \boldsymbol{f}^{(0)} - \bar{\boldsymbol{f}}^{(0),*} \right) &= 2B_j \boldsymbol{j}^{(1)} - \tfrac{1}{\theta} B_\Xi g_\Xi J \boldsymbol{\epsilon}(\boldsymbol{j}^{(0)}) + \tfrac{1}{\theta} B_\Xi g_\Xi J \boldsymbol{\epsilon}(\boldsymbol{j}^{(0)}) = 2B_j \boldsymbol{j}^{(1)}, \\
    \label{eq:expansion_boundary_1_sum}
    \boldsymbol{f}^{(1)} + \bar{\boldsymbol{f}}^{(1),*} + \tfrac{1}{2} (\ct \cdot \nabla) \left( \boldsymbol{f}^{(0)} + \bar{\boldsymbol{f}}^{(0),*} \right) &= -2 \lambda B_\Xi J \boldsymbol{\sigma}(\boldsymbol{j}^{(0)}),
\end{align}
where for the first expression we also applied Eq. \eqref{eq:div_f0}. Lastly, we investigate the second-order terms in Eq. \eqref{eq:expansion_boundary_compact}. To this end, we introduce Eqs. \eqref{eq:f0_sum}, \eqref{eq:f1_sum} and \eqref{eq:f2_sum} to obtain
\begin{equation}
    \label{eq:expansion_boundary_2_int}
    \begin{split}
        &\boldsymbol{f}^{(2)} + \bar{\boldsymbol{f}}^{(2),*} + \tfrac{1}{2}(\ct \cdot \nabla) \left( \boldsymbol{f}^{(1)} + \bar{\boldsymbol{f}}^{(1),*} \right) + \lambda \partial_t \boldsymbol{f}^{(0)} + \tfrac{1}{8} (\ct \cdot \nabla)^2 \left( \boldsymbol{f}^{(0)} + \bar{\boldsymbol{f}}^{(0),*} \right) \\
        &\quad =-\lambda B_j \boldsymbol{b} -2 \lambda B_\Xi J \boldsymbol{\sigma}(\boldsymbol{j}^{(1)}) + \lambda B_\Psi R_\Psi (\ct \cdot \nabla) B_\Xi J \boldsymbol{\sigma}(\boldsymbol{j}^{(0)}) - \lambda (\ct \cdot \nabla) B_\Xi J \boldsymbol{\sigma}(\boldsymbol{j}^{(0)}) + \lambda \partial_t B_j \boldsymbol{j}^{(0)} \\ &\quad= -2 \lambda B_\Xi J \boldsymbol{\sigma}(\boldsymbol{j}^{(1)}) + \lambda B_\Psi R_\Psi (\ct \cdot \nabla) B_\Xi J \boldsymbol{\sigma}(\boldsymbol{j}^{(0)}) - \lambda (\ct \cdot \nabla) B_\Xi J \boldsymbol{\sigma}(\boldsymbol{j}^{(0)}) + \lambda B_j \text{div}\left(\boldsymbol{\sigma}(\boldsymbol{j}^{(0)})\right),
    \end{split}
\end{equation}
where we used the leading-order consistency result from Eq. \eqref{eq:j0}. In order to proceed, we introduce the following identity based on the second result in Proposition \ref{prop:b}:
\begin{equation}
    \label{eq:groups}
    \boldsymbol{v} = B_j R_j \boldsymbol{v} + B_\Xi R_\Xi \boldsymbol{v} + B_\Psi R_\Psi \boldsymbol{v} \qquad \forall \boldsymbol{v}\in\mathbb{R}^Q.
\end{equation}
We apply this identity to the third term in the last line of  Eq. \eqref{eq:expansion_boundary_2_int}. Its even moments vanish, because $R_\Xi (\ct \cdot \nabla) B_\Xi = 0$ by Remark \ref{rem:parity} and Proposition \ref{prop:parity}. Together with Eq. \eqref{eq:div_pi}, this leads us to
\begin{equation}
    \begin{split}
        (\ct \cdot \nabla) B_\Xi J \boldsymbol{\sigma}(\boldsymbol{j}^{(0)}) &= B_j R_j (\ct \cdot \nabla) B_\Xi J \boldsymbol{\sigma}(\boldsymbol{j}^{(0)}) + B_\Psi R_\Psi (\ct \cdot \nabla) B_\Xi J \boldsymbol{\sigma}(\boldsymbol{j}^{(0)}) \\ &=B_j \text{div}\left(J^T R_\Xi B_\Xi J \boldsymbol{\sigma}(\boldsymbol{j}^{(0)})\right) + B_\Psi R_\Psi (\ct \cdot \nabla) B_\Xi J \boldsymbol{\sigma}(\boldsymbol{j}^{(0)}) \\&=B_j \text{div}\left(\boldsymbol{\sigma}(\boldsymbol{j}^{(0)})\right) + B_\Psi R_\Psi (\ct \cdot \nabla) B_\Xi J \boldsymbol{\sigma}(\boldsymbol{j}^{(0)}).
    \end{split}
\end{equation}
After we introduce this result into Eq. \eqref{eq:expansion_boundary_2_int}, almost all terms cancel and we obtain
\begin{equation}
    \label{eq:expansion_boundary_2}
    \boldsymbol{f}^{(2)} + \bar{\boldsymbol{f}}^{(2),*} + \tfrac{1}{2}(\ct \cdot \nabla) \left( \boldsymbol{f}^{(1)} + \bar{\boldsymbol{f}}^{(1),*} \right) + \lambda \partial_t \boldsymbol{f}^{(0)} + \tfrac{1}{8} (\ct \cdot \nabla)^2 \left( \boldsymbol{f}^{(0)} + \bar{\boldsymbol{f}}^{(0),*} \right) = -2 \lambda B_\Xi J \boldsymbol{\sigma}(\boldsymbol{j}^{(1)}).
\end{equation}

At this stage, we have all preliminary results to show the formal second-order consistency of the boundary formulations in Section \ref{sec:lbm_bcs}. As noted in the beginning of this section, we now return to the missing incoming populations, i.\,e. to all $q\in\mathcal{B}(\boldsymbol{x})$ (see Eq. \eqref{eq:boundary_map}) for an arbitrary boundary node $\boldsymbol{x}\in\mathbb{B}$ defined in Eq. \eqref{eq:boundary_set}. 
The resulting conditions hold at the boundary intersection points defined in Eq. \eqref{eq:halfway}, and we need to translate them into conditions on the boundary $\Gamma$. To this end, consider a face of the domain with outward unit normal $\boldsymbol{n}\in\mathbb{E}$ (see Eq. \eqref{eq:normal_set}). The missing incoming populations that cross this face are those with $\ct_q \cdot \boldsymbol{n} < 0$. For each of them, the boundary intersection points form a regular grid with spacing $\Delta x =
\varepsilon$ on the face. Because the coefficient functions and the boundary values are continuous and do not depend on $\varepsilon$, a condition that holds at these points for all small $\varepsilon$ holds at every point of the face. Moreover, the corresponding lattice velocities satisfy
\begin{equation}
\label{eq:boundary_span}
\text{span}\left(\{\boldsymbol{c}_q\in\mathbb{V} : \ct_q \cdot \boldsymbol{n} < 0 \} \right)
= \mathbb{R}^3 \qquad \forall \boldsymbol{n}\in\mathbb{E},
\end{equation}
which is easily verified for the velocity set in Eq. \eqref{eq:d3q18}. Therefore, every point of a face receives enough conditions so that all components of the physical boundary condition are enforced.

\begin{prop}
    \label{prop:dirichlet}
    The Dirichlet boundary formulation in Eq. \eqref{eq:bb} is formally second-order consistent with the Dirichlet boundary condition in Eq. \eqref{eq:dbc}, i.\,e. the coefficient functions of Section \ref{sec:consistency_interior} satisfy
    \begin{equation}
        \boldsymbol{j}^{(0)} = \boldsymbol{u}_D, \qquad \boldsymbol{j}^{(1)} = \boldsymbol{0} \quad \text{on }\Gamma_D\times (0,t_f),
    \end{equation}
    where $\Gamma_D$ is the Dirichlet boundary (see Eq. \eqref{eq:partial_boundary}) and $\boldsymbol{u}_D$ is the boundary value as in Eq. \eqref{eq:dbc}.
\end{prop}

\begin{proof}[(Formal proof)]
    We consider Eq. \eqref{eq:expansion_boundary_compact} for the case $\mp \rightarrow -$ and for the missing incoming populations whose boundary intersection point lies on the Dirichlet boundary, i.\,e. for all $q\in\mathcal{B}(\boldsymbol{x})$ with $\boldsymbol{x}_b(\boldsymbol{x},q)\in\Gamma_D$. Based on the Dirichlet boundary formulation proposed in Eq. \eqref{eq:bb}, we  identify $h_q^{(0)} = 2 \tfrac{w_q}{\theta} \ct_q \cdot \boldsymbol{u}_D$ and $h_q^{(1)}=h_q^{(2)}=0$ for these populations. The zeroth-order contribution of Eq. \eqref{eq:expansion_boundary_compact} therefore reads
    \begin{equation}
        \label{eq:dbc_0}
        \frac{w_q}{\theta} \ct_q \cdot \boldsymbol{j}^{(0)} = \frac{w_q}{\theta} \ct_q \cdot \boldsymbol{u}_D,
    \end{equation}
    where we introduced Eq. \eqref{eq:f0_diff} and adopted the component-wise notation of $\boldsymbol{f}^{(0)}$ shown in Eq. \eqref{eq:f0}. Eq. \eqref{eq:dbc_0} holds at the boundary intersection point of each of these populations. As discussed before Eq. \eqref{eq:boundary_span}, it therefore holds at every point of the Dirichlet boundary for all $q$ with $\ct_q \cdot \boldsymbol{n} < 0$, where $\boldsymbol{n}$ is the outward unit normal of the respective face. With the property in Eq. \eqref{eq:boundary_span}, this implies $\boldsymbol{j}^{(0)} = \boldsymbol{u}_D$ on $\Gamma_D\times(0,t_f)$. Continuing to the first order, we similarly obtain with Eq. \eqref{eq:expansion_boundary_1_diff}
    \begin{equation}
        \tfrac{w_q}{\theta} \ct_q \cdot \boldsymbol{j}^{(1)} = 0,
    \end{equation}
 which, based on the same arguments as before, implies $\boldsymbol{j}^{(1)} = \boldsymbol{0}$ on $\Gamma_D\times(0,t_f)$.

\end{proof}

\begin{prop}
    \label{prop:neumann}
    The Neumann boundary formulation in Eq. \eqref{eq:abb} is formally second-order consistent with the Neumann boundary condition in Eq. \eqref{eq:nbc}, i.\,e. the coefficient functions of Section \ref{sec:consistency_interior} satisfy
    \begin{equation}
        N(\boldsymbol{n})\boldsymbol{\sigma}(\boldsymbol{j}^{(0)}) = \boldsymbol{T}, \qquad N(\boldsymbol{n})\boldsymbol{\sigma}(\boldsymbol{j}^{(1)}) = \boldsymbol{0} \quad \text{on }\Gamma_N \times (0,t_f),
    \end{equation}
    where $\Gamma_N$ is the Neumann boundary (see Eq. \eqref{eq:partial_boundary}). $\boldsymbol{T}$ and $N(\boldsymbol{n})$ are the boundary value as in Eq. \eqref{eq:nbc} and the normal matrix introduced in Eq. \eqref{eq:normal_matrix}, respectively.
\end{prop}

\begin{proof}[(Formal proof)]
    We consider Eq. \eqref{eq:expansion_boundary_compact} for the case $\mp \rightarrow +$ and for all $q\in\mathcal{B}(\boldsymbol{x})$ with $\boldsymbol{x}_b(\boldsymbol{x},q)\in\Gamma_N$. By Eq. \eqref{eq:scaling}, we have $\tfrac{\Delta t}{\Delta x}=\lambda \varepsilon$, so that the boundary source term of the  Neumann boundary formulation in Eq. \eqref{eq:abb} is of first order, i.\,e. $h_q^{(1)} = 2 \lambda \tfrac{w_q}{\theta^2}\left( (2-|\ct_q|^2) \ct_q + (\ct_q + \boldsymbol{n}) \right) \cdot \boldsymbol{T}$ and $h_q^{(0)}=h_q^{(2)}=0$ for these populations. By Eq. \eqref{eq:f0_sum}, the zeroth-order contribution of Eq. \eqref{eq:expansion_boundary_compact} is satisfied identically.  Therefore, we continue with the first-order contribution. Based on the result in Eq. \eqref{eq:expansion_boundary_1_sum}, we obtain
    \begin{equation}
        \label{eq:nbc_0}
        -2 \lambda \left[B_\Xi J \boldsymbol{\sigma}(\boldsymbol{j}^{(0)})\right]_q = 2 \lambda \frac{w_q}{\theta^2}\left( (2-|\ct_q|^2) \ct_q + (\ct_q + \boldsymbol{n}) \right) \cdot N(\boldsymbol{n})\boldsymbol{\sigma}(\boldsymbol{j}^{(0)}) = 2 \lambda \frac{w_q}{\theta^2}\left( (2-|\ct_q|^2) \ct_q + (\ct_q + \boldsymbol{n}) \right) \cdot \boldsymbol{T},
    \end{equation}
    where the first equality is established in \ref{app:neumann}. As noted in Section \ref{sec:lbm_bcs}, the vector in parentheses equals $-\boldsymbol{n}$ for the face velocity and the tangential vector $\ct_q + \boldsymbol{n}$ for each of the four edge velocities with $\ct_q \cdot \boldsymbol{n} < 0$. These five vectors span $\mathbb{R}^3$. As discussed before Eq. \eqref{eq:boundary_span}, Eq. \eqref{eq:nbc_0} holds at every point of the Neumann boundary for all $q$ with $\ct_q \cdot \boldsymbol{n} < 0$, and we conclude that $N(\boldsymbol{n})\boldsymbol{\sigma}(\boldsymbol{j}^{(0)}) = \boldsymbol{T}$ on $\Gamma_N\times(0,t_f)$. Lastly, the second-order term of Eq. \eqref{eq:expansion_boundary_compact} with Eq. \eqref{eq:expansion_boundary_2} and \ref{app:neumann} gives us
    \begin{equation}
        -2 \lambda \left[B_\Xi J \boldsymbol{\sigma}(\boldsymbol{j}^{(1)})\right]_q = 2 \lambda \frac{w_q}{\theta^2}\left( (2-|\ct_q|^2) \ct_q + (\ct_q + \boldsymbol{n}) \right) \cdot N(\boldsymbol{n})\boldsymbol{\sigma}(\boldsymbol{j}^{(1)}) = 0 \qquad \forall q\in\mathcal{B}(\boldsymbol{x}),
    \end{equation}
    which in turn implies $N(\boldsymbol{n})\boldsymbol{\sigma}(\boldsymbol{j}^{(1)}) = \boldsymbol{0}$ on $\Gamma_N\times(0,t_f)$.
\end{proof}

Propositions \ref{prop:dirichlet} and \ref{prop:neumann} complement the results of Section \ref{sec:consistency_interior} for boundary value problems: $\boldsymbol{j}^{(0)}$
satisfies Eq. \eqref{eq:j0} with the boundary conditions of the target problem in Eqs. \eqref{eq:dbc} and \eqref{eq:nbc}, whereas $\boldsymbol{j}^{(1)}$ satisfies the homogeneous Eq. \eqref{eq:j1} with homogeneous boundary conditions. As discussed in Section \ref{sec:parametetrization}, the zero initial condition is in general incompatible with nonzero boundary values, so that the analysis does not cover the transient solution. In the
steady state, however, the time derivatives in Eqs. \eqref{eq:j0} and \eqref{eq:j1} vanish. Then $\boldsymbol{j}^{(0)}$ solves the equilibrium problem and, because the Dirichlet boundary constrains all rigid body modes (see Section \ref{sec:elastostatics}), we obtain
$\boldsymbol{j}^{(1)} = \boldsymbol{0}$. Therefore, for a sufficiently smooth steady-state
solution, the displacement is formally second-order consistent also in the presence of Dirichlet and Neumann boundaries, i.\,e. Eq. \eqref{eq:consistent} holds in the steady state.

\section{Stability} \label{sec:stability_main}

In this section, we establish the stability of the lattice Boltzmann formulation in the $L_2$ weighted norm for arbitrary anisotropic and heterogeneous material properties and for arbitrary time step sizes. The proofs that establish the boundedness of the collision and streaming steps with periodic, Dirichlet and Neumann boundary formulations are reported in Section \ref{sec:stability}. This is followed by Section \ref{sec:oscillatory}, where we investigate an undamped oscillatory mode that exists for certain boundary configurations and we motivate the modified initialization procedure introduced in Section \ref{sec:parametetrization}.

\subsection{$L_2$ weighted stability} \label{sec:stability}

The stability investigation of the newly proposed lattice Boltzmann formulation is carried out in the $L_2$ weighted grid norm, as proposed in \cite{Banda2006,Junk2009,Rheinlander2010} and previously applied to lattice Boltzmann for linear elastodynamics in \cite{Boolakee2025}. The squared grid norm uses the weighting matrix introduced in Eq. \eqref{eq:w} and is defined as 
\begin{align}
    \label{eq:grid_norm}
    || \boldsymbol{f} ||^2_{W^{-1}}(t) &:= \sum_{\boldsymbol{x}\in\mathbb{L}} \langle \boldsymbol{f}(\boldsymbol{x},t),\boldsymbol{f}(\boldsymbol{x},t) \rangle_{W^{-1}} \qquad \forall \boldsymbol{f}:\mathbb{L}\times \mathbb{T}\rightarrow\mathbb{R}^Q \text{ and } \forall t\in\mathbb{T}, \\
    \label{eq:w_norm}
    \text{with } \langle \boldsymbol{v}_1,\boldsymbol{v}_2 \rangle_{W^{-1}} &:= \boldsymbol{v}_1^T W^{-1} \boldsymbol{v}_2 \qquad \forall \boldsymbol{v}_1,\boldsymbol{v}_2\in\mathbb{R}^Q.
\end{align}
For zero body load and zero boundary data, the goal of this section is to show that this norm does not grow over a time step, i.\,e.
\begin{equation}
    \label{eq:stability}
    || \boldsymbol{f} ||^2_{W^{-1}}(t+\Delta t) \leq || \boldsymbol{f} ||^2_{W^{-1}}(t) \qquad \forall t\in\mathbb{T}.
\end{equation}
This result carries over to the case with nonzero body load and nonzero boundary values if we consider the difference between two numerical solution functions $\boldsymbol{f}$ and $\boldsymbol{f}'$ with the same load and boundary data, but, for example, with different initial conditions. Then, we establish the boundedness for the difference of the functions, where the external data cancel in the calculation. Therefore, from Eq. \eqref{eq:stability} we infer $|| \boldsymbol{f}-\boldsymbol{f}' ||^2_{W^{-1}}(t+\Delta t) \leq || \boldsymbol{f}-\boldsymbol{f}' ||^2_{W^{-1}}(t)$ for all $t\in\mathbb{T}$.

In order to show Eq. \eqref{eq:stability}, we follow the underlying structure of the LBM and split the analysis into the collision and streaming steps. However, it is important to note that we establish the boundedness of each individual step in the same norm, such that we can subsequently combine the results.

\begin{prop}
    \label{prop:stability_collision}
    The collision step of the lattice Boltzmann formulation introduced in Section \ref{sec:lbm_interior} without body load, i.\,e. $\boldsymbol{b}=\boldsymbol{0}$, satisfies
    \begin{equation}
        || \boldsymbol{f}^* ||^2_{W^{-1}}(t) \leq || \boldsymbol{f} ||^2_{W^{-1}}(t) \qquad \forall t\in\mathbb{T}.
    \end{equation}
\end{prop}

\begin{proof}
    Because the collision is local to each lattice node, it is sufficient to establish the boundedness of the collision at each individual node. Without a body load, we write the collision as
\begin{equation}
    \label{eq:collision_compact}
    \boldsymbol{f}^*(\boldsymbol{x},t) = (I-B_\Xi \Omega_\Xi(\boldsymbol{x}) R_\Xi - B_\Psi \Omega_\Psi(\boldsymbol{x}) R_\Psi) \boldsymbol{f}(\boldsymbol{x},t).
\end{equation}
Within the scope of this proof, we omit the argument $(\boldsymbol{x},t)$; all quantities are
evaluated at the same lattice node and time. Based on the definitions of $B_\chi$ and $\Omega_\chi$ in Eqs. \eqref{eq:b} and \eqref{eq:omega}, respectively, we obtain
\begin{equation}
    B_\chi \Omega_\chi = W R_\chi^T g_\chi^{-1} \left(S_\chi g_\chi^{-1}+ \tfrac{1}{2}I \right)^{-1} = W R_\chi^T \left(S_\chi + \tfrac{1}{2} g_\chi \right)^{-1} = W R_\chi^T K_\chi^{-1} \qquad \forall \chi\in\{\Xi,\Psi\},
\end{equation}
with $K_\chi := S_\chi + \tfrac{1}{2} g_\chi$, which is symmetric positive definite as the sum of two such matrices and therefore invertible. Further, let us introduce
\begin{equation}
\label{eq:a_def}
    \boldsymbol{a}_\chi = K_\chi^{-1} R_\chi \boldsymbol{f} \qquad\forall \chi\in\{\Xi,\Psi\},
\end{equation}
such that $\boldsymbol{a}_\Xi= K_\Xi^{-1}\boldsymbol{\Xi} $ and $\boldsymbol{a}_\Psi = K_\Psi^{-1}\boldsymbol{\Psi}$. Introducing these definitions into Eq. \eqref{eq:collision_compact} yields
\begin{equation}
    \boldsymbol{f}^* = \boldsymbol{f} - W R_\Xi^T K_\Xi^{-1} R_\Xi \boldsymbol{f} - W R_\Psi^T K_\Psi^{-1} R_\Psi \boldsymbol{f} = \boldsymbol{f} - W R_\Xi^T \boldsymbol{a}_\Xi - W R_\Psi^T \boldsymbol{a}_\Psi.
\end{equation}
Therefore, evaluating the weighted inner product defined in Eq. \eqref{eq:w_norm} for the post-collision state gives 
\begin{equation}
    \begin{split}
        \langle \boldsymbol{f}^*,\boldsymbol{f}^* \rangle_{W^{-1}} &= (\boldsymbol{f}^T - \boldsymbol{a}_\Xi^T R_\Xi W - \boldsymbol{a}_\Psi^T R_\Psi W) W^{-1}(\boldsymbol{f} - W R_\Xi^T \boldsymbol{a}_\Xi - W R_\Psi^T \boldsymbol{a}_\Psi) \\ &= \langle \boldsymbol{f},\boldsymbol{f} \rangle_{W^{-1}} - 2 \boldsymbol{a}_\Xi^TR_\Xi\boldsymbol{f} - 2 \boldsymbol{a}_\Psi^T R_\Psi\boldsymbol{f}+ \boldsymbol{a}_\Xi^T R_\Xi W R_\Xi^T \boldsymbol{a}_\Xi + \boldsymbol{a}_\Xi^T R_\Xi W R_\Psi^T \boldsymbol{a}_\Psi + \boldsymbol{a}_\Psi^T R_\Psi W R_\Xi^T \boldsymbol{a}_\Xi + \boldsymbol{a}_\Psi^T R_\Psi W R_\Psi^T \boldsymbol{a}_\Psi \\ &= \langle \boldsymbol{f},\boldsymbol{f} \rangle_{W^{-1}} - 2 \boldsymbol{a}_\Xi^T \boldsymbol{\Xi} - 2 \boldsymbol{a}_\Psi^T \boldsymbol{\Psi} + \boldsymbol{a}_\Xi^T g_\Xi  \boldsymbol{a}_\Xi + \boldsymbol{a}_\Psi^T g_\Psi  \boldsymbol{a}_\Psi,
    \end{split}
\end{equation}
where we have exploited the mutual weighted orthogonality of the moment groups (see Proposition \ref{prop:orth}) and introduced the definition of the Gram matrices (see Eq. \eqref{eq:gram}). A further simplification is possible with
\begin{equation}
    \boldsymbol{a}_\Xi^T \boldsymbol{\Xi} = \boldsymbol{a}_\Xi^T K_\Xi K^{-1}_\Xi \boldsymbol{\Xi} = \boldsymbol{a}_\Xi^T K_\Xi \boldsymbol{a}_\Xi,
\end{equation}
and similarly for $\boldsymbol{\Psi}$. As a result, we observe
\begin{equation}
\label{eq:collision_difference}
    \begin{split}
        \langle \boldsymbol{f}^*,\boldsymbol{f}^* \rangle_{W^{-1}} &= \langle \boldsymbol{f},\boldsymbol{f} \rangle_{W^{-1}} - 2 \boldsymbol{a}_\Xi^T K_\Xi \boldsymbol{a}_\Xi - 2 \boldsymbol{a}_\Psi^T K_\Psi \boldsymbol{a}_\Psi + \boldsymbol{a}_\Xi^T g_\Xi  \boldsymbol{a}_\Xi + \boldsymbol{a}_\Psi^T g_\Psi  \boldsymbol{a}_\Psi \\ &= \langle \boldsymbol{f},\boldsymbol{f} \rangle_{W^{-1}} - 2 \boldsymbol{a}_\Xi^T \left( K_\Xi - \tfrac{1}{2} g_\Xi \right) \boldsymbol{a}_\Xi - 2 \boldsymbol{a}_\Psi^T \left( K_\Psi - \tfrac{1}{2} g_\Psi \right) \boldsymbol{a}_\Psi \\ &= \langle \boldsymbol{f},\boldsymbol{f} \rangle_{W^{-1}} - 2 \boldsymbol{a}_\Xi^T S_\Xi \boldsymbol{a}_\Xi - 2 \boldsymbol{a}_\Psi^T S_\Psi \boldsymbol{a}_\Psi,
    \end{split}
\end{equation}
where we have introduced the definition of $K_\chi$. Because both $S_\Xi$ and $S_\Psi$ are positive definite at all lattice nodes $\boldsymbol{x}\in\mathbb{L}$ (see Eq. \eqref{eq:omega}), we conclude that
\begin{equation}
    \label{eq:stability_collision_local}
    \langle \boldsymbol{f}^*(\boldsymbol{x},t),\boldsymbol{f}^*(\boldsymbol{x},t) \rangle_{W^{-1}} \leq \langle \boldsymbol{f}(\boldsymbol{x},t),\boldsymbol{f}(\boldsymbol{x},t) \rangle_{W^{-1}} \qquad \forall (\boldsymbol{x},t)\in \mathbb{L} \times \mathbb{T},
\end{equation}
with strict inequality in the case of $\boldsymbol{a}_\Xi \neq \boldsymbol{0}$ or $\boldsymbol{a}_\Psi \neq \boldsymbol{0}$. Altogether, from Eq. \eqref{eq:stability_collision_local}, we establish the boundedness of the collision step, i.\,e.
\begin{equation}
    \label{eq:stability_collision}
    || \boldsymbol{f}^* ||^2_{W^{-1}}(t) = \sum_{\boldsymbol{x}\in\mathbb{L}} \langle \boldsymbol{f}^*(\boldsymbol{x},t),\boldsymbol{f}^*(\boldsymbol{x},t) \rangle_{W^{-1}} \leq \sum_{\boldsymbol{x}\in\mathbb{L}} \langle \boldsymbol{f}(\boldsymbol{x},t),\boldsymbol{f}(\boldsymbol{x},t) \rangle_{W^{-1}} = || \boldsymbol{f} ||^2_{W^{-1}}(t) \qquad \forall t\in\mathbb{T}.
\end{equation}
\end{proof}

\begin{prop}
    \label{prop:stability_streaming}
    The streaming step of the lattice Boltzmann formulation with periodic, Dirichlet or Neumann boundary formulations (see Eqs. \eqref{eq:periodic_lattice}, \eqref{eq:bb} and \eqref{eq:abb}, respectively) and zero boundary data, i.\,e. $\boldsymbol{u}_D = \boldsymbol{0}$ and $\boldsymbol{T}=\boldsymbol{0}$, satisfies
    \begin{equation}
        || \boldsymbol{f} ||^2_{W^{-1}}(t+\Delta t) = || \boldsymbol{f}^* ||^2_{W^{-1}}(t) \qquad \forall t\in\mathbb{T}.
    \end{equation}
\end{prop}

\begin{proof}
    In order to analyze the stability of the streaming step, we separately consider the behavior in the domain interior and at the boundary. To this end, let us define the complement of any index set $\mathcal{I}\subset\qset$
\begin{equation}
    \label{eq:complement}
    \bar{\mathcal{I}} := \qset \backslash \mathcal{I}.
\end{equation}
Additionally, we introduce the following index set
\begin{equation}
    \label{eq:stream_boundary}
    \mathcal{A}(\boldsymbol{x}) := \left\{ q\in\qset : \boldsymbol{x}+\boldsymbol{c}_q \Delta t\in \mathbb{L} \right\} \qquad \forall \boldsymbol{x}\in \mathbb{B},
\end{equation}
which contains, for a given boundary node, the indices of all populations that stream onto another lattice node. Moreover, for the purpose of investigating the streaming we expand the squared grid norm of Eq. \eqref{eq:grid_norm} as follows
\begin{equation}
    \label{eq:grid_norm_expand}
    || \boldsymbol{f} ||^2_{W^{-1}}(t) = \sum_{\boldsymbol{x}\in\mathbb{L}} \langle \boldsymbol{f}(\boldsymbol{x},t),\boldsymbol{f}(\boldsymbol{x},t) \rangle_{W^{-1}} = \sum_{\boldsymbol{x}\in\mathbb{L}} \sum_{q\in\qset} \tfrac{1}{w_q} f_q^2(\boldsymbol{x},t) \qquad \forall t\in\mathbb{T},
\end{equation}
where we used the definition of Eq. \eqref{eq:w_norm}.

With these definitions in place, let us first consider the streaming of all nodes and all streaming directions with an existing neighbor node. This encompasses the streaming of all populations for interior nodes $\mathbb{L}\backslash \mathbb{B}$ as well as the streaming of populations onto boundary nodes that originate from another lattice node under normal streaming, i.\,e. for all $q\in\bar{\mathcal{B}}(\boldsymbol{x})$ for any $\boldsymbol{x}\in\mathbb{B}$ (see Eq. \eqref{eq:complement}). Evaluating the squared grid norm (see Eq. \eqref{eq:grid_norm_expand}) on this subset and expressing it in terms of the post-collision quantities before streaming, we obtain
\begin{equation}
    \label{eq:streaming_interior}
    \begin{split}
        \sum_{\boldsymbol{x}\in\mathbb{L}\backslash \mathbb{B}} \sum_{q\in\qset} \tfrac{1}{w_q} f_q^2(\boldsymbol{x},t+\Delta t) &+ \sum_{\boldsymbol{x}\in\mathbb{B}} \sum_{q\in \bar{\mathcal{B}}(\boldsymbol{x})} \tfrac{1}{w_q} f_q^2(\boldsymbol{x},t+\Delta t) \\ &= \sum_{\boldsymbol{y}\in\mathbb{L}\backslash \mathbb{B}} \sum_{q\in\qset} \tfrac{1}{w_q} (f_q^*)^2(\boldsymbol{y},t) + \sum_{\boldsymbol{y}\in\mathbb{B}} \sum_{q\in \mathcal{A}(\boldsymbol{y})} \tfrac{1}{w_q} (f_q^*)^2(\boldsymbol{y},t) \quad \forall t\in\mathbb{T},
    \end{split}
\end{equation}
where $\boldsymbol{x}$ is the node at which a population arrives and $\boldsymbol{y} = \boldsymbol{x}-\boldsymbol{c}_q \Delta t$ the node from which it was sent by Eq. \eqref{eq:streaming}.
The populations originate from all interior lattice nodes $\boldsymbol{y}\in\mathbb{L}\backslash \mathbb{B}$ and from the boundary nodes for all directions that stream to a lattice node, i.\,e. $q\in\mathcal{A}(\boldsymbol{y})$ for all $\boldsymbol{y}\in\mathbb{B}$ (see Eq. \eqref{eq:stream_boundary}). The two sides contain the same terms, because the map $(\boldsymbol{y},q)\mapsto(\boldsymbol{y}+\boldsymbol{c}_q \Delta t,q)$ is a one-to-one correspondence between the index pairs on the right-hand side and those on the left-hand side.

Next, we turn our attention to the missing incoming populations, which are supplied by the boundary formulation. For all types of boundary conditions, the squared grid norm on this subset takes the form below
\begin{equation}
    \label{eq:streaming_boundary}
    \sum_{\boldsymbol{x}\in\mathbb{B}} \sum_{q\in \mathcal{B}(\boldsymbol{x})} \tfrac{1}{w_q} f_q^2(\boldsymbol{x},t+\Delta t) = \sum_{\boldsymbol{y}\in\mathbb{B}} \sum_{r\in \bar{\mathcal{A}}(\boldsymbol{y})} \tfrac{1}{w_r} (f_r^*)^2(\boldsymbol{y},t) \qquad \forall t\in\mathbb{T},
\end{equation}
where, by Eqs. \eqref{eq:complement} and \eqref{eq:stream_boundary}, $\bar{\mathcal{A}}(\boldsymbol{y})$ for each $\boldsymbol{y}\in\mathbb{B}$ contains the indices of all populations that would stream out of the lattice from the boundary node $\boldsymbol{y}$. We justify the equality separately for the boundary formulations of Section \ref{sec:lbm_bcs}.
\begin{itemize}
    \item For the periodic formulation in Eq. \eqref{eq:periodic_lattice}, the missing incoming population $f_q(\boldsymbol{x},t+\Delta t)$ is the post-collision population $f_r^*(\boldsymbol{y},t)$ with $r=q$ and with the node $\boldsymbol{y}$ determined by $\boldsymbol{x} = \mathcal{P}(\boldsymbol{y} + \boldsymbol{c}_q \Delta t)$ (see Eq. \eqref{eq:periodic_def}). Since $\boldsymbol{y} + \boldsymbol{c}_q \Delta t\notin\mathbb{L}$, we have $\boldsymbol{y}\in\mathbb{B}$ and $r\in \bar{\mathcal{A}}(\boldsymbol{y})$. Each missing incoming population is thus replaced by a unique outgoing post-collision population from the opposite side of the domain, and each outgoing population is used exactly once.
    \item For the Dirichlet and Neumann formulations in Eqs. \eqref{eq:bb} and \eqref{eq:abb} with zero boundary data, we have $f_q(\boldsymbol{x},t+\Delta t) = \pm f^*_{\bar{q}}(\boldsymbol{x},t)$, i.\,e. $\boldsymbol{y} = \boldsymbol{x}$ and $r=\bar{q}$ with the opposite index of Eq. \eqref{eq:opposite}. Because $\boldsymbol{c}_{\bar{q}} = -\boldsymbol{c}_q$, we have $q\in\mathcal{B}(\boldsymbol{x})$ if and only if $\bar{q}\in\bar{\mathcal{A}}(\boldsymbol{x})$, such that each outgoing population is again used exactly once. The sign has no influence on the norm, and $w_{\bar{q}} = w_q$, because opposite velocities belong to the same velocity class in Eq. \eqref{eq:weights_speed}.
\end{itemize}
Based on the definition in Eq. \eqref{eq:complement}, we can add the right- and left-hand sides of Eqs. \eqref{eq:streaming_interior} and \eqref{eq:streaming_boundary} to obtain
\begin{equation}
    || \boldsymbol{f} ||^2_{W^{-1}}(t+\Delta t) = || \boldsymbol{f}^* ||^2_{W^{-1}}(t) \qquad \forall t\in\mathbb{T}.
\end{equation}
\end{proof}
Finally, we can combine the results in Propositions \ref{prop:stability_collision} and \ref{prop:stability_streaming} and obtain Eq. \eqref{eq:stability}.

\subsection{Oscillatory mode investigation} \label{sec:oscillatory}

From numerical experiments, we observed an undamped oscillatory grid mode that can exist for certain boundary configurations and that gets excited by an incompatible initial condition. Based on this understanding, in the following we motivate the modified initialization procedure presented in Section \ref{sec:parametetrization}. Note that this observation is not in conflict with the stability established in the previous section, because this mode does not grow and therefore does not contradict Eq. \eqref{eq:stability}.

For the purpose of this investigation, we write one lattice Boltzmann step in the compact form
\begin{equation}
    \label{eq:lbm_compact}
        \boldsymbol{f}(\cdot,t+\Delta t) = \mathcal{S} \mathcal{C} \boldsymbol{f}(\cdot,t) + \boldsymbol{d} \qquad \forall t\in\mathbb{T},
\end{equation}
where $\mathcal{C}$ is the global collision operator without the forcing term and $\mathcal{S}$ denotes the streaming, including the boundary formulations of Eqs. \eqref{eq:periodic_lattice}, \eqref{eq:bb} and \eqref{eq:abb} with zero boundary data, so that both operators are linear. $\boldsymbol{f}(\cdot,t):\mathbb{L}\rightarrow\mathbb{R}^Q$ is the population function at one time instance, and $\boldsymbol{d}:\mathbb{L}\rightarrow\mathbb{R}^Q$ collects the contributions of the data, i.\,e. the streamed forcing term (see Eq. \eqref{eq:forcing}) and the boundary source terms that supply nonzero displacement or traction data (see Eqs. \eqref{eq:bb} and \eqref{eq:abb}). Because the body load and the boundary values are constant in time (see Section \ref{sec:elastostatics}), $\boldsymbol{d}$ does not depend on $t$.

Next, we introduce the oscillatory modes and demonstrate their interaction with the lattice Boltzmann formulation. To this end, consider the lattice modes $\boldsymbol{z}_\alpha:\mathbb{L}\rightarrow\mathbb{R}^Q$ for each $\alpha=1,2,3$, defined as follows
\begin{equation}
    \label{eq:mode}
    \begin{split}
        \boldsymbol{z}_\alpha(\boldsymbol{x})&:= (-1)^{n_\alpha(\boldsymbol{x})} B_j \boldsymbol{e}_\alpha \qquad \forall \boldsymbol{x}\in\mathbb{L} \text{ and } \forall \alpha=1,2,3, \\
        \text{with } n_\alpha(\boldsymbol{x})&:= \tfrac{1}{\Delta x} \boldsymbol{x}\cdot \boldsymbol{e}_\alpha-\tfrac{1}{2} \qquad \forall \boldsymbol{x}\in\mathbb{L} \text{ and } \forall \alpha=1,2,3.
    \end{split}
\end{equation}
Here $n_\alpha:\mathbb{L}\rightarrow \llbracket0,N_x-1 \rrbracket$ evaluates the lattice node index along the $\alpha$-coordinate for a given node position $\boldsymbol{x}$ (see Eq. \eqref{eq:lattice}). Furthermore, $B_j$ is defined in Eq. \eqref{eq:b} and $\boldsymbol{e}_\alpha$ for $\alpha=1,2,3$ are the unit basis vectors of the Cartesian reference frame. By its definition, $\boldsymbol{z}_\alpha$ has the first-order moment $\boldsymbol{j}=(-1)^{n_\alpha(\boldsymbol{x})}\boldsymbol{e}_\alpha$, which changes sign from each lattice node to its neighbor along the $\alpha$-coordinate direction and is constant in the other directions. If we apply the collision operator introduced in Eq. \eqref{eq:lbm_compact} to this mode, we observe that it is conserved, i.\,e.
\begin{equation}
    \mathcal{C}\boldsymbol{z}_\alpha=\boldsymbol{z}_\alpha \quad \Leftrightarrow \quad (I-B_\Xi\Omega_\Xi R_\Xi-B_\Psi\Omega_\Psi R_\Psi)(-1)^{n_\alpha(\boldsymbol{x})} B_j \boldsymbol{e}_\alpha = (-1)^{n_\alpha(\boldsymbol{x})} B_j \boldsymbol{e}_\alpha  \qquad \forall \boldsymbol{x}\in\mathbb{L} \text{ and } \forall \alpha=1,2,3,
\end{equation}
where we have applied Proposition \ref{prop:b}. If we expand the definition of $B_j$ and $R_j$ (see Eqs. \eqref{eq:b} and \eqref{eq:r_j}, respectively) and use Eq. \eqref{eq:g_j}, we observe
\begin{equation}
    \left[\boldsymbol{z}_\alpha(\boldsymbol{x})\right]_q = (-1)^{n_\alpha(\boldsymbol{x})} \tfrac{w_q}{\theta} \ct_q \cdot \boldsymbol{e}_\alpha =  (-1)^{n_\alpha(\boldsymbol{x})} \tfrac{w_q}{\theta} \tilde{c}_{q,\alpha} \qquad \forall \boldsymbol{x}\in\mathbb{L}, \forall q\in\qset \text{ and } \forall \alpha=1,2,3.
\end{equation}
This shows that the mode is supported only by the components with nonzero streaming velocity component $\tilde{c}_{q,\alpha}$. Therefore, if $\boldsymbol{z}_\alpha$ undergoes normal streaming in the domain interior, each node sends the mode data to its ten neighbors with a nonzero $\tilde{c}_{q,\alpha}$ streaming component as follows
\begin{equation}
    (-1)^{n_\alpha(\boldsymbol{x})+\tilde{c}_{q,\alpha}}\tfrac{w_q}{\theta}\tilde{c}_{q,\alpha} \leftarrow (-1)^{n_\alpha(\boldsymbol{x})}\tfrac{w_q}{\theta}\tilde{c}_{q,\alpha} \qquad \forall \boldsymbol{x}\in\mathbb{L}\backslash \mathbb{B},\ \forall q\in\qset \quad \text{and} \quad \forall \boldsymbol{x}\in\mathbb{B},\ \forall q\in\mathcal{A}(\boldsymbol{x}),
\end{equation}
where the right-hand side is the value sent by the node $\boldsymbol{x}$ and the left-hand side is the value of the mode at the receiving node $\boldsymbol{x}+\boldsymbol{c}_q\Delta t$; the node and index sets are defined in Eqs. \eqref{eq:boundary_set} and \eqref{eq:stream_boundary}, respectively. Because $\tilde{c}_{q,\alpha}=\pm 1$ for all populations that carry the mode, we have $(-1)^{n_\alpha(\boldsymbol{x})+\tilde{c}_{q,\alpha}}=-(-1)^{n_\alpha(\boldsymbol{x})}$.
Therefore, every population that arrives by normal streaming carries the opposite sign of the mode at the receiving node, i.\,e. normal streaming switches the sign of the mode. At the boundary, we need to consider each case separately:
\begin{itemize}
    \item At periodic boundaries, the outgoing populations on one face replace the missing incoming populations on the opposite face (see Eq. \eqref{eq:periodic_lattice}). For the pair of  faces orthogonal to $\boldsymbol{e}_\alpha$, we obtain
    \begin{equation}
        \begin{split}
            (-1)^0 \tfrac{w_q}{\theta}\tilde{c}_{q,\alpha} &\leftarrow (-1)^{N_x-1}\tfrac{w_q}{\theta} \tilde{c}_{q,\alpha} \qquad \forall q \text{ such that } \tilde{c}_{q,\alpha} > 0, \\
            (-1)^{N_x-1} \tfrac{w_q}{\theta}\tilde{c}_{q,\alpha} &\leftarrow (-1)^0 \tfrac{w_q}{\theta}\tilde{c}_{q,\alpha} \qquad\quad\, \forall q \text{ such that } \tilde{c}_{q,\alpha} < 0,
        \end{split}
    \end{equation}
    where $N_x$ is the number of nodes along one coordinate direction (see Eq. \eqref{eq:lattice}). The sign is switched as in the domain interior if and only if $N_x$ is even. Across the other two pairs of faces, periodic streaming changes the node index $n_\alpha$ by $\tilde{c}_{q,\alpha}$ exactly as normal streaming does, unless the population also crosses a face orthogonal to $\boldsymbol{e}_\alpha$, which is the case above. Therefore, periodic boundaries switch the sign of the mode $\boldsymbol{z}_\alpha$ like normal streaming if $N_x$ is even.
    \item The Dirichlet boundary formulation in Eq. \eqref{eq:bb} implies for the mode at any boundary node $\boldsymbol{x}\in\mathbb{B}$
    \begin{equation}
        (-1)^{n_\alpha(\boldsymbol{x})} \tfrac{w_q}{\theta} \tilde{c}_{q,\alpha} \leftarrow (-1)^{n_\alpha(\boldsymbol{x})} \tfrac{w_{\bar{q}}}{\theta} \tilde{c}_{\bar{q},\alpha} = -(-1)^{n_\alpha(\boldsymbol{x})} \tfrac{w_q}{\theta} \tilde{c}_{q,\alpha} \qquad \forall q\in\mathcal{B}(\boldsymbol{x}),
    \end{equation}
    where we applied the opposite index definition from Eq. \eqref{eq:opposite}. As a result, the Dirichlet boundary formulation switches the sign of the mode $\boldsymbol{z}_\alpha$ like normal streaming, irrespective of the number of nodes $N_x$.
    \item Lastly, the Neumann boundary formulation in Eq. \eqref{eq:abb} does not switch the sign, because
    \begin{equation}
        (-1)^{n_\alpha(\boldsymbol{x})} \tfrac{w_q}{\theta} \tilde{c}_{q,\alpha} \leftarrow -(-1)^{n_\alpha(\boldsymbol{x})} \tfrac{w_{\bar{q}}}{\theta} \tilde{c}_{\bar{q},\alpha} = (-1)^{n_\alpha(\boldsymbol{x})} \tfrac{w_q}{\theta} \tilde{c}_{q,\alpha} \qquad \forall q\in\mathcal{B}(\boldsymbol{x}).
    \end{equation}
    Hence, the mode $\boldsymbol{z}_\alpha$ is not reproduced with switched sign as soon as the Neumann boundary formulation acts on some missing incoming population with $\tilde{c}_{q,\alpha}\neq0$. Because every face of the cube $(0,1)^3$ has such populations, this is the case as soon as any of its faces is a Neumann boundary. In our numerical experiments, no undamped oscillation was observed in this case.
\end{itemize}
In total, we have
\begin{equation}
    \mathcal{S}\mathcal{C}\boldsymbol{z}_\alpha = -\boldsymbol{z}_\alpha \qquad \forall \alpha=1,2,3,
\end{equation}
if only Dirichlet or periodic boundaries are present and if, in case the faces orthogonal to $\boldsymbol{e}_\alpha$ are periodic, $N_x$ is even.

Next, we discuss the behavior of the mode $\boldsymbol{z}_\alpha$ not in the previous isolated setting, but within the context of a normal lattice Boltzmann time stepping procedure. To this end, we define the $W^{-1}$-weighted lattice projection onto this mode
\begin{equation}
    \label{eq:lattice_projection}
    \mu_\alpha(\boldsymbol{f}) := \sum_{\boldsymbol{x}\in\mathbb{L}} \Delta x^3 \frac{\langle \boldsymbol{z}_\alpha(\boldsymbol{x}), \boldsymbol{f}(\boldsymbol{x}) \rangle_{W^{-1}}}{\langle \boldsymbol{z}_\alpha(\boldsymbol{x}), \boldsymbol{z}_\alpha(\boldsymbol{x}) \rangle_{W^{-1}}} = \sum_{\boldsymbol{x}\in\mathbb{L}} \Delta x^3 \frac{(-1)^{n_\alpha(\boldsymbol{x})}\boldsymbol{e}_\alpha^T g_j^{-1}R_j  \boldsymbol{f}(\boldsymbol{x})}{\boldsymbol{e}_\alpha^T g_j^{-1}R_j W R_j^T g_j^{-1}\boldsymbol{e}_\alpha} = \sum_{\boldsymbol{x}\in\mathbb{L}} \Delta x^3 (-1)^{n_\alpha(\boldsymbol{x})} \boldsymbol{e}_\alpha \cdot R_j \boldsymbol{f}(\boldsymbol{x}) \quad \forall\boldsymbol{f}:\mathbb{L}\rightarrow \mathbb{R}^Q,
\end{equation}
where $\langle \bullet, \bullet\rangle_{W^{-1}}$ is defined in Eq. \eqref{eq:w_norm} and we applied Eqs. \eqref{eq:gram} and \eqref{eq:g_j}. Based on this definition, we can track the amplitude of this mode during a lattice Boltzmann time step, assuming that the boundary configuration supports the mode. First, the collision conserves the first-order moments, i.\,e. $R_j \mathcal{C}\boldsymbol{f} = R_j \boldsymbol{f}$ at every node by Proposition \ref{prop:b}, so that $\mu_\alpha(\mathcal{C}\boldsymbol{f}) = \mu_\alpha(\boldsymbol{f})$ by the last expression in Eq. \eqref{eq:lattice_projection}. Secondly, as in the proof of Proposition \ref{prop:stability_streaming}, the streaming only moves populations between positions with equal weights, so that $\sum_{\boldsymbol{x}\in\mathbb{L}} \langle
\mathcal{S}\boldsymbol{v}_1,\mathcal{S}\boldsymbol{v}_2 \rangle_{W^{-1}} = \sum_{\boldsymbol{x}\in\mathbb{L}} \langle \boldsymbol{v}_1,\boldsymbol{v}_2 \rangle_{W^{-1}}$ for any $\boldsymbol{v}_1,\boldsymbol{v}_2:\mathbb{L}\rightarrow\mathbb{R}^Q$. With $\boldsymbol{z}_\alpha = -\mathcal{S}\boldsymbol{z}_\alpha$ and because the denominator in Eq. \eqref{eq:lattice_projection} is the same at all nodes, this gives $\mu_\alpha(\mathcal{S}\boldsymbol{v}) = -\mu_\alpha(\boldsymbol{v})$ for any $\boldsymbol{v}:\mathbb{L}\rightarrow\mathbb{R}^Q$. Applying both results to the compact notation introduced in Eq. \eqref{eq:lbm_compact}, we obtain
\begin{equation}
    \label{eq:oscillation}
    \mu_\alpha(\boldsymbol{f}(\cdot,t+\Delta t)) = -\mu_\alpha(\boldsymbol{f}(\cdot,t)) + \mu_\alpha(\boldsymbol{d}) \qquad \forall t\in\mathbb{T} \text{ and } \forall \alpha =1,2,3.
\end{equation}
It is straightforward to show that the amplitude oscillates around $\hat{\mu}_\alpha:=\mu_\alpha(\boldsymbol{d})/2$, which gives
\begin{equation}
    \label{eq:inconsistent}
    \mu_\alpha(\boldsymbol{f}(\cdot,t)) - \hat{\mu}_\alpha= (-1)^k \left( \mu_\alpha(\boldsymbol{f}(\cdot,0)) - \hat{\mu}_\alpha \right) = -(-1)^k \hat{\mu}_\alpha \qquad \forall t=k\Delta t\in\mathbb{T} \text{ and } \forall \alpha =1,2,3,
\end{equation}
where we introduced our initialization $\boldsymbol{f}(\cdot,0)=\boldsymbol{0}$ from Eq. \eqref{eq:f_init}. Additionally, we can show that the projection of the steady-state solution ${\boldsymbol{f}_s}$, i.\,e. ${\boldsymbol{f}_s} = \mathcal{SC}{\boldsymbol{f}_s}+\boldsymbol{d}$, satisfies $\hat{\mu}_\alpha = \mu_\alpha({\boldsymbol{f}}_s)$. While, in our numerical experiments, all other modes  relax towards their steady state, the mode $\boldsymbol{z}_\alpha$ (once it is excited) keeps oscillating, and therefore ${\boldsymbol{f}}_s$ cannot be reached with the standard time stepping procedure. Without going into the detailed calculations, we can estimate with Eq. \eqref{eq:lattice_projection} that $\hat{\mu}_\alpha=\mathcal{O}(\Delta x)$ if nonzero Dirichlet data is supplied. As a result, the displacement solution of the lattice Boltzmann formulation contains a first-order grid oscillation and the formal second-order consistency of Section \ref{sec:consistency} breaks down. This result is not in contradiction with the analysis in Section \ref{sec:consistency}, because it assumed smooth solutions, which the oscillatory mode in Eq. \eqref{eq:mode} clearly violates. Finally, note that the stress solution defined in Eq. \eqref{eq:pi_bar} is not affected by this mode, because we have $R_\Xi \boldsymbol{z}_\alpha(\boldsymbol{x}) = \boldsymbol{0}$ for any $\boldsymbol{x}\in\mathbb{L}$ and $\alpha=1,2,3$ (see Eq. \eqref{eq:mode} and Proposition \ref{prop:b}).

In the following, we briefly discuss two possible remedies. First, instead of deriving the numerical solution from a single time step, we compute the average of two subsequent time step solutions to remove the oscillatory part in the output. Based on Eq. \eqref{eq:oscillation}, we obtain 
\begin{equation}
    \tfrac{1}{2}\left(\mu_\alpha(\boldsymbol{f}(\cdot,t+\Delta t)) + \mu_\alpha(\boldsymbol{f}(\cdot,t)) \right) = \tfrac{1}{2}\left(-\mu_\alpha(\boldsymbol{f}(\cdot,t)) + \mu_\alpha(\boldsymbol{d}) + \mu_\alpha(\boldsymbol{f}(\cdot,t)) \right) = \hat{\mu}_\alpha.
\end{equation}
Secondly, we show the effect of the modified initialization procedure in Section \ref{sec:parametetrization}, where we initialize with $\boldsymbol{f}(\cdot,0)=\boldsymbol{0}$ and halve the result of the first time step. With the compact notation of Eq. \eqref{eq:lbm_compact} the modified first step reads
\begin{equation}
    \boldsymbol{f}(\cdot,\Delta t) = \tfrac{1}{2}(\mathcal{SC}\boldsymbol{f}(\cdot,0) + \boldsymbol{d}) = \tfrac{1}{2}\boldsymbol{d}.
\end{equation}
Projecting this solution onto the oscillatory mode with Eq. \eqref{eq:lattice_projection} gives
\begin{equation}
    \mu_\alpha\left(\boldsymbol{f}(\cdot,\Delta t)\right) = \mu_\alpha\left(\tfrac{1}{2}\boldsymbol{d}\right) = \hat{\mu}_\alpha \quad \Rightarrow \quad \mu_\alpha(\boldsymbol{f}(\cdot,t)) - \hat{\mu}_\alpha = 0 \qquad \forall t\in\mathbb{T} \text{ and } t\geq \Delta t,
\end{equation}
where the implication follows from Eq. \eqref{eq:oscillation}.
Therefore, the $\mathcal{O}(\Delta x)$ oscillation of this mode is not only compensated in the output but removed for all subsequent time steps.

\section{Numerical verification} \label{sec:verification}

In this section, we present a number of numerical experiments to verify the derivations and main results of the previous sections. In Section \ref{sec:setup} we first introduce the problem setup based on the method of manufactured solutions \cite{Roache2002} and define the error norms. In the same section, we introduce the various subclasses of linear elastic material models and the boundary configurations on which we verify the new formulation. In Section \ref{sec:num_comparison}, we demonstrate that the formulations in Sections \ref{sec:lbm} and \ref{app:acoustic} approach the same numerical error in steady state, but at vastly different speeds. Therefore, all convergence studies in Section \ref{sec:num_convergence} use the modified formulation from \ref{app:acoustic}, where we confirm second-order convergence across all material models for periodic, Dirichlet, and mixed Dirichlet and Neumann boundary problems for the displacement and for the stress solutions in the $L_2$ norm.

\subsection{Problem setup} \label{sec:setup}

As discussed in Section \ref{sec:elastostatics}, we limit ourselves to the cubic domain $(0,1)^3$ with pseudo-time running in the interval $(0,t_f)$. In practice, we choose $t_f$ large enough so that the stopping criterion is reached. The stopping criterion based on the change between two time steps is defined as
\begin{equation}
    \label{eq:tol}
    \frac{L_\infty( \boldsymbol{f}(\cdot, t+\Delta t) - \boldsymbol{f}(\cdot, t) )}{L_\infty(\boldsymbol{f}(\cdot, t+\Delta t))} < \text{TOL},
\end{equation}
where $L_\infty(\bullet)$ denotes the largest absolute value over all lattice nodes and all populations, and the tolerance is set to $\text{TOL}=10^{-12}$ for all examples in this section. To be able to reach this criterion for all boundary configurations, we employ the modified initialization procedure described in Section \ref{sec:parametetrization}.

We assess the accuracy of the new lattice Boltzmann formulation with the method of manufactured solutions. To this end, we propose the following target displacement solution for all experiments
\begin{equation}
    \begin{split}
\hat{\boldsymbol{u}}(\boldsymbol{x}) &=
\begin{bmatrix}
\tfrac{1}{4}\sin(\varphi_0 + \tfrac{2}{5}) + \tfrac{1}{10}\cos\varphi_1 \\
\tfrac{1}{4}\cos(\varphi_1 + \tfrac{1}{5}) + \tfrac{1}{10}\sin(\varphi_2 + 1) \\
\tfrac{1}{4}\sin(\varphi_2 + 1) + \tfrac{1}{10}\cos(\varphi_0 + \tfrac{3}{10})
\end{bmatrix} \qquad \forall \boldsymbol{x}\in\mathbb{R}^3, \\
\text{with } \varphi_0 &= 2\pi\,(x_1+x_2+2x_3), \qquad\varphi_1 = 2\pi\,(x_1+2x_2+x_3), \qquad\varphi_2 = 2\pi\,(2x_1+x_2+x_3), \\
\text{and } \boldsymbol{x} &= \left[\begin{matrix}x_1 &x_2 &x_3\end{matrix}\right]^T.
\end{split}
\end{equation}
In particular, $\hat{\boldsymbol{u}}:\mathbb{R}^3\rightarrow\mathbb{R}^3$ is periodic in the sense of Eq. \eqref{eq:periodic} and we satisfy Eq. \eqref{eq:solvability}, so that this solution is suitable for the periodic problem. With $\hat{\boldsymbol{u}}$ as the starting point, we compute the corresponding body load according to quasi-static linear elasticity (Eq. \eqref{eq:pde} with $\partial_t\boldsymbol{u}=\boldsymbol{0}$) and set the boundary value functions with Eqs. \eqref{eq:dbc} and \eqref{eq:nbc}, respectively. For a given material stiffness $C$, we obtain
\begin{align}
    \boldsymbol{\sigma}(\hat{\boldsymbol{u}}) &= C\boldsymbol{\epsilon}(\hat{\boldsymbol{u}}), \\
    \boldsymbol{b} &= - \text{div}\left(\boldsymbol{\sigma}(\hat{\boldsymbol{u}})|_{(0,1)^3}\right), \\
    \boldsymbol{u}_D &= \hat{\boldsymbol{u}}|_{\Gamma_D}, \\
    \boldsymbol{T} &= N(\boldsymbol{n})\boldsymbol{\sigma}(\hat{\boldsymbol{u}})|_{\Gamma_N},
\end{align}
where $(\bullet)|_{(0,1)^3}$ denotes the restriction of the function onto the domain $(0,1)^3$. Subsequently, we apply the body load and boundary data as input to the lattice Boltzmann formulation and assess its ability to recover $\hat{\boldsymbol{u}}$. In order to quantify the discretization error of our numerical scheme, we introduce
\begin{equation}
    \begin{array}{ll}
        \boldsymbol{e}^u(\cdot,t) := \bar{\boldsymbol{\jmath}}(\cdot,t) - \hat{\boldsymbol{u}}|_\mathbb{L} &\qquad \forall t\in\mathbb{T}, \\[1ex]
        \boldsymbol{e}^\sigma(\cdot,t) := -\tfrac{1}{\lambda\Delta x} \bar{\boldsymbol{\Pi}}(\cdot,t) - \boldsymbol{\sigma}(\hat{\boldsymbol{u}})|_\mathbb{L}&\qquad \forall t\in\mathbb{T},
    \end{array}
\end{equation}
where $\bar{\boldsymbol{\jmath}}$ and $\bar{\boldsymbol{\Pi}}$ are defined in Eqs. \eqref{eq:jbar} and \eqref{eq:pi_bar}, respectively. Here, $\lambda = \Delta t/\Delta x^2$ for both variants, so that the prefactor of
$\bar{\boldsymbol{\Pi}}$ equals $-\Delta x/\Delta t = -c$. Subsequently, we measure the error in the $L_2$ and $L_\infty$ norms, which for any $\boldsymbol{a}:\mathbb{L}\times\mathbb{T}\rightarrow \mathbb{R}^n$ with some positive integer $n$ are defined as
\begin{alignat}{3}
    \label{eq:l2}
    L_2(\boldsymbol{a})(t) &:= \left(\Delta x^3 \sum_{\boldsymbol{x}\in\mathbb{L}} |\boldsymbol{a}(\boldsymbol{x},t)|_2^2\right)^{\tfrac{1}{2}} \qquad &&\forall t\in\mathbb{T}, \\
    \label{eq:linf}
    L_\infty(\boldsymbol{a})(t) &:= \max_{\boldsymbol{x}\in\mathbb{L}} |\boldsymbol{a}(\boldsymbol{x},t)|_\infty\qquad &&\forall t\in\mathbb{T}.
\end{alignat}
Here $|\bullet|_2$ and $|\bullet|_\infty$ are the Euclidean and maximum norms of a vector, respectively. Furthermore, we will exclusively present relative error norms, which we define as follows
\begin{equation}
\label{eq:lrel}
L_{p,rel}^u(t) := \frac{L_p(\boldsymbol{e}^u)(t)}{L_2(\hat{\boldsymbol{u}}|_\mathbb{L})},
\qquad L_{p,rel}^\sigma(t) :=
\frac{L_p(\boldsymbol{e}^\sigma)(t)}{L_2(\boldsymbol{\sigma}(\hat{\boldsymbol{u}})|_\mathbb{L})}
\qquad \forall t\in\mathbb{T} \text{ and } \forall p\in\{2,\infty\},
\end{equation}
i.\,e. both error norms are normalized with the $L_2$ norm of the exact solution on the lattice.
Lastly, we introduce a number of linear elastic material classes on which we verify the new formulation. Within the set of admissible materials, where $C(\boldsymbol{x})$ is symmetric positive definite for all $\boldsymbol{x}\in(0,1)^3$, we consider the following materials with increasing complexity that are relevant for science and engineering applications \cite{Timoshenko1970,Ting1996}.
\begin{itemize}
    \item Isotropic materials with
        \begin{equation}
            \begin{split}
                C &= \begin{pmatrix}
            l + 2\mu & l        & l        & 0   & 0   & 0   \\
            l        & l + 2\mu & l        & 0   & 0   & 0   \\
            l        & l        & l + 2\mu & 0   & 0   & 0   \\
            0              & 0              & 0              & \mu & 0   & 0   \\
            0              & 0              & 0              & 0   & \mu & 0   \\
            0              & 0              & 0              & 0   & 0   & \mu
            \end{pmatrix} \\
            \text{with } l &= \frac{2 \mu \nu}{1-2\nu},
            \end{split}
        \end{equation}
        where $\mu>0$ and $-1<\nu<\frac{1}{2}$ are the shear modulus and the Poisson's ratio, respectively.
    \item Cubic materials defined as
        \begin{equation}
            C = \begin{pmatrix}
            C_{11} & C_{12} & C_{12} & 0      & 0      & 0      \\
            C_{12} & C_{11} & C_{12} & 0      & 0      & 0      \\
            C_{12} & C_{12} & C_{11} & 0      & 0      & 0      \\
            0      & 0      & 0      & C_{44} & 0      & 0      \\
            0      & 0      & 0      & 0      & C_{44} & 0      \\
            0      & 0      & 0      & 0      & 0      & C_{44}
            \end{pmatrix},
        \end{equation}
        with $C_{11},C_{44}>0$ and $-\frac{1}{2}C_{11}<C_{12}<C_{11}$. $A=\frac{2 C_{44}}{C_{11}-C_{12}}$ is the so-called Zener ratio that quantifies the degree of anisotropy.
    \item Orthotropic materials, for which the compliance $C^{-1}$ reads
        \begin{equation}
            C^{-1} =
    \begin{pmatrix}
    \frac{1}{E_1}         & -\frac{\nu_{12}}{E_1} & -\frac{\nu_{13}}{E_1} & 0                & 0                & 0                \\[1.2ex]
    -\frac{\nu_{12}}{E_1} & \frac{1}{E_2}         & -\frac{\nu_{23}}{E_2} & 0                & 0                & 0                \\[1.2ex]
    -\frac{\nu_{13}}{E_1} & -\frac{\nu_{23}}{E_2} & \frac{1}{E_3}         & 0                & 0                & 0                \\[1.2ex]
    0                     & 0                     & 0                     & \frac{1}{G_{12}} & 0                & 0                \\[1.2ex]
    0                     & 0                     & 0                     & 0                & \frac{1}{G_{13}} & 0                \\[1.2ex]
    0                     & 0                     & 0                     & 0                & 0                & \frac{1}{G_{23}}
    \end{pmatrix}.
        \end{equation}
        In order to obtain an admissible material, we need $E_1,E_2,E_3,G_{12},G_{13},G_{23}>0$ and $|\nu_{12}|<\sqrt{E_1/E_2}$, $|\nu_{13}|<\sqrt{E_1/E_3}$, $|\nu_{23}|<\sqrt{E_2/E_3}$, where the bounds on the Poisson's ratios are only necessary conditions. Both cubic and orthotropic materials can also rotate so that their anisotropy does not align with the Cartesian analysis frame. To this end, we first transform the stiffness matrix into its tensor representation, apply the rotation, and transform back, i.\,e.
        \begin{equation}
            \breve{C}_{ijkl}^r = \sum_{a,b,c,d=1}^3 U_{ia}U_{jb}U_{kc}U_{ld} \breve{C}_{abcd},
        \end{equation}
        where $\breve{C}_{ijkl}$ are the components of the fourth-order stiffness tensor that corresponds to $C$, $\breve{C}^r_{ijkl}$ are the components of the rotated tensor, and $U\in\mathbb{R}^{3 \times 3}$ is a proper orthogonal matrix.
    \item Random triclinic materials with all 21 components independent, which we parametrize as
        \begin{equation}
            C = a I + b MM^T.
        \end{equation}
        $M\in\mathbb{R}^{6 \times 6}$ is generated by randomly drawing each component from a standard normal distribution. The parameters $a,b>0$ are introduced to control the condition number $\kappa = \text{cond}(C)$, which describes the contrast between the stiffest and the softest mode.
\end{itemize}
The parameters for each material model used in the convergence studies are summarized in Table \ref{tab:materials}. In case of the cubic anisotropy, we select two parameter sets, leading to a Zener ratio below and above one. In addition, we consider orthotropic anisotropy with and without a custom rotation, where the rotation is defined through  the direction of its rotation axis $\boldsymbol{r}\in\mathbb{R}^3$ and angle $r_\phi$ (in radians). For triclinic materials, we also distinguish two cases with high and low condition numbers $\kappa$. Lastly, we report $3/(4a_{max})$, which is the constant in the time step specification of both method variants (see Eq. \eqref{eq:time_select} and its counterpart in \ref{app:acoustic}).

\begin{table}[htb]
    \caption{Material parameters for the numerical verification.}
    \label{tab:materials}
    \centering
    \begin{tabular}{l | p{5cm} |  r}
        Material & Parameters & $3/(4a_{max})$ \\ \hline
        isotropic & $\mu=1.0$, $\nu=0.3$ & $0.0641$ \\
        cubic, $A=0.5$ & $C_{11}=1.0$, $C_{12} = 0.5$, $C_{44} = 0.125$ & $0.2083$ \\
        cubic, $A=3$ & $C_{11}=1.0$, $C_{12} = 0.5$, $C_{44} = 0.75$ & $0.1111$ \\
        orthotropic & $E_1=1.0$, $E_2 = 0.6$, $E_3 = 0.35$, $G_{12} = 0.2$, $G_{13}=0.25$, $G_{23}=0.3$, $\nu_{12} = 0.25$, $\nu_{13} = 0.3$, $\nu_{23} = 0.35$ & $0.2080$ \\
        rotated orthotropic & same material parameters, \newline $\boldsymbol{r} = [\begin{matrix}1.0&2.0&3.0\end{matrix}]^T$, $r_\phi=0.7$ & $0.2080$ \\ 
        triclinic, $\kappa=5.4$ & $a=1.0$, $b=0.1667$ & $0.0175$ \\
        triclinic, $\kappa=38$ & $a=0.1$, $b=0.1667$ & $0.0213$
    \end{tabular}
\end{table}

Additionally, we investigate one heterogeneous material defined as
\begin{equation}
\label{eq:heterogeneous}
    \begin{split}
        C(\boldsymbol{x}) &= \tfrac{1}{2}(1-s(\boldsymbol{x})) C_1 + \tfrac{1}{2}(1+s(\boldsymbol{x})) C_2 \\
        \text{with } s(\boldsymbol{x}) &= \sin(2\pi x_1)\sin(2\pi x_2)\sin(2\pi x_3) \qquad \boldsymbol{x} = [\begin{matrix}x_1&x_2&x_3\end{matrix}]^T,
    \end{split}
\end{equation}
where $C_1$ is the rotated orthotropic material with the parameters given in Table \ref{tab:materials} and $C_2$ a cubic material using $C_{11} = 1.0$, $C_{12} = 0.6$ and $C_{44} = 0.15$. Note that the heterogeneous material definition satisfies the periodicity constraint of Eq. \eqref{eq:periodic} and therefore can be used for the periodic convergence study as well. For this material, the stiffness is sampled over the same grid for all lattice resolutions, defined as $\left\{ \boldsymbol{x}\in [0,1]^3 : x_\alpha = n/65, \; \forall \alpha=1,2,3 \text{ and } \forall n\in\mathbb{N} \right\}$, for which we obtain $3/(4a_{max})=0.1894$.

Lastly, we define the three boundary configurations, which we apply for all studies in this section. We distinguish between the fully periodic, the Dirichlet and the mixed Dirichlet and Neumann problem. The details of each boundary configuration are summarized in Table \ref{tab:bcs}.

\begin{table}[htb]
    \caption{Boundary configurations for the numerical verification.}
    \label{tab:bcs}
    \centering
    \begin{tabular}{l | p{10cm}}
        Configuration & Boundary definition \\ \hline
        periodic & pairwise periodic faces on all sides \\
        Dirichlet & Dirichlet boundary on all faces \\
        mixed  & Dirichlet boundary on the faces with $\boldsymbol{x} \cdot \boldsymbol{e}_1 = 0$ and $\boldsymbol{x} \cdot \boldsymbol{e}_3 = 1$, \par Neumann boundary on all other faces; at edges where the Dirichlet and a Neumann boundary meet, the Dirichlet boundary applies.
    \end{tabular}
\end{table}

\subsection{Comparison of the two variants} \label{sec:num_comparison}

\begin{figure}[htb]
    \centering
    \includegraphics{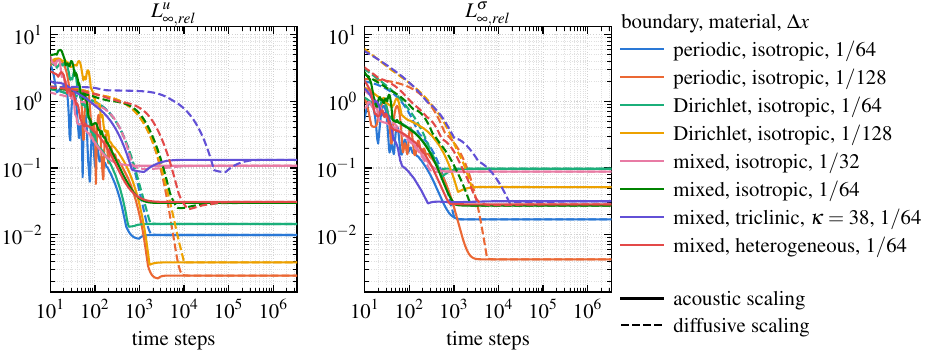}
    \caption{Comparison of the time evolution of the error norms for both model variants.}
    \label{fig:norms_time}
\end{figure}

In this section, we compare the accuracy and convergence speed of the two variants of the model using the various material models and boundary configurations listed in Tables \ref{tab:materials} and \ref{tab:bcs}, respectively. In the following, we refer to the formulation in Section \ref{sec:lbm} as the diffusive variant and to the modified formulation in \ref{app:acoustic} as the acoustic variant. Figure \ref{fig:norms_time} shows the time evolution of the relative $L_\infty$ norm of the displacement and stress errors, indicating that both variants converge to the same steady-state error for all the examples considered. However, the transient evolution towards steady state is different, with the acoustic variant displaying faster convergence.

\begin{figure}[htb]
    \centering
    \includegraphics{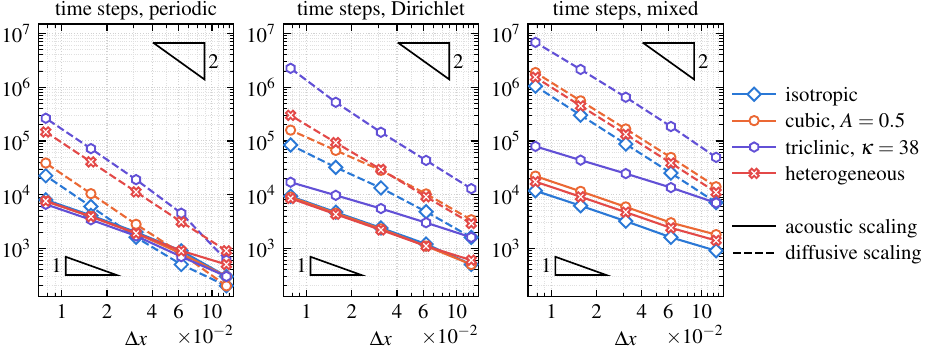}
    \caption{Number of time steps until convergence for both model variants.}
    \label{fig:step_scaling}
\end{figure}

To further investigate the time until convergence, we compare the number of time steps required until the tolerance criterion of Eq. \eqref{eq:tol} is met. Figure \ref{fig:step_scaling} shows this number for all boundary configurations (see Table \ref{tab:bcs}), some material models (see Table \ref{tab:materials}) and for different lattice spacings $\Delta x$. As anticipated from the theoretical analyses in Section \ref{sec:consistency} and \ref{app:acoustic}, we see that the acoustic variant requires approximately $\mathcal{O}\left(1/\Delta x\right)$ steps, while the diffusive variant requires approximately $\mathcal{O}\left(1/\Delta x^2\right)$ steps. Especially for small $\Delta x$, this results in significantly lower computing effort when using the acoustic variant in \ref{app:acoustic}. Since we attain the same results with both variants (see Figure \ref{fig:norms_time}), we use the acoustic variant for all convergence studies in the next section.

\subsection{Convergence studies} \label{sec:num_convergence}

Based on the problem specifications and discretization settings introduced in Section \ref{sec:setup}, we perform convergence studies for all material models in Table \ref{tab:materials} (including the heterogeneous material of Eq. \eqref{eq:heterogeneous}) and all boundary configurations in Table \ref{tab:bcs} using the modified formulation in \ref{app:acoustic}. We focus mainly on the experimental order of convergence, based on relative error norms as specified in Eq. \eqref{eq:lrel} with $\Delta x \in \{2^{-n}:n\in\llbracket3,9\rrbracket\}$. All norm results are presented at time $t^*\in\mathbb{T}$ when the stopping criterion in Eq. \eqref{eq:tol} is first satisfied (based on a check every 100 iterations).

\begin{figure}[htb]
    \centering
    \includegraphics{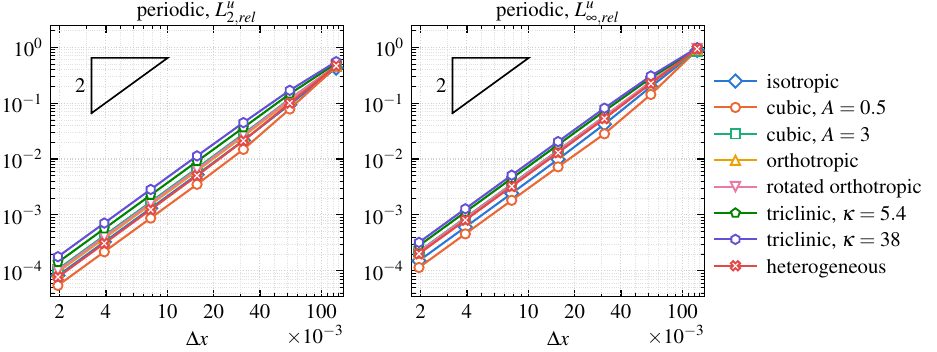}
    \caption{Convergence study with periodic boundaries showing the relative displacement errors for multiple material models.}
    \label{fig:periodic_u}
\end{figure}

\begin{figure}[htb]
    \centering
    \includegraphics{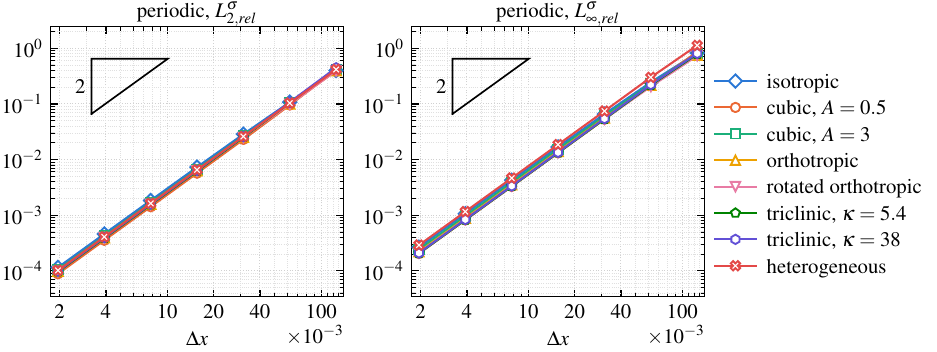}
    \caption{Convergence study with periodic boundaries showing the relative stress errors for multiple material models.}
    \label{fig:periodic_sigma}
\end{figure}

First, we consider the periodic problem, for which all results are summarized in Figures \ref{fig:periodic_u} and \ref{fig:periodic_sigma}. As predicted by the consistency analysis in \ref{app:acoustic}, we observe second-order convergence with respect to the exact displacement and stress solution, measured in both the relative $L_2$ and $L_\infty$ norms. For the error in the displacement field, we further observe in Figure \ref{fig:periodic_u} some pre-asymptotic convergence behavior in the case of very coarse solutions with large $\Delta x$. However, the theoretical second order is better approximated with sufficient spatial resolution. Furthermore, Figure \ref{fig:periodic_u} shows that the more complicated material models such as triclinic or orthotropic materials result in slightly larger absolute displacement errors, while still maintaining the same convergence order. In contrast, the stress errors shown in Figure \ref{fig:periodic_sigma} show only minimal variations between the different material models, with clean second-order convergence. In particular, the heterogeneous material reports errors within the error spread of the homogeneous cases and, therefore, indicates no additional challenge.

\begin{figure}[htb]
    \centering
    \includegraphics{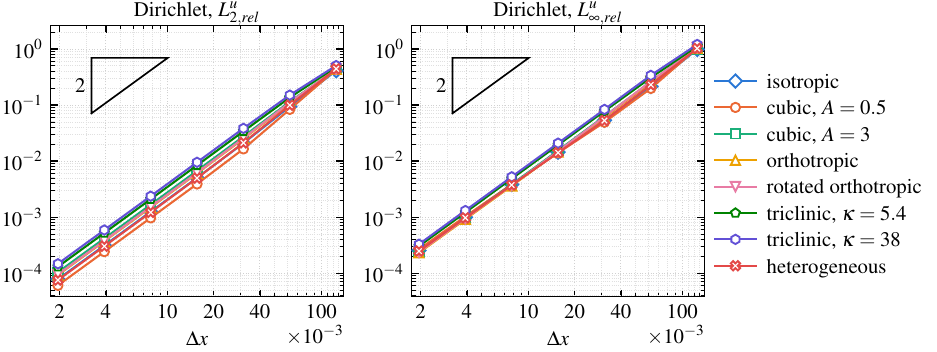}
    \caption{Convergence study with only Dirichlet boundaries showing the relative displacement errors for multiple material models.}
    \label{fig:dirichlet_u}
\end{figure}

\begin{figure}[htb]
    \centering
    \includegraphics{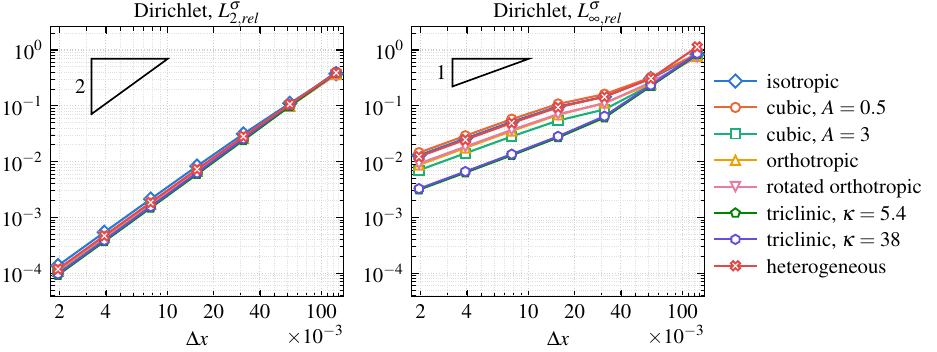}
    \caption{Convergence study with only Dirichlet boundaries showing the relative stress errors for multiple material models.}
    \label{fig:dirichlet_sigma}
\end{figure}

Repeating the same problem setup, but now with Dirichlet boundary conditions on all faces, leads to the results summarized in Figures \ref{fig:dirichlet_u} and \ref{fig:dirichlet_sigma}. If we compare the absolute values of the errors with the periodic case, we see only slightly larger values for both norms of the displacement error and for the $L_2$ norm of the stress. Again, the displacement errors shown in Figure \ref{fig:dirichlet_u} show the same pre-asymptotic convergence on coarse discretizations, as well as a similar trend in the absolute error values for the different material models. The largest difference can be seen in the $L_\infty$ norm of the stress error (see Figure \ref{fig:dirichlet_sigma}), where on the finer discretizations the convergence order drops to first order. The fact that this deterioration surfaces only in the $L_\infty$ norm on sufficiently fine discretizations hints towards an isolated phenomenon near the boundaries. In fact, a similar effect has already been discussed in previous works \cite{Boolakee2023a,Boolakee2025}. Without going into the details, it can be shown that, for the Dirichlet boundary formulation, the terms of the next order beyond those used to establish the consistency of the displacement cannot be satisfied by the coefficient functions of the domain interior. In turn, this  implies that the regular asymptotic expansion ansatz (see Eq. \eqref{eq:ansatz}) ceases to hold at the boundary beyond this order \cite{Junk2004,Junk2005}. As a consequence, the accuracy of the stress solution, which depends on the higher-order terms of the expansion, is locally reduced. However, because we observe an approximate second-order convergence of the stress error in the $L_2$ norm, we conclude that this effect remains local to the boundary.

\begin{figure}[htb]
    \centering
    \includegraphics{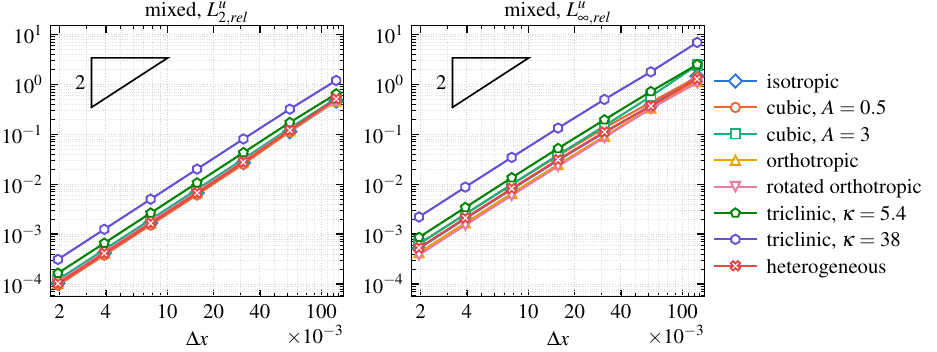}
    \caption{Convergence study with mixed boundaries showing the relative displacement errors for multiple material models.}
    \label{fig:mixed_u}
\end{figure}

\begin{figure}[htb]
    \centering
    \includegraphics{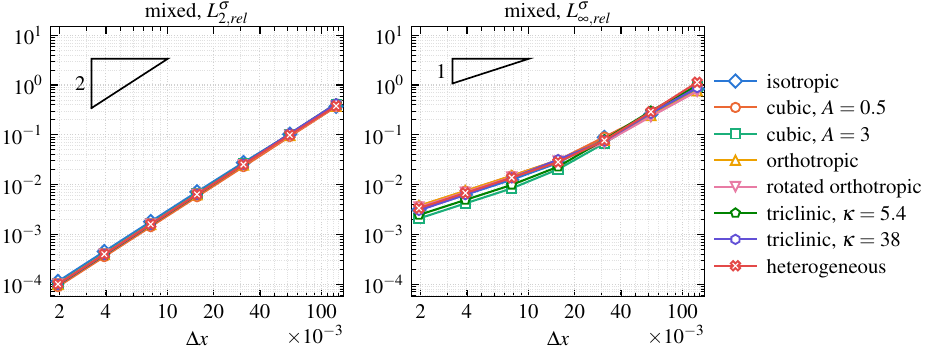}
    \caption{Convergence study with mixed boundaries showing the relative stress errors for multiple material models.}
    \label{fig:mixed_sigma}
\end{figure}

Finally, we investigate the mixed boundary problem as defined in Table \ref{tab:bcs}. Once again we see in Figure \ref{fig:mixed_u} that the displacement error displays second-order convergence in both norms, but the absolute error values are slightly higher than for the previous cases. Especially, the most challenging case involving the triclinic material with a high condition number shows significantly higher error values. An exact cause for this observation cannot be given at this stage and would require a more detailed error analysis. However, the asymptotic second-order convergence behavior appears intact in all cases. The behavior of the error in the stress solution shown in Figure \ref{fig:mixed_sigma} appears to be largely the same as for the Dirichlet problem. Once again, the reduced first-order convergence in the $L_\infty$ norm is attributed to the Dirichlet boundary formulation applied to two of the six faces. Additionally, because we experimentally observe that the second-order Dirichlet inconsistency is strongest at edges and corners where multiple Dirichlet boundaries meet, the effect is much less pronounced for this boundary configuration and only begins to show at very fine resolutions.

In total, we observed second-order convergence of the displacement solution in all investigated material classes as well as all boundary configurations. Additionally, the stress solution is approximately second-order convergent in the $L_2$ norm, but displays reduced first-order convergence in the $L_\infty$ norm. This phenomenon is attributed to a local second-order inconsistency at Dirichlet boundaries and therefore has only minor influence on the overall accuracy in the domain interior. Note that in this initial investigation we have not made any significant effort to optimize the absolute values of the relative error norms. In contrast, the straightforward choice of numerical parameters discussed in Section \ref{sec:parametetrization} and \ref{app:acoustic} is introduced only as a simple baseline formulation that satisfies the conditions of second-order consistency and stability in conjunction with the simple boundary formulations. We are confident that the relative errors for a given discretization can be significantly reduced by exploiting the free parameter choices, for which the current second-order consistency analysis makes no prediction.

Finally, let us remark that we have not explicitly numerically verified the stability of the formulation as derived in Section \ref{sec:stability}. However, the observation that all of the convergence studies among a vast class of different material models as well as boundary conditions did not show any convergence issues is in line with the stability of both variants of the new lattice Boltzmann formulation. 

\section{Conclusions} \label{sec:conclusions}

In this contribution, we propose two variants of a second-order accurate and stable lattice Boltzmann formulation for 3D linear elastostatics with arbitrary anisotropic and heterogeneous material properties. Building on the approach of \cite{Yin2016}, the diffusive variant approximates the equilibrium solution by advancing a diffusion-type problem in pseudo-time, whereas the acoustic variant reaches the same steady state through a telegraph-like equation. Both formulations employ the D3Q18 velocity set and a generalized MRT collision operator with dense and locally varying relaxation matrices. These relaxation matrices are parametrized in terms of symmetric positive definite matrices, which makes the stability analysis straightforward. Dirichlet and Neumann boundary conditions on axis-aligned boundaries are realized by simple bounce-back and anti bounce-back formulations, respectively, while the remaining free parameters are set by a robust default choice.

By means of a compact formulation of the asymptotic expansion technique, for both model variants we separately establish formal second-order consistency of the displacement solution for periodic problems and, in the steady state, with Dirichlet and Neumann boundaries. Moreover, we prove that the collision step does not increase the weighted $L_2$ grid norm and that the streaming step is an isometry in the same norm for all boundary formulations considered. We further identify an undamped oscillatory grid mode that exists for certain boundary configurations and show that halving the result of the first time step prevents its excitation. Numerical experiments indicate that both model variants obtain the same steady-state solution, but follow different transient behavior. Here, the acoustic variant demonstrates a significant speedup compared to the diffusive variant. Convergence studies with manufactured solutions confirm second-order convergence of the displacement solution for isotropic, cubic, orthotropic, triclinic and heterogeneous materials with periodic, Dirichlet and mixed boundary conditions. The stress solution converges at approximately second order in the $L_2$ norm, whereas Dirichlet boundaries locally reduce its convergence in the $L_\infty$ norm to first order.

With these results, the proposed formulations close the gaps outlined in the introduction for cube-like domains with axis-aligned boundaries. First, they extend our previous elastostatic formulations \cite{Boolakee2023,Boolakee2023a} from 2D to 3D. Second, the collision operator effectively adapts the moment space to the local material stiffness and thereby accommodates all 21 independent parameters of general anisotropic elasticity. Third, heterogeneous materials enter solely through the locally varying relaxation matrices, which preserves formal second-order consistency for smoothly varying stiffness and provable stability for arbitrary stiffness distributions. Fourth, in addition to the diffusive formulation, we propose a slightly modified variant that approximates the same steady-state solution in acoustic scaling, thereby significantly reducing the computational effort. In summary, the proposed formulations are both consistent and stable, while maintaining the structure of the native LBM, with purely local collision and nearest-neighbor streaming, and therefore remain well suited for massively parallel hardware.

Future research will pursue three main directions. First, the restriction to cube-like domains with axis-aligned boundaries needs to be lifted to make the method applicable to real-world problems with arbitrary geometries. While Dirichlet and Neumann boundary formulations on arbitrary domains are already available for 2D isotropic materials \cite{Boolakee2023a}, their extension to 3D anisotropic and heterogeneous materials, without sacrificing provable stability, remains an open challenge. Next, although the acoustic variant already reduces the number of time steps required to reach the steady state, the total computational effort still scales with $\mathcal{O}\left((1/\Delta x)^4\right)$. Further accelerating the convergence, e.\,g. by multigrid techniques \cite{Briggs2000,Mavriplis2006}, as recently used in \cite{Lunowa2026}, together with an efficient implementation on massively parallel hardware, is therefore essential to render the method competitive with established solvers. Lastly, many applications in solid mechanics require nonlinear material models such as hyperelastic constitutive laws. Judging from the performance of the LBM in nonlinear fluid mechanics, we expect that it lends itself naturally to nonlinear solid mechanics and may outperform conventional methods in certain applications. Recent works have taken first steps towards lattice Boltzmann schemes for nonlinear elastodynamics \cite{Mueller2025,Feng2027}. However, many aspects of stability and boundary formulations remain unresolved.

\section*{Declaration of competing interest}
The authors declare that they have no known competing financial interests or personal relationships that could have appeared to influence the work reported in this paper.

\section*{CRediT authorship contribution statement}
\textbf{Oliver Boolakee}: Conceptualization, Methodology, Software, Formal analysis, Investigation, Data curation, Writing – original draft, Writing – Review \& Editing, Visualization. \textbf{Julie Weverbergh}: Conceptualization, Methodology, Software, Formal analysis, Investigation, Data curation, Writing – original draft, Writing – Review \& Editing, Visualization. \textbf{Martin Geier}: Methodology, Formal analysis, Investigation, Writing – Review \& Editing. \textbf{Laura De Lorenzis}: Conceptualization, Methodology, Writing – Review \& Editing, Supervision, Funding acquisition.

\section*{Acknowledgments}
The authors at ETH Zürich acknowledge funding from the Swiss National Science Foundation, Switzerland, through Grant No.~2000-1-240064 ``Lattice Boltzmann for solid mechanics''. Martin Geier acknowledges financial support by the German Research Foundation (DFG) project number 414265976-TRR 277.

\section*{Data availability statement}
The code used for the numerical experiments can be found under: (link to be added before publication).

\section*{Declaration of generative AI in the manuscript preparation process}
During the preparation of this work the authors used Anthropic Claude to assist with code development, formal analysis and text formatting. After using this tool, the authors reviewed and edited the content as needed and take full responsibility for the content of the published article.

\appendix

\section{Neumann boundary identity} \label{app:neumann}

The formal proof of the Neumann boundary consistency (see Proposition \ref{prop:neumann}) relies on the identity
\begin{equation}
    \label{eq:identity}
    -\left[B_\Xi J \boldsymbol{\sigma}\right]_q = \frac{w_q}{\theta^2}\left( (2-|\ct_q|^2) \ct_q + (\ct_q + \boldsymbol{n}) \right) \cdot N(\boldsymbol{n})\boldsymbol{\sigma} \qquad \forall q\in\mathcal{B}(\boldsymbol{x}),
\end{equation}
where $\boldsymbol{\sigma}=\left[ \begin{matrix}\sigma_{11}&\sigma_{22}&\sigma_{33}&\sigma_{12}&\sigma_{13}&\sigma_{23}\end{matrix} \right]^T$ is some arbitrary vector with Voigt index convention and $\mathcal{B}(\boldsymbol{x})$ refers to the set of missing incoming populations (see Eq. \eqref{eq:boundary_map}) for any boundary node $\boldsymbol{x}\in\mathbb{B}$ (see Eq. \eqref{eq:boundary_set}). $B_\Xi$ and $J$ are defined in Eqs. \eqref{eq:b} and \eqref{eq:j}, respectively. The weights $w_q$ and the dimensionless lattice temperature $\theta$ are given in Eq. \eqref{eq:weights_speed} and the normalized lattice velocities $\tilde{\boldsymbol{c}}_q$ are defined in Eq. \eqref{eq:c_lattice} for all $\boldsymbol{c}_q\in\mathbb{V}$ (see Eq. \eqref{eq:d3q18} for the velocity set). Furthermore, $\boldsymbol{n}\in\mathbb{E}$ is the outward unit normal at the boundary intersection point $\boldsymbol{x}_b(\boldsymbol{x},q)$ (see Eq. \eqref{eq:normal_set}) and the normal matrix $N(\boldsymbol{n})$ is defined in Eq. \eqref{eq:normal_matrix}. In this setting, we observe
\begin{equation}
    \label{eq:tangent}
    \ct_q \cdot \boldsymbol{n} < 0, \qquad \ct_q = -\boldsymbol{n} + \boldsymbol{t}_q, \qquad \boldsymbol{n} \cdot \boldsymbol{t}_q = 0 \qquad \forall q\in\mathcal{B}(\boldsymbol{x}),
\end{equation}
where $\boldsymbol{t}_q$ is the part of the lattice velocity tangential to the boundary.

To start with, we first specify the Gram matrix $g_\Xi$ (see Eq. \eqref{eq:gram}) as
\begin{equation}
    g_\Xi = R_\Xi W R_\Xi^T =\theta^2 \left[ \begin{array}{cc}
        I_6 + L^T L & L^T \\ L & I_3
    \end{array} \right], \text{ with } L:= \left[ \begin{matrix} 0&1&1&0&0&0\\ 1&0&1&0&0&0\\ 1&1&0&0&0&0 \end{matrix} \right], \text{ and the identity matrix } I_n\in\mathbb{R}^{n\times n},
\end{equation}
which can be verified based on the definitions for $R_\Xi$ and $W$ in Eqs. \eqref{eq:r_xi} and \eqref{eq:w}, respectively. Together with $g_\Xi \left[ \begin{matrix} I_6 \\ -L \end{matrix} \right] = \theta^2 J$ (see Eq. \eqref{eq:j} for $J$), we establish
\begin{equation}
    g_\Xi^{-1} J = \frac{1}{\theta^2} \left[ \begin{matrix} I_6 \\ -L \end{matrix} \right].
\end{equation}
Furthermore, we denote the $q$-th row of $R_\Xi^T$ as $\left[ \begin{matrix} \boldsymbol{a}_q^T & \boldsymbol{k}_q^T \end{matrix} \right]$ for all $q\in\qset$ and with the definition of $R_\Xi$ in Eq. \eqref{eq:r_xi}, we get
\begin{equation}
    \begin{array}{ll}
        \boldsymbol{a}_q^T &= \left[ \begin{matrix}
        \tilde{c}_{q,1}^2 & \tilde{c}_{q,2}^2 & \tilde{c}_{q,3}^2 & \tilde{c}_{q,1}\tilde{c}_{q,2} & \tilde{c}_{q,1}\tilde{c}_{q,3} & \tilde{c}_{q,2} \tilde{c}_{q,3}
        \end{matrix}
        \right],  \\[1ex]
        \boldsymbol{k}_q^T &= \left[
        \begin{matrix}
        \tilde{c}_{q,2}^2\tilde{c}_{q,3}^2 & \tilde{c}_{q,1}^2\tilde{c}_{q,3}^2 & \tilde{c}_{q,1}^2\tilde{c}_{q,2}^2
        \end{matrix} \right] ,
    \end{array}\qquad \forall q\in\qset.
\end{equation}
Combining the previous results with $B_\Xi = W R_\Xi^T g_\Xi^{-1}$ from Eq. \eqref{eq:b}, we get
\begin{equation}
    \left[B_\Xi J \boldsymbol{\sigma}\right]_q = \left[W R_\Xi^T g_\Xi^{-1} J \boldsymbol{\sigma}\right]_q = \frac{1}{\theta^2}\left[ W R_\Xi^T  \left[ \begin{matrix} I_6 \\ -L \end{matrix} \right] \boldsymbol{\sigma}\right]_q = \frac{1}{\theta^2}\left[W R_\Xi^T \left[ \begin{matrix} \boldsymbol{\sigma} \\ -L\boldsymbol{\sigma} \end{matrix} \right] \right]_q = \frac{w_q}{\theta^2} (\boldsymbol{a}_q^T  - \boldsymbol{k}_q^T L )\boldsymbol{\sigma} \qquad \forall q\in\qset,
\end{equation}
where $L\boldsymbol{\sigma} = \left[ \begin{matrix}  \sigma_{22} + \sigma_{33} &  \sigma_{11} + \sigma_{33} &  \sigma_{11} + \sigma_{22} \end{matrix} \right]^T$.

Therefore, in order to verify Eq. \eqref{eq:identity}, we instead need to show that
\begin{equation}
    \label{eq:equality}
    -(\boldsymbol{a}_q^T  - \boldsymbol{k}_q^T L )\boldsymbol{\sigma} = \left( (2-|\ct_q|^2) \ct_q + (\ct_q + \boldsymbol{n}) \right) \cdot N(\boldsymbol{n})\boldsymbol{\sigma} \qquad \forall q\in\mathcal{B}(\boldsymbol{x}).
\end{equation}
We demonstrate the above equality separately for missing incoming populations that stream along a face velocity $\boldsymbol{c}_q\in\mathbb{V}_f$ or along an edge velocity with $\boldsymbol{c}_q\in\mathbb{V}_e$ (see Eq. \eqref{eq:d3q18}). Starting with the first case, we consider the index $q\in\{r\in\mathcal{B}(\boldsymbol{x}):\boldsymbol{c}_r\in\mathbb{V}_f\}$. For the corresponding velocities, we can show with Eq. \eqref{eq:tangent} that $\ct_q = -\boldsymbol{n} = \pm \boldsymbol{e}_\alpha$, where $\boldsymbol{e}_\alpha$ for some $\alpha=1,2,3$ is the basis unit vector. Evaluating the left- and right-hand sides of Eq. \eqref{eq:equality} for this case, we get
\begin{equation}
    \begin{split}
        &-(\boldsymbol{a}_q^T  - \boldsymbol{k}_q^T L )\boldsymbol{\sigma} = - \tilde{c}_{q,\alpha}\tilde{c}_{q,\alpha} \sigma_{\alpha\alpha} = - \sigma_{\alpha\alpha},  \\
        &\left( (2-|\ct_q|^2) \ct_q + (\ct_q + \boldsymbol{n}) \right) \cdot N(\boldsymbol{n})\boldsymbol{\sigma} = \ct_q\cdot N(\boldsymbol{n})\boldsymbol{\sigma} = \tilde{c}_{q,\alpha} n_{\alpha} \sigma_{\alpha\alpha} = - \tilde{c}_{q,\alpha}\tilde{c}_{q,\alpha} \sigma_{\alpha\alpha} = - \sigma_{\alpha\alpha},
    \end{split}
\end{equation}
where $\boldsymbol{k}_q=\boldsymbol{0}$, $(2-|\ct_q|^2)=1$ and $\ct_q + \boldsymbol{n}=\boldsymbol{0}$. Conversely, if we consider missing incoming edge velocities for all $q\in\{r\in\mathcal{B}(\boldsymbol{x}):\boldsymbol{c}_r\in\mathbb{V}_e\}$, we get from Eq. \eqref{eq:tangent} $\ct_q = -\boldsymbol{n} + \boldsymbol{t}_q$, where $\boldsymbol{n}= \pm \boldsymbol{e}_\beta$ and $\boldsymbol{t}_q = \pm \boldsymbol{e}_\alpha$ for some $\alpha\neq \beta$. With $\boldsymbol{k}_q^T L\boldsymbol{\sigma} = (\sigma_{\alpha\alpha} + \sigma_{\beta\beta})$, we get
\begin{equation}
    \begin{split}
        &-(\boldsymbol{a}_q^T  - \boldsymbol{k}_q^T L )\boldsymbol{\sigma} = -( \sigma_{\alpha\alpha} + \sigma_{\beta\beta} + \tilde{c}_{q,\alpha}\tilde{c}_{q,\beta} \sigma_{\alpha\beta} - (\sigma_{\alpha\alpha} + \sigma_{\beta\beta}) ) = - \tilde{c}_{q,\alpha}\tilde{c}_{q,\beta} \sigma_{\alpha\beta}, \\
        &\left( (2-|\ct_q|^2) \ct_q + (\ct_q + \boldsymbol{n}) \right) \cdot N(\boldsymbol{n})\boldsymbol{\sigma} = \boldsymbol{t}_q \cdot N(\boldsymbol{n})\boldsymbol{\sigma} = t_{q,\alpha} n_\beta \sigma_{\alpha\beta} = - \tilde{c}_{q,\alpha}\tilde{c}_{q,\beta} \sigma_{\alpha\beta},
    \end{split}
\end{equation}
because now $(2-|\ct_q|^2)=0$, $\ct_q + \boldsymbol{n}=\boldsymbol{t}_q$ and by definition $n_\beta=-\tilde{c}_{q,\beta}$ and $t_{q,\alpha} = \tilde{c}_{q,\alpha}$. Therefore, we have demonstrated the validity of Eq. \eqref{eq:equality} for all missing incoming populations, which in turn verifies Eq. \eqref{eq:identity}.

\section{Lattice Boltzmann for 3D linear elastostatics in acoustic scaling} \label{app:acoustic}

In order to obtain a lattice Boltzmann formulation that is consistent with the governing Eq. \eqref{eq:pde}, we need to adopt the diffusive scaling, which is the fundamental assumption of the consistency analysis in Section \ref{sec:consistency}. Also, the time step criterion introduced in Section \ref{sec:parametetrization} indicates the same relation (see Eq. \eqref{eq:time_select}). However, this choice comes with the significant drawback that the number of time steps scales quadratically with $1/\Delta x$ and therefore, the cost of solving a 3D problem increases with $\mathcal{O}\left((1/\Delta x)^5\right)$ when $\Delta x$ is reduced. Naturally, the question is whether we can improve this situation by adopting the acoustic scaling, where we have $\Delta t\sim \Delta x$ and reduce the total cost scaling by one order. As a consequence, we will not be able to converge to Eq. \eqref{eq:pde}. However, the question remains whether there exists some other pseudo-time evolution law, which we can approximate with a modified lattice Boltzmann formulation that eventually converges to the same steady state as Eq. \eqref{eq:pde}. To this end, we propose a few modifications to the original scheme outlined in Section \ref{sec:lbm}, derive the resulting governing equations in the acoustic scaling and establish the steady-state limit of these new equations.

Instead of keeping $\lambda=\tfrac{\Delta t}{\Delta x^2}$ fixed under refinement, we now consider a fixed lattice speed $c=\tfrac{\Delta x}{\Delta t}$ which was already introduced in Eq. \eqref{eq:velocity_set} and also appears in the D3Q18 velocity set definition of Eq. \eqref{eq:d3q18}. All definitions in Sections \ref{sec:lbm_interior} and \ref{sec:lbm_bcs} stay exactly the same, apart from $S_\Psi$ and $S_\Lambda$ (see Eqs. \eqref{eq:omega} and \eqref{eq:s_xi}), which we now scale with the lattice resolution as follows
\begin{equation}
    \label{eq:s_psi_lambda_new}
    \begin{split}
        &S_\Psi(\boldsymbol{x}) = \Delta x \tilde{S}_\Psi(\boldsymbol{x}), \qquad S_\Lambda(\boldsymbol{x}) = \tfrac{1}{\Delta x}\tilde{S}_\Lambda(\boldsymbol{x}) \qquad \forall \boldsymbol{x}\in\mathbb{L}, \\
        \text{with } &\tilde{S}_\Psi(\boldsymbol{x}),\tilde{S}_\Lambda(\boldsymbol{x}) \text{ symmetric positive definite } \forall \boldsymbol{x}\in\mathbb{L},
    \end{split}
\end{equation}
whereas $\tilde{S}_\Psi(\boldsymbol{x})$ and $\tilde{S}_\Lambda(\boldsymbol{x})$ do not depend on $\Delta x$. Because in acoustic scaling $\tfrac{\Delta t}{\Delta x^2}$ is not constant anymore, we observe from $S_\Xi$ in Eq. \eqref{eq:s_xi} that the relaxation of the other moments inside $\boldsymbol{\Xi}$ also scales with the lattice resolution. Therefore, we introduce the matrix $\tilde{S}_\Xi(\boldsymbol{x})$, also independent of $\Delta x$, as follows
\begin{align}
    \label{eq:s_xi_new}
    S_\Xi(\boldsymbol{x}) &= \left[ \begin{matrix} \tfrac{\Delta t}{\Delta x^2} \theta C(\boldsymbol{x}) & 0 \\ 0 & S_\Lambda(\boldsymbol{x}) \end{matrix} \right] = \tfrac{1}{\Delta x}\left[ \begin{matrix} \tfrac{\theta}{c} C(\boldsymbol{x}) & 0 \\ 0 & \tilde{S}_\Lambda(\boldsymbol{x}) \end{matrix} \right] =: \tfrac{1}{\Delta x}\tilde{S}_\Xi(\boldsymbol{x}), \qquad \forall \boldsymbol{x} \in\mathbb{L},
\end{align}
where we applied Eq. \eqref{eq:s_psi_lambda_new}. Naturally, this change further propagates to the relaxation matrices $\Omega_\Xi$ and $\Omega_\Psi$ (see Eq. \eqref{eq:omega}), which now read in terms of $\tilde{S}_\Xi$ and $\tilde{S}_\Psi$
\begin{alignat}{3}
    \label{eq:omega_xi_new}
    \Omega_\Xi(\boldsymbol{x}) &= \left( S_\Xi(\boldsymbol{x}) g_\Xi^{-1} + \tfrac{1}{2}I \right)^{-1} = \left( \tfrac{1}{\Delta x}\tilde{S}_\Xi(\boldsymbol{x}) g_\Xi^{-1} + \tfrac{1}{2}I \right)^{-1} = \Delta x\left( \tilde{S}_\Xi(\boldsymbol{x}) g_\Xi^{-1} + \tfrac{\Delta x}{2}I \right)^{-1} \qquad &&\forall \boldsymbol{x}\in\mathbb{L}, \\
    \label{eq:omega_psi_new}
    \Omega_\Psi(\boldsymbol{x}) &= \left( S_\Psi(\boldsymbol{x}) g_\Psi^{-1} + \tfrac{1}{2}I \right)^{-1} = \left( \Delta x \tilde{S}_\Psi(\boldsymbol{x}) g_\Psi^{-1} + \tfrac{1}{2}I \right)^{-1}\qquad &&\forall \boldsymbol{x}\in\mathbb{L}.
\end{alignat}
Analogously to the suggestions in Section \ref{sec:parametetrization}, we propose the following parametrization to obtain a reasonable accuracy across a wide range of material classes and boundary conditions
\begin{equation}
\label{eq:s_psi_lambda_choice_new}
    \tilde{S}_\Psi = \tfrac{1}{2} g_\Psi, \qquad \tilde{S}_\Lambda = \tfrac{1}{2} g_\Lambda,
\end{equation}
where $g_\Psi$ and $g_\Lambda$ are defined in Eqs. \eqref{eq:gram} and \eqref{eq:g_lambda}, respectively. Furthermore, we parametrize the time step size in analogy to Eq. \eqref{eq:time_select} as follows
\begin{equation}
\label{eq:time_select_new}
    \Delta t = \frac{1}{c} \Delta x = \frac{3 }{4} \frac{\Delta x}{a_{max}},
\end{equation}
with $a_{max}$ introduced in Eq. \eqref{eq:amax}. Consequently, the time step now scales linearly with $\Delta x$ as opposed to the quadratic relation in Eq. \eqref{eq:time_select}.

In order to investigate the leading-order governing equations of the modified formulation, we repeat the consistency analysis of Section \ref{sec:consistency}. All results summarized in Section \ref{sec:properties} continue to hold (in particular Proposition \ref{prop:omega} with $\Delta x>0$) and we repeat the same steps outlined in the beginning of Section \ref{sec:consistency_interior} with the acoustic scaling assumption
\begin{equation}
    \Delta x = \varepsilon, \qquad \Delta t=\tfrac{1}{c}\varepsilon,
\end{equation}
where now $c$ is constant. As a result, we obtain the following expansion in compact form
\begin{equation}
    \label{eq:expansion_new}
    \begin{split}
        \varepsilon D \boldsymbol{f}^{(0)} &+ \varepsilon^2 \left( D \boldsymbol{f}^{(1)} + \tfrac{1}{2} D^2 \boldsymbol{f}^{(0)} \right) \\ &+ \left(B_\Xi \left( \varepsilon \Omega_\Xi^{(1)} + \varepsilon^2 \Omega_\Xi^{(2)}\right)R_\Xi + B_\Psi \left(\Omega_\Psi^{(0)} + \varepsilon \Omega_\Psi^{(1)} + \varepsilon^2 \Omega_\Psi^{(2)}\right) R_\Psi\right) \left(\boldsymbol{f}^{(0)} + \varepsilon \boldsymbol{f}^{(1)} + \varepsilon^2 \boldsymbol{f}^{(2)}  \right) - \varepsilon \tfrac{1}{c} B_j \boldsymbol{b} = \mathcal{O}\left( \varepsilon^3 \right), \\
        \text{with } D&:=(\ct \cdot \nabla) + \tfrac{1}{c} \partial_t,
    \end{split}
\end{equation}
where, unlike in Eq. \eqref{eq:expansion_compact}, we also expand the relaxation matrices $\Omega_\Xi$ and $\Omega_\Psi$. All terms in Eq. \eqref{eq:expansion_new} are evaluated at some $(\boldsymbol{x},t)\in(0,1)^3\times(0,t_f)$. From Eqs. \eqref{eq:omega_xi_new} and \eqref{eq:omega_psi_new}, we obtain
\begin{equation}
    \label{eq:omega_exp}
    \Omega_\Xi^{(1)} = g_\Xi \tilde{S}_\Xi^{-1}, \qquad \Omega_\Xi^{(2)} = -\tfrac{1}{2} g_\Xi \tilde{S}_\Xi^{-1}g_\Xi \tilde{S}_\Xi^{-1} = -\tfrac{1}{2} \left(\Omega_\Xi^{(1)}\right)^2, \qquad \Omega_\Psi^{(0)} = 2I,
\end{equation}
where we list only the expansion terms that will be required for the second-order analysis and drop the dependence on $\boldsymbol{x}$. We proceed in a similar fashion as in Section \ref{sec:consistency_interior} and compute the moments of the expansion coefficient terms in Eq. \eqref{eq:expansion_new}, starting from the lowest order. In contrast to the analysis in Section \ref{sec:consistency_interior}, we do not obtain any information from the zeroth order about either $\boldsymbol{j}^{(0)}$ or $\boldsymbol{\Xi}^{(0)}$, because the relaxation matrix $\Omega_\Xi$ has no zeroth-order contribution. From the $\boldsymbol{\Psi}$-moments of the zeroth-order terms, we obtain with Eq. \eqref{eq:omega_exp}
\begin{equation}
    \label{eq:psi0_new}
    \boldsymbol{\Psi}^{(0)} = \boldsymbol{0}.
\end{equation}
If we gather the results at this order, we obtain with Proposition \ref{prop:b}
\begin{equation}
    \label{eq:f0_new}
    \boldsymbol{f}^{(0)} = B_j \boldsymbol{j}^{(0)} + B_\Xi \boldsymbol{\Xi}^{(0)}.
\end{equation}
Applying $R_j$ and $R_\Xi$ to the first-order terms in Eq. \eqref{eq:expansion_new} results in the following equation system
\begin{equation}
    \label{eq:j0_new}
    \left\{ \begin{matrix}
        \tfrac{1}{c}\partial_t \boldsymbol{j}^{(0)} = -\text{div}\left( J^T \boldsymbol{\Xi}^{(0)} \right) + \tfrac{1}{c} \boldsymbol{b} \\[1ex]
        \tfrac{\theta}{c} g_\Xi^{-1} \partial_t \boldsymbol{\Xi}^{(0)} + \theta \tilde{S}_\Xi^{-1} \boldsymbol{\Xi}^{(0)} = - J \boldsymbol{\epsilon}(\boldsymbol{j}^{(0)}),
    \end{matrix} \right.
\end{equation}
where we used Eq. \eqref{eq:f0_new}, introduced Eqs. \eqref{eq:div_f0} and \eqref{eq:div_pi} and applied $R_\Xi(\ct \cdot \nabla)B_\Xi=0$ based on Remark \ref{rem:parity} and Proposition \ref{prop:parity}. Both expressions in Eq. \eqref{eq:j0_new} form a closed equation system in $(\boldsymbol{j}^{(0)},\boldsymbol{\Xi}^{(0)})$. It turns out that the second line replaces the algebraic constitutive relation by a relaxation law and therefore Eq. \eqref{eq:j0_new} forms a telegraph-like equation. When we consider the second line of Eq. \eqref{eq:j0_new} at steady state, we see that
\begin{equation}
    \label{eq:xi0_steady_new}
    \boldsymbol{\Xi}^{(0)} = -\tfrac{1}{\theta} \tilde{S}_\Xi J \boldsymbol{\epsilon}(\boldsymbol{j}^{(0)}) = -\tfrac{1}{c} J C \boldsymbol{\epsilon}(\boldsymbol{j}^{(0)}) = -\tfrac{1}{c} J\boldsymbol{\sigma}(\boldsymbol{j}^{(0)}),
\end{equation}
where we replaced $\tilde{S}_\Xi$ with Eq. \eqref{eq:s_xi_new} and applied the definition of $J$ (see Eq. \eqref{eq:j}). Introducing this into the steady state of the first line in Eq. \eqref{eq:j0_new} gives $\boldsymbol{0}=\text{div}\left( \boldsymbol{\sigma}(\boldsymbol{j}^{(0)})\right) + \boldsymbol{b}$, and therefore $\boldsymbol{j}^{(0)}$ satisfies the elastostatics equation at steady state. Additionally, we draw the relation with the diffusive limit established in Eq. \eqref{eq:j0}. To this end, we introduce $\boldsymbol{\Xi}^{(0)} =: -\tfrac{1}{c}\boldsymbol{X}$ into Eq. \eqref{eq:j0_new} and obtain after a few transformations
\begin{equation}
    \label{eq:j0_new_rescaled}
    \left\{ \begin{matrix}
        \partial_t \boldsymbol{j}^{(0)} = \text{div}\left( J^T \boldsymbol{X} \right) + \boldsymbol{b} \\[1ex]
        \tfrac{1}{c} \left[ \begin{matrix} \tfrac{\theta}{c}C&0\\0&\tilde{S}_\Lambda \end{matrix} \right] g_\Xi^{-1} \partial_t \boldsymbol{X} + \boldsymbol{X} = J \boldsymbol{\sigma}(\boldsymbol{j}^{(0)}),
    \end{matrix} \right.
\end{equation}
where we also expanded the definition of $\tilde{S}_\Xi$ according to Eq. \eqref{eq:s_xi_new}. The diffusive scaling in Section \ref{sec:consistency} is recovered for $c\rightarrow\infty$, and therefore we recover Eq. \eqref{eq:j0} from Eq. \eqref{eq:j0_new_rescaled} if $\tilde{S}_\Lambda$ does not scale with $c$ (see for example Eq. \eqref{eq:s_psi_lambda_choice_new}).

We continue the consistency analysis and evaluate the $\boldsymbol{\Psi}$-moments of the first-order terms in Eq. \eqref{eq:expansion_new}. With $\boldsymbol{\Psi}^{(0)}=\boldsymbol{0}$ from Eq. \eqref{eq:psi0_new} and $\Omega_\Psi^{(0)}=2I$ from Eq. \eqref{eq:omega_exp}, this leads to
\begin{equation}
    \label{eq:psi1_new}
    \boldsymbol{\Psi}^{(1)} = -\tfrac{1}{2}R_\Psi (\ct \cdot \nabla) B_\Xi \boldsymbol{\Xi}^{(0)},
\end{equation}
where we have further exploited the fact that $R_\Psi(\ct \cdot \nabla)B_j =0$ by Remark \ref{rem:parity} and Proposition \ref{prop:parity}. Evaluating the first-order terms of Eq. \eqref{eq:expansion_new} without taking any moments gives us with $\boldsymbol{\Psi}^{(0)}=\boldsymbol{0}$ 
\begin{equation}
    \label{eq:df0_new}
    D \boldsymbol{f}^{(0)} = -B_\Xi \Omega_\Xi^{(1)} \boldsymbol{\Xi}^{(0)} - B_\Psi \Omega_\Psi^{(0)} \boldsymbol{\Psi}^{(1)} + \tfrac{1}{c}B_j\boldsymbol{b},
\end{equation}
where $\boldsymbol{\Xi}^{(0)}$ solves Eq. \eqref{eq:j0_new} and $\boldsymbol{\Psi}^{(1)}$ is given by Eq. \eqref{eq:psi1_new}.

The analysis of the second-order terms in Eq. \eqref{eq:expansion_new} is facilitated by introducing Eq. \eqref{eq:df0_new} in the expression $D \boldsymbol{f}^{(1)} + \tfrac{1}{2} D^2 \boldsymbol{f}^{(0)}$. Writing $\boldsymbol{f}^{(1)}$ in terms of its moments according to Proposition \ref{prop:b}, we obtain
\begin{align}
    \label{eq:f1_bar_new}
    D \boldsymbol{f}^{(1)} + \tfrac{1}{2} D^2 \boldsymbol{f}^{(0)} &= D\left[ B_j \boldsymbol{j}^{(1)} + B_\Xi \boldsymbol{\Xi}^{(1)} + B_\Psi \boldsymbol{\Psi}^{(1)} -\tfrac{1}{2}B_\Xi \Omega_\Xi^{(1)} \boldsymbol{\Xi}^{(0)} - \tfrac{1}{2}B_\Psi \Omega_\Psi^{(0)} \boldsymbol{\Psi}^{(1)} + \tfrac{1}{2c}B_j\boldsymbol{b} \right] \\ &= D\left[ B_j \jbar^{(1)} + B_\Xi \bar{\boldsymbol{\Xi}}^{(1)}\right], \nonumber \\
    \label{eq:bar_def_new}
    \text{with } \jbar^{(1)} &:= \boldsymbol{j}^{(1)} + \tfrac{1}{2c}\boldsymbol{b}, \qquad \bar{\boldsymbol{\Xi}}^{(1)} := \boldsymbol{\Xi}^{(1)} - \tfrac{1}{2} \Omega_\Xi^{(1)} \boldsymbol{\Xi}^{(0)},
\end{align}
where the $\boldsymbol{\Psi}$-moments contribution cancels because of Eq. \eqref{eq:omega_exp}. Here, the definitions of $\jbar^{(1)}$ and $\bar{\boldsymbol{\Xi}}^{(1)}$  correspond to $\jbar$ in Eq. \eqref{eq:jbar} and $\bar{\boldsymbol{\Xi}}$ in Eq. \eqref{eq:pi_bar}, respectively. Applying the result of Eq. \eqref{eq:f1_bar_new} to the second-order terms of Eq. \eqref{eq:expansion_new} yields
\begin{equation}
    \label{eq:second_order_new}
    \begin{split}
        \boldsymbol{0} &= D \boldsymbol{f}^{(1)} + \tfrac{1}{2} D^2 \boldsymbol{f}^{(0)} + B_\Xi \left(\Omega_\Xi^{(1)} \boldsymbol{\Xi}^{(1)} + \Omega_\Xi^{(2)} \boldsymbol{\Xi}^{(0)} \right) + B_\Psi \left(\Omega_\Psi^{(0)} \boldsymbol{\Psi}^{(2)} + \Omega_\Psi^{(1)} \boldsymbol{\Psi}^{(1)} \right) \\ &=D\left[ B_j \jbar^{(1)} + B_\Xi \bar{\boldsymbol{\Xi}}^{(1)}\right] + B_\Xi \Omega_\Xi^{(1)} \bar{\boldsymbol{\Xi}}^{(1)} + B_\Psi \left(2\boldsymbol{\Psi}^{(2)} + \Omega_\Psi^{(1)} \boldsymbol{\Psi}^{(1)} \right),
    \end{split}
\end{equation}
where we used Eq. \eqref{eq:omega_exp} to replace $\Omega_\Xi^{(2)} $ and introduced the definitions of Eq. \eqref{eq:bar_def_new}. Multiplying Eq. \eqref{eq:second_order_new} with $R_j$ and $R_\Xi$ and using $R_j(\ct \cdot \nabla)B_j =0$ and $R_\Xi(\ct \cdot \nabla) B_\Xi = 0$, which hold by Remark
\ref{rem:parity} and Proposition \ref{prop:parity}, we obtain
\begin{equation}
    \label{eq:j1_new}
    \left\{ \begin{matrix}
        \tfrac{1}{c}\partial_t \jbar^{(1)} = -\text{div}\left( J^T \bar{\boldsymbol{\Xi}}^{(1)} \right) \\[1ex]
        \tfrac{\theta}{c} g_\Xi^{-1} \partial_t \bar{\boldsymbol{\Xi}}^{(1)} + \theta \tilde{S}_\Xi^{-1} \bar{\boldsymbol{\Xi}}^{(1)} = - J \boldsymbol{\epsilon}(\jbar^{(1)}),
    \end{matrix} \right.
\end{equation}
where we followed the same simplification steps as for Eq. \eqref{eq:j0_new}. Therefore, the moments $(\jbar^{(1)}, \bar{\boldsymbol{\Xi}}^{(1)})$ satisfy the homogeneous counterpart of Eq. \eqref{eq:j0_new}. As motivated in Section \ref{sec:consistency}, a formally second-order consistent method requires that  $(\jbar^{(1)}, \bar{\boldsymbol{\Xi}}^{(1)})$ vanishes. With the initialization of Eq. \eqref{eq:f_init}, which we keep for simplicity, we have $\jbar^{(1)}(\cdot,0) = \tfrac{1}{2c}\boldsymbol{b}$ by Eq. \eqref{eq:bar_def_new}, so that this is not the case during the transient. Because we are only interested in the steady state of Eq. \eqref{eq:j0_new}, this is of no concern. However, the boundary conditions directly influence the accuracy of the steady-state solution and therefore we need to ensure second-order consistency of the boundary formulations in Section \ref{sec:lbm_bcs}.

Once again, we start with the generic boundary formulation of Eq. \eqref{eq:bb_structure}. Performing the same steps as outlined at the beginning of Section \ref{sec:consistency_bcs}, we obtain the following expansion at the boundary:
\begin{equation}
    \label{eq:expansion_boundary_new}
    \left[ \boldsymbol{f} \mp \bar{\boldsymbol{f}}^* \right]^{(0)} - \boldsymbol{h}^{(0)} + \varepsilon \left( \left[ \boldsymbol{f} \mp \bar{\boldsymbol{f}}^* \right]^{(1)} + \tfrac{1}{2} (\ct \cdot \nabla) \left[ \boldsymbol{f} \mp \bar{\boldsymbol{f}}^* \right]^{(0)} + \tfrac{1}{c} \partial_t \boldsymbol{f}^{(0)} - \boldsymbol{h}^{(1)} \right) = \mathcal{O} \left(\varepsilon^2 \right),
\end{equation}
where $\bar{\boldsymbol{f}}$ is defined in Eq. \eqref{eq:f_opposite} and all terms in Eq. \eqref{eq:expansion_boundary_new} are evaluated at some $(\boldsymbol{x}_b,t)\in\Gamma\times (0,t_f)$. Because the relaxation matrices now mix contributions of different expansion orders (see Eq. \eqref{eq:expansion_new}), we introduce the notation $\left[\bullet\right]^{(s)}$ with $s=0,1$, so that the bracket contains all terms that contribute to the order $s$. With $\jbar$ and $\bar{\boldsymbol{\Xi}}$ defined in Eqs. \eqref{eq:jbar} and \eqref{eq:pi_bar}, Eq. \eqref{eq:f_bar_post} still holds and reads
\begin{align}
    \label{eq:fmfbar_new}
    \boldsymbol{f}-\bar{\boldsymbol{f}}^* &= 2B_j \jbar + B_\Xi \Omega_\Xi \boldsymbol{\Xi} + B_\Psi (2I-\Omega_\Psi) \boldsymbol{\Psi}, \\
    \label{eq:fpfbar_new}
    \boldsymbol{f}+\bar{\boldsymbol{f}}^* &= - \Delta t B_j \boldsymbol{b} + 2B_\Xi \bar{\boldsymbol{\Xi}} + B_\Psi \Omega_\Psi \boldsymbol{\Psi}.
\end{align}
Note that $\bar{\boldsymbol{\Xi}}$ is consistent with its expansion coefficients introduced in Eq. \eqref{eq:bar_def_new}. Based on Eqs. \eqref{eq:fmfbar_new}, \eqref{eq:fpfbar_new} and \eqref{eq:f0_new}, we establish the following intermediate results
\begin{alignat}{3}
    \label{eq:f0_diff_new}
    \left[ \boldsymbol{f} - \bar{\boldsymbol{f}}^* \right]^{(0)} &= 2B_j \boldsymbol{j}^{(0)}, \qquad \left[ \boldsymbol{f} - \bar{\boldsymbol{f}}^* \right]^{(1)} &&= 2B_j \jbar^{(1)} + B_\Xi \Omega_\Xi^{(1)} \boldsymbol{\Xi}^{(0)}, \\
    \label{eq:f0_sum_new}
    \left[ \boldsymbol{f} + \bar{\boldsymbol{f}}^* \right]^{(0)} &= 2B_\Xi \boldsymbol{\Xi}^{(0)}, \qquad \left[ \boldsymbol{f} + \bar{\boldsymbol{f}}^* \right]^{(1)} &&= -\tfrac{1}{c}B_j \boldsymbol{b} + 2B_\Xi \bar{\boldsymbol{\Xi}}^{(1)} + 2 B_\Psi \boldsymbol{\Psi}^{(1)}, 
\end{alignat}
where we introduced the expansion coefficients of the relaxation matrices from Eq. \eqref{eq:omega_exp} at various places. Finally, we combine Eqs. \eqref{eq:f0_diff_new} and \eqref{eq:f0_sum_new} to evaluate the first-order expressions in Eq. \eqref{eq:expansion_boundary_new}. Starting with the difference, we obtain with Eq. \eqref{eq:f0_diff_new}
\begin{equation}
    \label{eq:f1_diff_new}
    \begin{split}
        \left[ \boldsymbol{f} - \bar{\boldsymbol{f}}^* \right]^{(1)} &+ \tfrac{1}{2} (\ct \cdot \nabla) \left[ \boldsymbol{f} - \bar{\boldsymbol{f}}^* \right]^{(0)} + \tfrac{1}{c} \partial_t \boldsymbol{f}^{(0)} = B_j \left( 2\jbar^{(1)} + \tfrac{1}{c} \partial_t \boldsymbol{j}^{(0)} \right) + B_\Xi \left( \tfrac{1}{c} \partial_t \boldsymbol{\Xi}^{(0)} + \Omega_\Xi^{(1)} \boldsymbol{\Xi}^{(0)} + \tfrac{1}{\theta} g_\Xi J \boldsymbol{\epsilon}(\boldsymbol{j}^{(0)}) \right) \\ &=B_j \left( 2\jbar^{(1)} + \tfrac{1}{c} \partial_t \boldsymbol{j}^{(0)} \right),
    \end{split}
\end{equation} 
where we used Eq. \eqref{eq:div_f0} and the fact that the second bracket is equivalent to  the second line in Eq. \eqref{eq:j0_new}. Before we evaluate the sum terms, we first establish an intermediate result with Eq. \eqref{eq:groups} and $R_\Xi(\ct \cdot \nabla) B_\Xi = 0$ (see Remark \ref{rem:parity} and Proposition \ref{prop:parity}). This allows us to perform the following transformations
\begin{equation}
    (\ct \cdot \nabla) B_\Xi \boldsymbol{\Xi}^{(0)} = B_jR_j(\ct \cdot \nabla) B_\Xi \boldsymbol{\Xi}^{(0)}+ B_\Psi R_\Psi(\ct \cdot \nabla) B_\Xi \boldsymbol{\Xi}^{(0)} = B_j \text{div}\left(J^T \boldsymbol{\Xi}^{(0)}\right) - 2B_\Psi \boldsymbol{\Psi}^{(1)},
\end{equation}
where we further used Eq. \eqref{eq:div_pi} and introduced $\boldsymbol{\Psi}^{(1)}$ from Eq. \eqref{eq:psi1_new}. With this result we can evaluate the first-order terms in Eq. \eqref{eq:expansion_boundary_new} for the sum and get based on Eq. \eqref{eq:f0_sum_new}
\begin{equation}
    \label{eq:f1_sum_new}
    \begin{split}
        \left[ \boldsymbol{f} + \bar{\boldsymbol{f}}^* \right]^{(1)} &+ \tfrac{1}{2} (\ct \cdot \nabla) \left[ \boldsymbol{f} + \bar{\boldsymbol{f}}^* \right]^{(0)} + \tfrac{1}{c} \partial_t \boldsymbol{f}^{(0)} = B_j \left( \tfrac{1}{c}\partial_t \boldsymbol{j}^{(0)} + \text{div}\left(J^T \boldsymbol{\Xi}^{(0)}\right) - \tfrac{1}{c} \boldsymbol{b} \right) + B_\Xi \left( 2 \bar{\boldsymbol{\Xi}}^{(1)} + \tfrac{1}{c} \partial_t \boldsymbol{\Xi}^{(0)}\right) \\ &=B_\Xi \left( 2 \bar{\boldsymbol{\Xi}}^{(1)} + \tfrac{1}{c} \partial_t \boldsymbol{\Xi}^{(0)}\right),
    \end{split}
\end{equation}
because the first bracket is equivalent to the first line in Eq. \eqref{eq:j0_new}. In the following, we  investigate the boundary formulations of Eqs. \eqref{eq:bb} and \eqref{eq:abb} and therefore restrict the index set to $q\in\mathcal{B}(\boldsymbol{x})$ (see Eq. \eqref{eq:boundary_map}) for some boundary node $\boldsymbol{x}\in\mathbb{B}$ (see Eq. \eqref{eq:boundary_set}).

\paragraph{Dirichlet boundary} The Dirichlet boundary formulation is recovered for $\mp \rightarrow -$, $h_q^{(0)} = 2\tfrac{w_q}{\theta} \ct_q \cdot \boldsymbol{u}_D$ and $h_q^{(1)}=0$ for all $q\in\mathcal{B}(\boldsymbol{x})$. From the zeroth-order expansion in Eq. \eqref{eq:expansion_boundary_new} and Eq. \eqref{eq:f0_diff_new}, we obtain
\begin{equation}
    2\tfrac{w_q}{\theta} \ct_q \cdot \boldsymbol{j}^{(0)} = 2\tfrac{w_q}{\theta} \ct_q \cdot \boldsymbol{u}_D \qquad \forall q \in\mathcal{B}(\boldsymbol{x}),
\end{equation}
and the first-order terms with Eq. \eqref{eq:f1_diff_new} yield
\begin{equation}
    \tfrac{w_q}{\theta} \ct_q \cdot \left(2\jbar^{(1)} + \tfrac{1}{c} \partial_t \boldsymbol{j}^{(0)} \right) = 0 \qquad \forall q \in\mathcal{B}(\boldsymbol{x}).
\end{equation}
Based on the same reasoning as in the proof of Proposition \ref{prop:dirichlet}, the leading order enforces $\boldsymbol{j}^{(0)}=\boldsymbol{u}_D$ and therefore $\partial_t \boldsymbol{j}^{(0)} = \boldsymbol{0}$ because $\boldsymbol{u}_D$ is constant in time. This further implies $\jbar^{(1)}=\boldsymbol{0}$, which shows formal second-order consistency at the Dirichlet boundary.

\paragraph{Neumann boundary} The relations at the Neumann boundary are more complicated and as a result we are only able to establish second-order consistency in the steady state. During the transient, the boundary formulation in Eq. \eqref{eq:abb} constrains too many unknowns at once, resulting in a breakdown of the regular expansion ansatz at the Neumann boundary. However, our numerical experiments indicate that this boundary layer behaves smoothly in time and therefore does not interfere with the steady-state consistency results obtained in the following. We recover the Neumann boundary formulation by choosing $\mp\rightarrow +$, $h_q^{(0)} = \tfrac{2}{c} \tfrac{w_q}{\theta^2}\left( (2-|\ct_q|^2) \ct_q + (\ct_q + \boldsymbol{n}) \right) \cdot \boldsymbol{T}$ and $h_q^{(1)}=0$ for all $q\in\mathcal{B}(\boldsymbol{x})$. Note that in the acoustic scaling the boundary value already appears at zeroth order. At steady state, we see with Eq. \eqref{eq:xi0_steady_new} that $\boldsymbol{\Xi}^{(0)} = -\tfrac{1}{c}J \boldsymbol{\sigma}(\boldsymbol{j}^{(0)})$. Introducing this into Eq. \eqref{eq:f0_sum_new} and applying the identity from \ref{app:neumann} leads to
\begin{equation}
    \frac{2}{c}\frac{w_q}{\theta^2}\left( (2-|\ct_q|^2) \ct_q + (\ct_q + \boldsymbol{n}) \right) \cdot N(\boldsymbol{n})\boldsymbol{\sigma}(\boldsymbol{j}^{(0)}) = \frac{2}{c} \frac{w_q}{\theta^2}\left( (2-|\ct_q|^2) \ct_q + (\ct_q + \boldsymbol{n}) \right) \cdot \boldsymbol{T}\qquad \forall q\in\mathcal{B}(\boldsymbol{x}),
\end{equation}
which, based on the same reasoning as in the proof of Proposition \ref{prop:neumann}, implies $N(\boldsymbol{n})\boldsymbol{\sigma}(\boldsymbol{j}^{(0)})=\boldsymbol{T}$. Similarly, evaluating Eq. \eqref{eq:j1_new} at steady state gives $\bar{\boldsymbol{\Xi}}^{(1)} = -\tfrac{1}{c}J \boldsymbol{\sigma}(\jbar^{(1)})$ and with $\partial_t\boldsymbol{\Xi}^{(0)}=\boldsymbol{0}$ we obtain from Eq. \eqref{eq:f1_sum_new}
\begin{equation}
    \frac{2}{c}\frac{w_q}{\theta^2}\left( (2-|\ct_q|^2) \ct_q + (\ct_q + \boldsymbol{n}) \right) \cdot N(\boldsymbol{n})\boldsymbol{\sigma}(\jbar^{(1)}) = 0 \qquad \forall q\in\mathcal{B}(\boldsymbol{x}),
\end{equation}
where we have again used the identity from \ref{app:neumann}. As before, we conclude that $N(\boldsymbol{n})\boldsymbol{\sigma}(\jbar^{(1)}) = \boldsymbol{0}$, which establishes second-order consistency for the Neumann boundary formulation at steady state. 

Summarizing the results of the formal consistency analysis in acoustic scaling, at steady state $\boldsymbol{j}^{(0)}$ solves the equilibrium problem $\boldsymbol{0}=\text{div}\left(\boldsymbol{\sigma}(\boldsymbol{u})\right) + \boldsymbol{b}$ with the boundary conditions of the target problem, so that $\boldsymbol{j}^{(0)}=\boldsymbol{u}$, whereas $\jbar^{(1)}$ solves the same problem with zero data and therefore vanishes (see the end of Section \ref{sec:consistency_bcs}). Then also $\bar{\boldsymbol{\Xi}}^{(1)} = -\tfrac{1}{c}J \boldsymbol{\sigma}(\jbar^{(1)}) = \boldsymbol{0}$. With $\jbar = \boldsymbol{j}^{(0)} + \varepsilon \jbar^{(1)} + \mathcal{O}(\varepsilon^2)$, $\bar{\boldsymbol{\Xi}} = \boldsymbol{\Xi}^{(0)} + \varepsilon \bar{\boldsymbol{\Xi}}^{(1)} + \mathcal{O}(\varepsilon^2)$ and Eq. \eqref{eq:xi0_steady_new}, we obtain for the steady state of the modified lattice Boltzmann formulation
\begin{equation}
\jbar - \boldsymbol{u} = \mathcal{O}(\Delta x^2), \qquad -cJ^T \bar{\boldsymbol{\Xi}} -
\boldsymbol{\sigma}(\boldsymbol{u}) = \mathcal{O}(\Delta x^2).
\end{equation}

Finally, note that the stability proof in Section \ref{sec:stability} continues to hold, because $S_\Xi(\boldsymbol{x})$ and $S_\Psi(\boldsymbol{x})$ are still symmetric positive definite for all $\boldsymbol{x}\in\mathbb{L}$. In order to investigate the convergence to the steady state, for either variant, let $\boldsymbol{f}_s:\mathbb{L}\rightarrow \mathbb{R}^Q$ be the solution of the lattice Boltzmann formulation at steady state for some arbitrary body load $\boldsymbol{b}$ and boundary values $\boldsymbol{u}_D$ and $\boldsymbol{T}$. Now, we can introduce the difference between this steady-state solution and some arbitrary $\boldsymbol{f}:\mathbb{L}\times \mathbb{T}\rightarrow \mathbb{R}^Q$ that is still transient under the same body load and boundary data: $\boldsymbol{v}:=\boldsymbol{f}-\boldsymbol{f}_s$. Therefore, $\boldsymbol{v}$ is the deviation from the steady state, which solves the lattice Boltzmann formulation with zero data. With the stability proof in Section \ref{sec:stability}, we can evaluate the difference between two time steps as follows
\begin{equation}
    ||\boldsymbol{v}||^2_{W^{-1}}(t+\Delta t) - ||\boldsymbol{v}||^2_{W^{-1}}(t) = -2 \sum_{\boldsymbol{x}\in\mathbb{L}} (\boldsymbol{a}_\Xi^T S_\Xi \boldsymbol{a}_\Xi + \boldsymbol{a}_\Psi^T S_\Psi \boldsymbol{a}_\Psi)(\boldsymbol{x},t),
\end{equation}
where we combined Proposition \ref{prop:stability_streaming} and Eq. \eqref{eq:collision_difference} of the proof of Proposition \ref{prop:stability_collision}. With $\boldsymbol{a}_\Xi = K_\Xi^{-1}R_\Xi \boldsymbol{v}$ (and analogously for $\boldsymbol{a}_\Psi$, see Eq. \eqref{eq:a_def}) and the positive definiteness of $S_\Xi$ and $S_\Psi$, we see that the deviation from the steady state cannot grow in the weighted $L_2$ norm, and that it decreases as long as $R_\Xi \boldsymbol{v}\neq\boldsymbol{0}$ or $R_\Psi \boldsymbol{v}\neq\boldsymbol{0}$ at some lattice node.cIn our numerical experiments, the steady state was reached in all cases in which the oscillatory mode of Section \ref{sec:oscillatory} was not excited and the rigid-body modes were constrained.



\bibliographystyle{elsarticle-num}
\bibliography{bibliography}







\end{document}